\documentclass[11pt]{amsart}
\usepackage[T1]{fontenc}
\usepackage{lmodern,amsmath,amssymb,amsthm,microtype}
\usepackage[margin=1in]{geometry}
\usepackage[colorlinks=true,linkcolor=blue,citecolor=blue,urlcolor=blue]{hyperref}
\allowdisplaybreaks
\numberwithin{equation}{section}
\newcommand{\Q}{\mathbf Q}\newcommand{\Z}{\mathbf Z}
\newcommand{\R}{\mathbf R}\newcommand{\C}{\mathbf C}
\newcommand{\A}{\mathbb A}\newcommand{\Sp}{\mathrm{Sp}}
\newcommand{\SO}{\mathrm{SO}}\newcommand{\GL}{\mathrm{GL}}
\newcommand{\ord}{\operatorname{ord}}\newcommand{\Res}{\operatorname{Res}}
\newcommand{\vol}{\operatorname{vol}}\newcommand{\EP}{\operatorname{EP}}
\newcommand{\tr}{\operatorname{tr}}\newcommand{\sgn}{\operatorname{sgn}}
\newcommand{\cO}{\mathcal O}

\newcommand{\ceil}[1]{\left\lceil #1\right\rceil}

\newtheorem{theorem}{Theorem}[section]
\newtheorem{lemma}[theorem]{Lemma}
\newtheorem{proposition}[theorem]{Proposition}
\theoremstyle{remark}
\newtheorem*{remark}{Remark}
\newtheorem*{question}{Question}

\title[Level-one self-dual cusp forms]
{A lower bound for the number of\\
level-one self-dual cusp forms\\
with trivial infinitesimal character}

\author{Taiwang Deng}
\address{Beijing Institute of Mathematical Sciences and Applications
(BIMSA), Huairou District, 100084, Beijing, China}
\email{dengtaiw@bimsa.cn}

\author{Jiewen Wang}
\address{School of Mathematical Sciences, Zhejiang University, 866 Yuhangtang Road, Hangzhou 310058, China}

\email{wang-jw16@tsinghua.org.cn}


\date{}

\begin{document}
\begin{abstract}
Let $N_k$ be the number of self-dual cuspidal automorphic
representations of $\GL_k/\Q$ of level one with the infinitesimal
character of the trivial representation. We prove that
\[
 N_k>3\left(\frac{h}{\pi e^{3/2}}\right)^{h^2},
 \qquad h=\lfloor k/2\rfloor\ge38.
\]
We use Ta\"ibi's specialization of the Arthur--Selberg trace formula
to Euler--Poincar\'e characteristics of split classical groups at level one.
We bound the noncentral elliptic terms by estimating the masses of
centralizers of finite-order elements. Summing these bounds over the
coefficient systems arising in smaller ranks allows us to bound the
contribution of nonsimple Arthur parameters by induction on the rank.
\end{abstract}
\maketitle
\tableofcontents

\section{Introduction}

\subsection{Main result}
Let $\A=\A_\Q$ be the ring of adeles of $\Q$ and let $k\ge2$.
We consider cuspidal automorphic representations
$\pi=\bigotimes_v'\pi_v$ of $\GL_k(\A)$ of level one and weight zero.
Thus $\pi_p$ is unramified at every finite prime $p$ and
$\pi_\infty$ has the infinitesimal character of the trivial
representation. We give the real Langlands parameter in
\eqref{eq:real}.

We count these representations up to isomorphism. Let $N_k$ be
the number of self-dual representations and $P_k$ the number of
unordered pairs $\{\pi,\pi^\vee\}$ with $\pi\not\simeq\pi^\vee$.
Chenevier and Renard \cite[\S1.2, p.~3]{CR} observed that
$N_k>0$ implies the nonvanishing of the cuspidal cohomology of
$\mathrm{SL}_k(\Z)$ with trivial coefficients. By Boxer, Calegari and Gee
\cite[Remark~1.2(3), p.~511]{BCG},
\[
 H^*_{\rm cusp}(\GL_k(\Z),\C)\ne0
 \quad\Longleftrightarrow\quad N_k+2P_k>0.
\]
Boxer, Calegari and Gee constructed self-dual examples in degrees
$79,105,106$ \cite[Theorem~2.4, p.~515, and Corollary~3.2, p.~518]{BCG}.
They expect level-one cusp forms of weight zero to exist in every
sufficiently large degree \cite[Remark~1.1, p.~511]{BCG}.
We give a lower bound for $N_k$ in every degree $k\ge76$.

Let $\Gamma(t)$ denote Euler's gamma function. Put
\begin{equation}\label{eq:mass}
 g(t)=\frac{\Gamma(t)}{(2\pi)^t},\qquad
 Z(n)=\prod_{j=1}^n g(2j),\qquad Z(0)=1.
\end{equation}

\begin{theorem}\label{main}
Let $h\ge38$ be an integer. For $k=2h$ and $k=2h+1$ we have
\[
 N_k>3Z(h)>3\left(\frac{h}{\pi e^{3/2}}\right)^{h^2}.
\]
\end{theorem}

In particular, $H^*_{\rm cusp}(\GL_k(\Z),\C)\ne0$ for every $k\ge76$.

The proof of the this result will be given at the end of the paper.

\begin{remark}
Fermigier \cite[Corollaire~1]{Fermigier} proved vanishing of
cuspidal cohomology with trivial coefficients for $\GL_k(\Z)$
when $2\le k\le23$. Miller \cite[Theorem~1.6]{Miller} proved
the vanishing for $\mathrm{SL}_k(\Z)$ when $2\le k<27$.
Hence $N_k=P_k=0$ for $2\le k<27$ \cite[Remark~1.2(1)--(3), p.~511]{BCG}.

The largest weight in \eqref{eq:real} is $(k-1)/2$, so the
motivic weight is $k-1$ \cite[\S1.2, p.~264]{CT}. Chenevier and Lannes
\cite[Theorem~F]{CL} classified level-one algebraic cusp forms
of motivic weight at most $22$. For regular self-dual forms,
Chenevier and Ta\"ibi \cite[Theorems~3 and~5, pp.~265--266]{CT} extended the
classification to motivic weights $23$ and $24$.

Our separate calculations give $N_k=P_k=0$ for $k=27,28$
and $N_{29}=0$.
Combining Theorem~\ref{main} with computer-assisted estimates
based on Ta\"ibi's trace formula \cite[(3.3.1) and (4.1.1)]{T}, we obtain, for
$k\ge30$ and $h=\lfloor k/2\rfloor$,
\[
 N_k>\frac{167}{1250}Z(h)>
 \frac{433}{50}\left(\frac{h}{\pi e^{3/2}}\right)^{h^2}.
\]
Boxer, Calegari and Gee \cite[Problem~C, p.~510]{BCG} ask for the least
$k>1$ such that $H^*_{\rm cusp}(\GL_k(\Z),\C)\ne0$.
By these calculations, the answer is $29$ if $P_{29}>0$ and
$30$ otherwise.
\end{remark}

\begin{question}
For which integers $k\ge29$ is $P_k>0$? In particular, is
$P_k>0$ for all sufficiently large $k$?
\end{question}

\subsection{The parameter at infinity}\label{subsec:parameter-infinity}
Let $W_\R$ be the real Weil group and put
$I_j=\operatorname{Ind}_{\C^\times}^{W_\R}(z/|z|)^j$ for
$j>0$. In the unitary normalization, the Langlands parameter
$\varphi_{\pi_\infty}$ of the real component $\pi_\infty$
is required to satisfy
\begin{equation}\label{eq:real}
 \varphi_{\pi_\infty}=
 \begin{cases}
  \displaystyle\bigoplus_{j=1}^h I_{2j-1},& k=2h,\\[4pt]
  \displaystyle\sgn^h\oplus\bigoplus_{j=1}^h I_{2j},& k=2h+1 .
 \end{cases}
\end{equation}
In both cases the infinitesimal character is that
of the trivial representation. In odd degree the character
$\sgn^h$ follows from $\det I_{2j}=\sgn$ and the triviality
of the central character.

Let $w_1\ge\cdots\ge w_k$ be the coordinates of the
Harish--Chandra parameter of $\pi_\infty$ in the unitary
normalization. Following Chenevier--Ta\"ibi \cite[\S1.2, p.~264]{CT},
we call $w_1,\ldots,w_k$ the \emph{weights} of $\pi$.
In \eqref{eq:real}, the summand $I_j$ has weights
$\pm j/2$ and the one-dimensional summand $\sgn^h$ has weight
$0$.

\subsection{Outline of the proof}
We apply the trace formula of Ta\"ibi
\cite[(3.3.1), p.~297, and (4.1.1), p.~304]{T} with trivial
coefficients to the split group
\[
 G_h=\begin{cases}
 \SO_{2h+1},&k=2h,\\
 \Sp_{2h},&k=2h+1.
 \end{cases}
\]
Arthur's endoscopic classification \cite[Theorem~1.5.2]{Arthur}
describes the discrete spectrum of $G_h$ in terms of self-dual
cuspidal representations of general linear groups.
We use Arthur's multiplicity formula in the level-one form given
by Ta\"ibi \cite[Theorem~4.1.2 and (4.1.2), p.~307]{T}.
At the real place, Arancibia, M\oe glin and Renard
\cite[Theorem~1.1, p.~1026]{AMR} identify the Arthur packets occurring
here with the cohomological packets of Adams and Johnson
\cite[Definition~2.9 and Lemma~2.10, p.~281]{AJ}.

On the spectral side, the simple parameters $\psi=\pi[1]$
of Subsection~\ref{subsec:spectral-side}
correspond bijectively to the representations counted by $N_k$
\cite[\S4.1.2, item~2, p.~309]{T}. By Lemma~\ref{packets},
the sum over simple parameters is
\[
 (-1)^{h(h+1)/2}d_G(h)N_k,
\]
where $d_G(h)$ is the cardinality of the real discrete series
packet. On the geometric side, the sum over the central elements
of $G_h(\Q)$ has absolute value $2d_G(h)Z(h)\prod_{j=1}^h\zeta(2j)$.
We describe the elliptic terms in Subsection~\ref{subsec:elliptic}.
We prove the following upper bounds for the absolute values
of the remaining sums.
\begin{equation}\label{eq:three-errors}
\begin{array}{lr}
 \text{noncentral elliptic terms}& d_G(h)Z(h)/8,\\
 \text{proper parabolic terms}& d_G(h)Z(h)/(1024h),\\
 \text{nonsimple discrete parameters}& d_G(h)Z(h)/(4h).
\end{array}
\end{equation}

Ta\"ibi \cite[\S4.1.2, pp.~311--312]{T} and Chenevier--Ta\"ibi
\cite[\S1.4, Key fact~2, p.~268]{CT} recover the self-dual counts from
Euler--Poincar\'e characteristics by induction on the degree.
To bound the nonsimple terms in \eqref{eq:three-errors} uniformly
in $h$, we apply the trace formula in smaller ranks and, in
type $C_h$, also to the split group $\SO_{2h}$ when $h$ is even.
Sublists of the positive weights of the trivial representation
need not correspond to trivial coefficients in smaller ranks.
In each rank $n\le h$ we therefore sum over the lists
$X=\{x_1<\cdots<x_n\}\subseteq\mathcal X_G$ of positive
weights defined in Subsection~\ref{subsec:coefficient-systems}.

Let
\[
 \psi=\pi_1[d_1]\boxplus\cdots\boxplus\pi_r[d_r],\qquad r\ge2,
\]
be a discrete parameter with positive weights $X$
(see Subsection~\ref{subsec:spectral-side}).
Using \eqref{eq:string}, write $X_1$ and $X_2$ for the positive
weights of $\pi_1[d_1]$ and of the remaining blocks, respectively.
Then $X=X_1\sqcup X_2$.

Each ordered pair $(X_1,X_2)$ therefore occurs at most once
in the sum over $X$. Dropping the disjointness condition gives,
for nonnegative functions $A,B$ on lists of positive weights
of lengths $a,b$ with $a+b=n$,
\begin{equation}\label{eq:disjoint-sum}
 \sum_{|X|=n}\ \sum_{\substack{X_1\sqcup X_2=X\\ |X_1|=a,\ |X_2|=b}}
 A(X_1)B(X_2)
 \le \left(\sum_{|X_1|=a} A(X_1)\right)
      \left(\sum_{|X_2|=b} B(X_2)\right).
\end{equation}
Fix $h\ge38$ and let $F_n>0$ for $0\le n\le h$.
For a function $f$ on lists of $n$ positive weights, we use
the normalized sum
\[
 \frac{1}{F_n}\sum_{\substack{X\subseteq\mathcal X_G\\ |X|=n}} f(X).
\]
In the proof of Proposition~\ref{spectral}, $f(X)$ counts the
ordered sequences of blocks giving discrete parameters with
positive weights $X$ (see Subsection~\ref{subsec:recursion}).

Dividing \eqref{eq:disjoint-sum} by $F_n$, we obtain on the
right-hand side
\[
 \frac{F_aF_b}{F_n}
 \left(\frac{1}{F_a}\sum_{|X_1|=a} A(X_1)\right)
 \left(\frac{1}{F_b}\sum_{|X_2|=b} B(X_2)\right).
\]
To make the factor $F_aF_b/F_n$ equal to $1$ for every
decomposition $n=a+b$, we require $F_{a+b}=F_aF_b$.
Taking $b=1$ gives $F_n=F_1^n$. We choose $F_h=Z(h)$
to match the factor $Z(h)$ in \eqref{eq:three-errors}.
Thus $F_n=Z(h)^{n/h}$, which we write as
\begin{equation}\label{eq:F}
 \lambda_h=Z(h)^{1/h^2},\qquad F_n=\lambda_h^{hn},\qquad
 \epsilon=\frac1{1024h}.
\end{equation}

In Section~\ref{sec:trace} we deduce the last two bounds in
\eqref{eq:three-errors} from Proposition~\ref{geom} on elliptic
terms. Section~\ref{sec:weights} gives the estimates for $Z(n)$
and the dimensions of the coefficient systems. In
Sections~\ref{sec:lattices}--\ref{sec:sign} we bound the masses of
the centralizers. Section~\ref{sec:combine} proves
Proposition~\ref{geom} and Theorem~\ref{main}.

\subsection*{Acknowledgements}
\addtocontents{toc}{\protect\setcounter{tocdepth}{1}}
Taiwang Deng is supported by the National Natural Science Foundation
of China (Grant No.~12401013) and the Beijing Natural Science
Foundation (Grant No.~1244042).

The authors used ChatGPT (OpenAI) for 
editorial assistance in improving the language, exposition, and notational inconsistencies of the manuscript. All mathematical content and references were verified by the authors, who take full responsibility for the manuscript.

\section{The trace formula and nonsimple parameters}\label{sec:trace}

\subsection{Coefficient systems}\label{subsec:coefficient-systems}
Recall that $h=\lfloor k/2\rfloor\ge38$ in Theorem~\ref{main}.
For $1\le n\le h$, we use the following split groups and sets
of positive weights.
\[
\begin{array}{c|c|c|c|c}
 G&G_n&\mathcal X_G&h_G&d_G(n)\\ \hline
 B&\SO_{2n+1}&\{\tfrac12,\tfrac32,\ldots,h-\tfrac12\}&\tfrac12&\binom n{\lfloor n/2\rfloor}\\
 C&\Sp_{2n}&\{1,2,\ldots,h\}&1&2^n\\
 D&\SO_{2n}&\{1,2,\ldots,h\}&0&\binom n{n/2}
\end{array}
\]
In type $D$, we restrict to even $n$, since the split group
$\SO_{2n}(\R)$ admits discrete series if and only if $n$ is even
\cite[\S4.1.2, p.~307]{T}. We write $G$ for $G_n$ when
the rank is clear. The last column gives the cardinality of a
discrete series packet.

For $X=\{x_1<\cdots<x_n\}\subseteq\mathcal X_G$, let $V=V_G(X)$
be the irreducible algebraic representation of $G_n$ whose
infinitesimal character is represented, in the coordinates of
Ta\"ibi \cite[\S4.1.2, pp.~310--311]{T}, by
\[
 \begin{cases}
  (x_n,\ldots,x_1),&G=B,C,\\
  (x_n,\ldots,x_2,\pm x_1),&G=D.
 \end{cases}
\]
In type $D$ the two choices of sign give representations $V^+$
and $V^-$ of the same dimension and yield the same trace
$T_G(X)$ in \eqref{eq:trace}, as we show below.
We write the coordinates of the half-sum
of the positive roots in increasing order as
\[
 \rho_{G,n}=(h_G,h_G+1,\ldots,h_G+n-1).
\]

\begin{samepage}
By Weyl's dimension formula,
\begin{equation}\label{eq:weyl}
 W_G(X)=\prod_{i=1}^n x_i^{[G\ne D]}
              \prod_{i<j}(x_j^2-x_i^2),\qquad
 D_G(X)=\dim V=\frac{W_G(X)}{W_G(\rho_{G,n})}.
\end{equation}
Here $[P]=1$ if the statement $P$ is true and $[P]=0$ otherwise.
Thus $[G\ne D]=0$ in type $D$, and the first product is then $1$.
Although $\rho_{D,n}$ contains zero, every $X$ in our sums
consists of positive weights.
\end{samepage}

\subsection{The spectral side}\label{subsec:spectral-side}
Let $K_\infty$ be a maximal compact subgroup of $G(\R)$,
$\mathfrak g$ the complexified Lie algebra, and
$\mathcal A_{\rm disc}$ the space of automorphic forms in the
discrete spectrum of $G(\Q)\backslash G(\A_\Q)$.
Let $V^*$ denote the contragredient of $V=V_G(X)$ defined in
Subsection~\ref{subsec:coefficient-systems}.
Put
\begin{equation}\label{eq:trace}
 T_G(X)=\sum_q(-1)^q\dim H^q\!\left(\mathfrak g,K_\infty;
        \mathcal A_{\rm disc}^{G(\widehat{\Z})}\otimes V^*\right).
\end{equation}
In type $D$, realize $G=\SO_{2n}$ using the quadratic form
$\sum_{i=1}^n u_i v_i$. Let $\sigma$ be conjugation by the
isometry interchanging $u_n$ and $v_n$ and fixing the other
coordinates. On the diagonal torus, $\sigma$ inverts the last
coordinate, so we obtain $V^-\simeq V^+\circ\sigma$.
The isometry is integral and orthogonal for the Euclidean metric.
Thus $\sigma$ preserves $G(\widehat{\Z})$ and the standard maximal
compact subgroup $K_\infty=G(\R)\cap\mathrm O(2n)$.

Recall that the discrete spectrum of
\[
 L^2(G(\Q)\backslash G(\A))
\]
is the closed span of its irreducible closed $G(\A)$-subrepresentations.
It decomposes as a Hilbert direct sum of such subrepresentations.
Pullback by $\sigma$ preserves the discrete spectrum since it
conjugates right translation by $g$ to right translation by
$\sigma(g)$. For $F\in\mathcal A_{\rm disc}^{G(\widehat{\Z})}
\otimes(V^+)^*$, put $\sigma^*F=F\circ\sigma$. Then
\[
 Y\cdot(\sigma^*F)=\sigma^*((d\sigma\,Y)\cdot F),
 \qquad Y\in\mathfrak g,
\]
where the action on the left uses $(V^-)^*$. Since $d\sigma$
also preserves brackets, the map on relative cochains
\[
 (\sigma^*c)(Y_1,\ldots,Y_q)
   =\sigma^*\bigl(c(d\sigma\,Y_1,\ldots,d\sigma\,Y_q)\bigr)
\]
commutes with the differential. As $\sigma^2=1$, the two
complexes are isomorphic. Hence the dimensions in
\eqref{eq:trace} agree in every degree. For the corresponding
invariance on the geometric side, see Ta\"ibi
\cite[\S3.3.4, p.~303, immediately before Theorem~3.3.5]{T}.

We take the trace formula and its spectral expansion from
\cite[(3.1.1), (3.3.1), Theorems~3.3.3--3.3.5, (4.1.1)
and (4.1.2)]{T} with the real packet comparison of
\cite[Theorem~1.1, p.~1026]{AMR}.
For the level-one formulation see also \cite[\S1.4, Key fact~2, p.~268]{CT}.
In that expansion a discrete parameter is an unordered sum
of distinct blocks $\pi[d]$ of the required type.
Here $\pi$ is self-dual cuspidal of level one and $[d]$
is the $d$-dimensional irreducible representation of Arthur's
$\mathrm{SL}_2$. In even orthogonal type take parameters up
to the outer action.
A parameter is \emph{simple} if it consists of a single block
$\pi[1]$. Write $t_G(\psi,X)$ for the contribution of a
discrete parameter $\psi$ with positive weights $X$ to
\eqref{eq:trace}. Thus
\[
 T_G(X)=\sum_{\psi\ {\rm simple}} t_G(\psi,X)
                +\sum_{\psi\ {\rm nonsimple}}t_G(\psi,X).
\]

\begin{lemma}\label{packets}
\textup{(i)} For every discrete parameter $\psi$,
$\lvert t_G(\psi,X)\rvert\le2d_G(n)$.

\smallskip\noindent
\textup{(ii)} For simple parameters $\psi$, the sign of
$t_G(\psi,X)$ is independent of $\psi$, and
\[
 t_G(\psi,X)=(-1)^{n(n+1)/2}d_G(n)\quad(G=B,C),\qquad
 |t_D(\psi,X)|\ge d_D(n)/2 .
\]
\end{lemma}
\begin{proof}
Let $T$ be a maximal torus of $G$ with $T(\R)$ compact and
contained in $K_\infty$. Put
\[
 W=N_{G(\C)}(T(\C))/T(\C),\qquad
 W_c=N_{K_\infty}(T(\R))/T(\R).
\]
By Ta\"ibi \cite[\S4.2.1, pp.~313--315]{T}, $W_c\backslash W$
is parametrized by sign vectors in $\{\pm1\}^n$. In type $C$
all sign vectors occur. In types $B,D$ the coordinates split
into two sets of sizes $\lceil n/2\rceil$ and $\lfloor n/2\rfloor$
with equally many minus signs in each. Reversing the signs in
the second set gives a bijection with the vectors having exactly
$\lfloor n/2\rfloor$ minus signs. Hence
\[
 |W_c\backslash W|=d_G(n)=
 \begin{cases}
  2^n& (G=C),\\
  \binom n{\lfloor n/2\rfloor}&(G=B,D).
 \end{cases}
\]

For a simple parameter the component group in the multiplicity
formula is trivial. Each discrete series contributes
$(-1)^{\dim(G(\R)/K_\infty)/2}$ by \cite[\S4.1.2, p.~311]{T}.

For a general parameter $\psi$, consider the real Arthur packet
with the infinitesimal character of $V$. Since this character is
regular, the packet agrees with the Adams--Johnson packet
by \cite[Theorem~1.1, p.~1026]{AMR}. Let $L\supset T$ be the Levi
subgroup in this construction and put $W_L=N_{L(\C)}(T(\C))/T(\C)$.
Consider the projection
\[
 q:W_c\backslash W\longrightarrow W_c\backslash W/W_L,\qquad
 W_cw\longmapsto W_cwW_L.
\]
By Ta\"ibi \cite[\S4.2.2, pp.~318--319]{T}, the representations
$\pi_u$ in the packet are indexed by the double cosets $u$.
For each $u$, the formula following (4.2.1) in \cite[p.~320]{T} gives
\[
 \left|\sum_j(-1)^j\dim H^j(\mathfrak g,K_\infty;
                    \pi_u\otimes V^*)\right|
 =\#\{W_cw:W_cwW_L=u\}=|q^{-1}(u)|.
\]
By Arthur's multiplicity formula at level one
\cite[Theorem~4.1.2 and equation~(4.1.2), p.~307]{T},
the sum for $\psi$ runs over the set $U$ of double cosets $u$
for which the character $\langle\cdot,\pi_u\rangle$ pulls back
to $\epsilon_\psi$ under the natural map of component groups
$\mathcal S_\psi\to\mathcal S_{\psi_\infty}$.
Since the fibres are disjoint,
\[
 \sum_{u\in U}|q^{-1}(u)|\le |W_c\backslash W|=d_G(n).
\]
In type $D$ one averages over an outer orbit of size at most two
and the global multiplicity is at most two
\cite[Theorem~4.1.2 and the discussion following (4.1.2),
pp.~307--308]{T}.
Since $x_1>0$, the two last signs give distinct infinitesimal
characters. For a simple parameter at least one of the two terms
in the average gives the full packet.
\end{proof}

\subsection{The elliptic estimate}\label{subsec:elliptic}
By Ta\"ibi \cite[(3.3.1), p.~297, and Theorems~3.3.3--3.3.5,
pp.~301--303]{T}, the trace
$T_G(X)$ in \eqref{eq:trace} satisfies
\begin{equation}\label{eq:trace-decomposition}
 T_G(X)=E_G(X)+\sum_{[M]}T_M(X).
\end{equation}
Here $E_G(X)$ is the elliptic part. The sum runs over the orbits
$[M]$ of the Weyl group $W(T_0,G)$ on the proper Levi subgroups
of $G$ containing a fixed split maximal torus $T_0$ over $\Q$.
Each $T_M(X)$ is the sum of the parabolic terms attached to the
Levi subgroups in $[M]$.

Let $[\gamma]$ run over the
$G(\Q)$-conjugacy classes of semisimple $\gamma\in G(\Q)$ lying
in a compact maximal torus of $G(\R)$. At level one we may restrict
the sum to the finitely many classes for which $\gamma$ is conjugate
in $G(\Q_p)$ to an element of $K_p=G(\Z_p)$ for every prime $p$.
For each $[\gamma]$, let $I=\operatorname{Cent}_G(\gamma)^\circ$
be the identity component of the centralizer of $\gamma$.
By Ta\"ibi \cite[\S\S3.1.2--3.1.3, (3.1.1), pp.~279--280]{T},
\begin{equation}\label{eq:elliptic-sum}
\begin{aligned}
 E_G(X)&=\sum_{[\gamma]}E_{G,[\gamma]}(X),\\
 E_{G,[\gamma]}(X)
 &=\frac{\vol(I(\Q)\backslash I(\A))}
         {|\operatorname{Cent}_G(\gamma)(\Q)/I(\Q)|}
   \tr(\gamma\mid V_G(X)).
\end{aligned}
\end{equation}
The volume uses counting measure on $I(\Q)$, the signed
Euler--Poincar\'e measure on $I(\R)$ and, on $I(\Q_p)$, the measure
\[
 d\mu_{\gamma,p}=
 \left(\int_{I(\Q_p)\backslash G(\Q_p)}
 \mathbf1_{K_p}(g^{-1}\gamma g)\,d\dot g\right)d\mu_p,
 \qquad d\dot g=dg/d\mu_p.
\]
Here $\vol_{dg}(K_p)=1$ and $d\mu_p$ is any Haar measure on $I(\Q_p)$.

Separating the central classes gives
\[
 E_G^{c}(X)=\sum_{\gamma\in Z(G)(\Q)}E_{G,[\gamma]}(X),\qquad
 U_G(X)=\sum_{\substack{[\gamma]\\\gamma\notin Z(G)(\Q)}}
             |E_{G,[\gamma]}(X)|.
\]
Here $Z(G)(\Q)=\{1\}$ in type $B$ and $\{1,-1\}$ in types $C,D$.
Thus
\[
 |E_G(X)-E_G^{c}(X)|\le U_G(X).
\]
We take $E_G(\varnothing)=d_G(0)=1$.

The following proposition provides the elliptic estimates needed in
Lemma~\ref{lem:proper} and Proposition~\ref{spectral}.
We defer its proof to Section~\ref{sec:combine}.
Recall from \eqref{eq:F} that for fixed $h\ge38$ we set
\[
 F_n=Z(h)^{n/h}\quad(0\le n\le h),\qquad
 \epsilon=\frac{1}{1024h}.
\]

\begin{proposition}\label{geom}
If $1\le n<h$, or $G=D$ and $n=h$, then
\[
 \sum_{|X|=n} U_G(X)\le d_G(n)\epsilon F_n,\qquad
 \sum_{|X|=n}|E_G(X)|\le 2d_G(n)\epsilon F_n.
\]
If $G=B,C$ and $n=h$, then $X=\mathcal X_G$ and
\[
 \frac{|E_G^{c}(X)|}{d_G(h)}=2Z(h)\prod_{j=1}^h\zeta(2j),
 \qquad \frac{U_G(X)}{d_G(h)}<\frac{Z(h)}8 .
\]
\end{proposition}

\subsection{Proper parabolic terms}
All logarithms without a subscript are natural.

\begin{lemma}\label{lem:F1-lower}
For every integer $h\ge38$ we have
\[
 \lambda_h>\frac{h}{\pi e^{3/2}},\qquad
 F_1=Z(h)^{1/h}>2^{29h/20}.
\]
\end{lemma}
\begin{proof}
Put $f(x)=2x\log(x/(\pi e))$ for $x>0$ and $f(0)=0$.
Stirling's lower bound gives
$\log g(2j)\ge f(j)-\tfrac12\log(j/\pi)$.
By convexity of $f$ and $n!\le((n+1)/2)^n$, we obtain
\begin{equation}\label{eq:stirling-lower}
\begin{aligned}
 \log Z(n)
 &\ge \int_0^n f(x)\,dx+\frac{f(n)}2-\frac12\log\frac{n!}{\pi^n}\\
 &\ge n^2\log\frac{n}{\pi e^{3/2}}
      +n\left(\frac12\log\frac{2n^2}{\pi(n+1)}-1\right).
\end{aligned}
\end{equation}
For $h\ge38$ we have $2h^2/(\pi(h+1))\ge 2\cdot38^2/(39\pi)>e^{31/10}$.
Taking $n=h$ and using $e^x\ge1+x$ and $\pi e^{3/2}<141/10$ gives
\[
 \lambda_h>\frac{h}{\pi e^{3/2}}e^{11/(20h)}
 >\frac{20h+11}{282}>2^{29/20}.
\]
The second bound follows from $F_1=\lambda_h^h$ by \eqref{eq:F}.
\end{proof}

\begin{lemma}\label{lem:proper}
For $1\le n\le h$ we have
\[
 \sum_{|X|=n}\frac{|T_G(X)-E_G(X)|}{d_G(n)}\le \epsilon F_n.
\]
\end{lemma}
\begin{proof}
By \eqref{eq:trace-decomposition},
\[
 |T_G(X)-E_G(X)|
 =\left|\sum_{[M]}T_M(X)\right|
 \le\sum_{[M]}|T_M(X)|.
\]
By Ta\"ibi \cite[Theorems~3.3.3--3.3.5]{T}, each nonzero proper
parabolic term comes from a Levi subgroup of the form
\[
 \GL_1^a\times\GL_2^c\times G_{n-b},\qquad b=a+2c>0.
\]
In each summand, one weight of $X$ is assigned to each $\GL_1$
and an unordered pair to each $\GL_2$, with no weight used twice.
Let $Y$ be the set obtained by deleting these $b$ weights from $X$.
If $b<n$, the remaining factor $G_{n-b}$ is of the same type as
$G_n$, and its elliptic term is $E_G(Y)$ with positive weights $Y$.
If $b=n$, this term is $E_G(\varnothing)=1$.

Let $\eta$ denote the scalar determined by the weights assigned
to the $\GL_1$-factors. In each summand, $\eta$ multiplies the
product of $E_G(Y)$ and the $c$ factors arising from $\GL_2$.
Ta\"ibi's formulas for $\eta^{(B)},\eta^{(C)},\eta^{(D)}$
\cite[\S3.3.4, pp.~301--302]{T} give
\[
 \begin{array}{ll}
 G=B: & |\eta|\le 2^{-(a+1)}\cdot 2(\sqrt{2})^a=2^{-a/2},\\
 G=C: & \eta\in\{0,\pm1\},\\
 G=D: & \eta\in\{0,\tfrac12,1\}.
 \end{array}
\]
For the first bound we used $|1\pm i|=\sqrt{2}$ and
$|\operatorname{Tr}_{\Q(i)/\Q}(z)|\le 2|z|$ for $z\in\Q(i)$.
Thus $|\eta|\le1$ in all three cases.

Let $\{x_i,x_j\}\subseteq X$ be one of the $c$ unordered pairs
assigned above to the $\GL_2$-factors. Order the two weights
so that $x_i<x_j$ and put
\[
 l_\pm=\frac{x_j\pm x_i-1}{2},\qquad
 l_\pm+\tfrac12=\frac{x_j\pm x_i}{2}.
\]
For $\mathrm{PGL}_2\simeq\SO_3$, a coefficient system of highest
weight $l$ has positive weight $l+\tfrac12$. Thus the pair
contributes \cite[\S3.3.4, Theorems~3.3.3--3.3.5]{T}
\[
 \begin{cases}
 E_B(\{l_-+\tfrac12\})-E_B(\{l_++\tfrac12\}),&G=B,C,\\
 E_B(\{l_-+\tfrac12\})+E_B(\{l_++\tfrac12\}),&G=D,
 \end{cases}
\]
where we omit the term involving $l_\pm$ if $l_\pm\notin\Z$,
as in \cite[\S3.3.4, p.~301]{T}. The positive weights
$l_\pm+\tfrac12$ of the remaining terms are distinct and belong
to $\mathcal X_B$. Hence Proposition~\ref{geom} in rank one gives
\[
 \sum_{\pm\,:\,l_\pm\in\Z}
 |E_B(\{l_\pm+\tfrac12\})|\le 2\epsilon F_1<F_1.
\]
For fixed $Y$, there are at most $h^b$ choices for $X\setminus Y$
and at most $b^b$ involutions on $X\setminus Y$. Since
$d_G(n-b)\le d_G(n)$, Proposition~\ref{geom} gives
\[
\begin{aligned}
 \sum_{|X|=n}\frac{|T_G(X)-E_G(X)|}{d_G(n)F_n}
 &\le\sum_{b=1}^n h^{2b}
      \frac{F_{n-b}F_1^{\lfloor b/2\rfloor}}{F_n}\\
 &\le\sum_{b\ge1}\left(h^2 2^{-18h/25}\right)^b<\epsilon .
\end{aligned}
\]
For the second inequality, \eqref{eq:F} and Lemma~\ref{lem:F1-lower} give
\[
 \frac{F_{n-b}F_1^{\lfloor b/2\rfloor}}{F_n}
 =F_1^{-\lceil b/2\rceil}\le 2^{-18hb/25}.
\]
The last inequality follows since
$h^3 2^{-18h/25}$ decreases for $h\ge38$ and its value at
$38$ is less than $1/2048$.
\end{proof}

\subsection{The weights of a block}
Let $\pi[d]$ be a block of a discrete parameter $\psi$ for $G_n$.
We say that $\pi$ has \emph{type $T_j$} if $\pi[1]$ is a simple
parameter for the split group $T_j$ of type $T\in\{B,C,D\}$ and
rank $j$. The group $T_j$ attached to $\pi[1]$ may differ from
the ambient group $G_n$ of the full parameter $\psi$.

Write $m_T(j)=2j+[T=C]$. For $j\ge1$, $\pi$ is a self-dual
cuspidal representation of $\GL_{m_T(j)}(\A)$ of level one,
as in Ta\"ibi \cite[\S4.1.2, pp.~310--311]{T}.
\[
\begin{array}{c|c|c|c}
 T_j & \text{split group} & m_T(j) & \text{self-duality of }\pi\\ \hline
 B_j & \SO_{2j+1} & 2j   & \text{symplectic}\\
 C_j & \Sp_{2j}   & 2j+1 & \text{orthogonal}\\
 D_j & \SO_{2j}   & 2j   & \text{orthogonal}
\end{array}
\]
We assign type $C_0$ to the trivial character of $\GL_1(\A)$.
Let $0<y_1<\cdots<y_j$ be the positive weights of $\pi$.
The full set of weights of $\pi$ is $\{\pm y_i:1\le i\le j\}$,
together with $0$ if $T=C$. In $\pi[d]$, each weight $y$ of
$\pi$ is replaced by
\begin{equation}\label{eq:string}
 \left\{y-\frac{d-1}{2}+i:0\le i<d\right\}.
\end{equation}
The block $\pi[d]$ has degree $d\,m_T(j)$. If $\psi=\pi[d]$,
then $d\,m_T(j)=m_G(n)$.
In this case, the following table gives the possible types $T$
of $\pi$ according to the ambient type $G$ and the parity of $d$
\cite[\S4.1.2, item~4, p.~310]{T}.
\[
\begin{array}{c|cc}
 G&d\ \text{odd}&d\ \text{even}\\ \hline
 C&C&\text{none}\\
 B&B&D,\ C\\
 D&D&B
\end{array}
\]
For several blocks in type $C$, exactly one block has odd degree,
since there is exactly one zero. We put it first and apply the row
for $D$ to the other blocks. In types $B,D$ we apply the
corresponding row to every block. In type $D$, the $n$
positive weights in $X$ and their negatives account for all
$2n$ weights, so no block can have weight zero.

By Ta\"ibi \cite[\S4.1.2, item~4, p.~310]{T}, every block in the
row for $D$ has degree divisible by $4$. Since $m_D(n)=2n$,
every group of type $D$ arising in the recursion has even rank.

\begin{lemma}\label{centres}
Let $\pi[d]$ be a block of a discrete parameter for $G_n$ with
positive weights $X\subseteq\mathcal X_G$, and let $\pi$ have type $T_j$.
The positive weights of $\pi$ belong to $\mathcal X_T$, where $T\in\{B,C,D\}$ is the type of the group \(T_j\).
For fixed $T_j$ and $d$, the positive weights of $\pi$
and those of $\pi[d]$ determine one another.
\end{lemma}
\begin{proof}
Let $y$ be a positive weight of $\pi$. By \eqref{eq:string},
the weights arising from $y$ and $-y$ are obtained by adding
$0,1,\ldots,d-1$ to $y-\tfrac{d-1}{2}$ and $-y-\tfrac{d-1}{2}$,
respectively. The two starting values differ by a positive
integer $2y$, since all weights of $\psi$ lie in $\tfrac12+\Z$
for $G=B$ and in $\Z$ for $G=C,D$. If $2y\le d-1$, then
\[
 -y-\frac{d-1}{2}+2y=y-\frac{d-1}{2}
\]
would occur in both lists, contrary to regularity.
Thus $-y+\tfrac{d-1}{2}<y-\tfrac{d-1}{2}$, and hence
\[
 0<y-\frac{d-1}{2}\le y+\frac{d-1}{2}\le h .
\]
By the table, $y\in\tfrac12+\Z$ for $T=B$ and $y\in\Z$
for $T=C,D$. Hence $y\in\mathcal X_T$.

By \eqref{eq:string}, the set of positive weights of $\pi[d]$ is
\[
 \left(\bigsqcup_{i=1}^j
 \left\{y_i-\frac{d-1}{2}+r:0\le r<d\right\}\right)
 \sqcup
 \begin{cases}
  \{1,\ldots,(d-1)/2\}, & T=C,\ d\text{ odd},\\
  \{r-\tfrac12:1\le r\le d/2\}, & T=C,\ d\text{ even},\\
  \varnothing, & T=B,D.
 \end{cases}
\]
For $T=C$, the additional $\lfloor d/2\rfloor$ positive weights
arise from the weight $0$ of $\pi$.

Conversely, remove these additional weights if $T=C$ and write
the remaining weights as $u_1<\cdots<u_{jd}$. The $j$ lists
are disjoint by regularity and each consists of $d$ consecutive
weights in $\mathcal X_G$. Thus the list arising from $y_i$ runs
from $u_{(i-1)d+1}$ to $u_{id}$, so
\[
 y_i=\tfrac12\bigl(u_{(i-1)d+1}+u_{id}\bigr),\quad 1\le i\le j.
\]
\end{proof}

\subsection{The recursion}\label{subsec:recursion}
For $1\le n\le h$, let $S_G(n)$ count the ordered lists
$(\pi_1[d_1],\ldots,\pi_r[d_r])$ whose sum is a discrete parameter
for $G_n$ with positive weights $X\subseteq\mathcal X_G$, $|X|=n$.
In types $B,D$ we allow all orderings. In type $C$ we require
the unique block of odd degree to come first. Since the blocks
are distinct, a parameter with $r$ blocks is counted $r!$ times
in types $B,D$ and $(r-1)!$ times in type $C$.

Let $R_G^*(n)$ be the number of these ordered lists that give
nonsimple parameters. These lists fall into two cases.
\begin{enumerate}
 \item[\textup{(i)}] $r=1$ and $d_1>1$.
 \item[\textup{(ii)}] $r\ge2$, including the case $d_1=\cdots=d_r=1$.
\end{enumerate}

We set $S_D(n)=0$ for odd $n$. In rank zero,
the empty list gives $S_B(0)=S_D(0)=1$, and the trivial character
of type $C_0$ gives $S_C(0)=1$.

\begin{proposition}\label{spectral}
For $G=B,C$ we have $R_G^*(h)\le F_h/(8h)$.
\end{proposition}
\begin{proof}
Put $\delta=1/(8h)=128\epsilon<1$. We prove by induction on $n\ge1$ that
\begin{equation}\label{eq:induct}
 S_G(n)\le
 \begin{cases}
  \delta F_n/4 & G=B,\ n<h,\quad\text{or}\quad G=D,\ n\le h,\\
  \delta F_n   & G=C,\ n<h.
 \end{cases}
\end{equation}
We treat $D$ first at each rank.

\smallskip\noindent
\emph{(i) One block of length $d>1$.}
Fix $T$ and $d$. If $\pi$ has type $T_j$, then
$d(2j+[T=C])=m_G(n)$ uniquely determines $j$, which satisfies $j<n$.

For $j\ge1$, Lemma~\ref{centres} places the positive weights of
$\pi$ in $\mathcal X_T$. Thus $\pi[1]$ is among the simple
parameters counted by $S_T(j)$. For fixed $d$, the map
$\pi[d]\mapsto\pi[1]$ is injective, so \eqref{eq:induct} bounds
the number of such blocks by $S_T(j)\le F_j\le F_{n-1}$.
For $j=0$, only the trivial character occurs and $S_C(0)=F_0=1$.

There are at most three choices for $T$ and
$2\le d\le m_G(n)\le 2h+1$. Summing over $T,d$ and using
\eqref{eq:F} and Lemma~\ref{lem:F1-lower}, we obtain the bound
\[
 3(2h+1)F_{n-1}
 =3(2h+1)\frac{F_n}{F_1}
 <3(2h+1)2^{-29h/20}F_n<\epsilon F_n.
\]
The last inequality holds since $3072h(2h+1)2^{-29h/20}$ is
decreasing for $h\ge38$ and is less than $1$ at $h=38$.

\smallskip\noindent
\emph{(ii) Several blocks.}
For $r\ge2$, let $a$ be the number of positive weights of
$\pi_1[d_1]$. In types $B,D$, there are at most $S_G(a)$ choices
for $\pi_1[d_1]$ and at most $S_G(n-a)$ choices for the ordered
list $(\pi_2[d_2],\ldots,\pi_r[d_r])$. In type $C$, the first
block gives a parameter for $C_a$ and the remaining blocks give
one for $D_{n-a}$. The corresponding bounds are $S_C(a)$ and
$S_D(n-a)$. If $a=0$, the first block is necessarily
$\mathbf1[1]$, leaving at most $S_D(n)$ choices.
Summing over $a$ and adding the bound in part~\textup{(i)} gives
\[
 R_G^*(n)\le\epsilon F_n+
 \begin{cases}
 \displaystyle\sum_{a=1}^{n-1}S_G(a)S_G(n-a),&G=B,D,\\[3pt]
 \displaystyle S_D(n)+\sum_{a=1}^{n-1}S_C(a)S_D(n-a),&G=C .
 \end{cases}
\]
By $F_aF_{n-a}=F_n$ and $h\delta=1/8$,
\begin{equation}\label{eq:nonsimple}
 \frac{R_G^*(n)}{F_n}\le
 \begin{cases}
 \epsilon+h\delta^2/16=2\epsilon,&G=B,D,\\
 \epsilon+h\delta^2/4+\delta/4=37\epsilon,&G=C.
 \end{cases}
\end{equation}

\smallskip\noindent
\emph{(iii) Simple parameters.}
For $G=D$ and odd $n$, we have $S_D(n)=0$ by convention.
In the remaining cases of \eqref{eq:induct}, Proposition~\ref{geom}
and Lemma~\ref{lem:proper} give
\[
 \sum_{|X|=n}\frac{|T_G(X)|}{d_G(n)}\le
 (2\epsilon+\epsilon)F_n=3\epsilon F_n.
\]
Put $c_B=c_C=1$ and $c_D=1/2$. Each simple parameter is counted
once in $S_G(n)-R_G^*(n)$. By Lemma~\ref{packets}\textup{(ii)},
the simple parameters contribute with the same sign and each
contribution has absolute value at least $c_Gd_G(n)$. Hence
\[
\begin{aligned}
 c_G\bigl(S_G(n)-R_G^*(n)\bigr)
 &\le \frac1{d_G(n)}\sum_{|X|=n}
       \left|\sum_{\psi\ {\rm simple}}t_G(\psi,X)\right|\\
 &\le \frac1{d_G(n)}\sum_{|X|=n}
       \left(|T_G(X)|+\sum_{\psi\ {\rm nonsimple}}|t_G(\psi,X)|\right)\\
 &\le 3\epsilon F_n+2R_G^*(n).
\end{aligned}
\]
The second inequality is the triangle inequality. The last follows
from $|t_G(\psi,X)|\le 2d_G(n)$ in Lemma~\ref{packets}\textup{(i)}
since $R_G^*(n)$ counts each nonsimple parameter at least once.
Rearranging and using \eqref{eq:nonsimple}, we obtain
\[
 \frac{S_G(n)}{F_n}
 \le \frac{3\epsilon}{c_G}
    +\left(1+\frac2{c_G}\right)\frac{R_G^*(n)}{F_n}
 \le
 \begin{cases}
 9\epsilon<\delta/4,&G=B,\\
 114\epsilon<\delta,&G=C,\\
 16\epsilon<\delta/4,&G=D.
 \end{cases}
\]
This proves \eqref{eq:induct}. For $B_h,C_h$, steps (i) and (ii)
now give $R_G^*(h)\le37\epsilon F_h<\delta F_h$.
\end{proof}

\section{Estimates for the central terms and the coefficients}\label{sec:weights}

\subsection{The product of gamma factors}
Recall $Z(n)$ and $\lambda_h$ from \eqref{eq:mass} and
\eqref{eq:F}.
\begin{lemma}\label{scale}
For $1\le n\le h$ one has
\[
 Z(n)\le\lambda_h^{n^2}(n/h)^{9n^2/10},\qquad
 \lambda_h>\frac{h}{\pi e^{3/2}}>\frac h{10\sqrt2},
 \qquad \log_2\lambda_h>\frac{29}{20}.
\]
For $38\le K\le h$,
$h\log_2\lambda_h-K\log_2\lambda_K\ge\tfrac{27}{10}(h-K)$.
\end{lemma}
\begin{proof}
Put
\[
 w_j=\frac{\log g(2j)}{2j-1},\qquad
 f_j=\frac{\log Z(j)}{j^2}=\frac1{j^2}\sum_{\ell=1}^j(2\ell-1)w_\ell .
\]
Stirling's upper bound with remainder $1/(24j)$ gives
\[
 w_j\le\log\frac{j}{\pi e}
  +\frac{\tfrac12\log(j/\pi)-1+1/(24j)}{2j-1}
 \le\log\frac{j}{\pi e}+\frac1{20}.
\]
where the last inequality follows from
$\log(j/\pi)\le\log(5/\pi)+(j-5)/5$.
By the gamma recurrence,
\[
 (2j+1)(w_{j+1}-w_j)=2+\log(1+1/(2j))
                 -2\bigl(w_j-\log(j/(\pi e))\bigr).
\]
For $j\le8$, the numerator of the correction in the first
upper bound for $w_j$ is at most $-9/20$. Thus
\[
 w_{j+1}-w_j\ge\frac{1}{2j+1}
 \begin{cases}
 2+1/(3j)+9/(10(2j-1)),&1\le j\le8,\\
 19/10,& j\ge9
 \end{cases}
 \ \ge\frac9{10j}.
\]
For $j\ge2$, summing the differences gives
\[
 w_j-f_{j-1}
 =\frac1{(j-1)^2}\sum_{\ell<j}\ell^2(w_{\ell+1}-w_\ell)
 \ge\frac9{20}\frac{j}{j-1}.
\]
By convexity of $1/x$,
\begin{equation}\label{eq:scale-difference}
 f_j-f_{j-1}=\frac{2j-1}{j^2}(w_j-f_{j-1})
 \ge\frac9{20}\left(\frac1{j-1}+\frac1j\right)
 \ge\frac9{10}\log\frac{j}{j-1}
\end{equation}
Summing from $n+1$ to $h$ gives the first assertion.
The bounds for $\lambda_h$ follow from Lemma~\ref{lem:F1-lower}
and $\pi e^{3/2}<10\sqrt2$.
Finally, for $j>38$, \eqref{eq:scale-difference} gives
\[
 jf_j-(j-1)f_{j-1}=f_{j-1}+j(f_j-f_{j-1})
 \ge\frac{29}{20}\log 2+\frac9{10}>\frac{27}{10}\log2.
\]
Sum over $K<j\le h$.
\end{proof}

\subsection{An orthogonality calculation}
For integers $0\le d<m$, let $p_d$ be the unique monic polynomial
of degree $d$ satisfying
\[
 \sum_{x=0}^{m-1}p_d(x)x^j=0,\qquad 0\le j<d.
\]
Denote its squared norm with respect to counting measure on
$\{0,\ldots,m-1\}$ by
\[
 h_d(m):=\sum_{x=0}^{m-1}p_d(x)^2.
\]

\begin{lemma}\label{lem:grid}
For $0\le d<m$ we have
\[
 h_d(m)=\frac{(d!)^2}{\binom{2d}d}\binom{m+d}{2d+1}
       =\frac{m\prod_{\ell=1}^d(m^2-\ell^2)}
                    {(2d+1)\binom{2d}d^2}.
\]
\end{lemma}
\begin{proof}
Let $\Delta f(x)=f(x+1)-f(x)$ and
$\nabla f(x)=f(x)-f(x-1)$. The polynomial
\[
 q_d(x)=\frac{d!}{\binom{2d}d}
        \Delta^d\left[\binom xd\binom{x-m}d\right]
\]
is monic since $\Delta^dx^{2d}$ has leading coefficient
$(2d)!/d!$. The product inside the brackets vanishes at
$0,\ldots,d-1$ and $m,\ldots,m+d-1$. Expanding the difference
and using $\binom{x-m}d=(-1)^d\binom{m+d-1-x}d$, we obtain
\[
 \sum_{x=0}^{m-1}q_d(x)f(x)
 =\frac{d!}{\binom{2d}d}
   \sum_{x=d}^{m-1}\binom xd\binom{m+d-1-x}d\,\nabla^df(x).
\]
For $\deg f<d$ the right-hand side vanishes, so $q_d=p_d$.
For $f=p_d$, use
$\nabla^dp_d=d!$ and
$\sum_{x=d}^{m-1}\binom xd\binom{m+d-1-x}d=\binom{m+d}{2d+1}$.
\end{proof}

\subsection{The sum of dimensions}
\begin{proposition}\label{dimension}
For the type $G$ under consideration, let
$\mathcal D_n(h)=4^{-n[G=D]}\sum_{|X|=n}D_G(X)$,
where $D_G(X)$ is defined in \eqref{eq:weyl}. Put $M=2h+1$. Then
\[
 \mathcal D_n(h)\le
 \min\left\{4^{n(h-n)},\
 \sqrt{\binom{h}{n}}
 \left(\frac{9M}{16n}\right)^{n^2}
 \left(e\sqrt{\frac{M(n+1)}{2\pi n^2}}\right)^n
 \exp\left(-\frac{n^4}{3M^2}\right)\right\}.
\]
\end{proposition}
\begin{proof}
\emph{(i) The first bound.}
For $G=B,C$ and $X=\{x_1<\cdots<x_n\}\subseteq\mathcal X_G$,
let $\lambda=(\lambda_1,\ldots,\lambda_n)$ be the highest weight
of the irreducible algebraic representation $V_G(X)$ of $G_n$
defined in Subsection~\ref{subsec:coefficient-systems}.
By Ta\"ibi \cite[\S4.1.2, pp.~310--311]{T}, subtracting the coordinates
of $\rho_{G,n}$ in decreasing order from $(x_n,\ldots,x_1)$ gives
\[
 \lambda_i=x_{n+1-i}-(h_G+n-i),\qquad 1\le i\le n.
\]
Since $\mathcal X_G=\{h_G,h_G+1,\ldots,h_G+h-1\}$, the
$\lambda_i$ are integers and $x_{i+1}-x_i\ge1$. Hence
\[
 h-n\ge x_n-(h_G+n-1)=\lambda_1\ge\cdots\ge
 \lambda_n=x_1-h_G\ge0.
\]
Thus the Young diagram of $\lambda$ has at most $n$ rows and
at most $h-n$ columns. Put $j_i=\#\{r:\lambda_r\ge i\}$ for
$1\le i\le h-n$. Since $\lambda_r=\#\{i:j_i\ge r\}$, the column
heights $n\ge j_1\ge\cdots\ge j_{h-n}\ge0$ determine $X$.

Let $U$ be the standard representation of $G_n$. By Fulton--Harris
\cite[Theorems~19.14 and~17.5]{FH}, $\bigwedge^j U$ contains a
highest weight vector of weight $(1^j,0^{n-j})$ for $1\le j\le n$.
Taking one such vector for each nonzero column gives a tensor
of highest weight $\sum_{i:j_i>0}(1^{j_i},0^{n-j_i})=\lambda$.
By \cite[Proposition~14.13(ii)]{FH}, we obtain
\[
 V_G(X)\ \lhook\joinrel\longrightarrow\
 \bigotimes_{i=1}^{h-n}\bigwedge^{j_i}U.
\]
Since $\dim U=2n+1$ in type $B$ and $2n$ in type $C$, we obtain
\[
 D_G(X)=\dim V_G(X)\le\prod_{i=1}^{h-n}\binom{\dim U}{j_i}
          \le\prod_{i=1}^{h-n}\binom{2n+1}{j_i}.
\]
Each tuple of column heights occurs at most once. Dropping the
ordering condition on the $j_i$ gives
\[
 \sum_{|X|=n}D_G(X)
 \le\sum_{j_1,\ldots,j_{h-n}=0}^{n}
       \prod_{i=1}^{h-n}\binom{2n+1}{j_i}
 =\left(\sum_{j=0}^n\binom{2n+1}{j}\right)^{h-n}.
\]
Pairing $j$ with $2n+1-j$ in the binomial sum gives
\[
 2\sum_{j=0}^n\binom{2n+1}{j}
 =\sum_{j=0}^{2n+1}\binom{2n+1}{j}=2^{2n+1}.
\]
Thus $\sum_{|X|=n}D_G(X)\le(2^{2n})^{h-n}=4^{n(h-n)}$.

In type $D$, the following comparison reduces both bounds to
type $C$. By \eqref{eq:weyl},
\[
 \frac{D_D(X)}{D_C(X)}
 =\prod_{i=1}^n\frac{i}{x_i}
   \prod_{i<j}\frac{i+j}{i+j-2}
 =\binom{2n-1}n\prod_{i=1}^n\frac{i}{x_i}\le4^n .
\]

\smallskip\noindent
\emph{(ii) The second bound.}
Take $m=2h$ for $G=B$ and $m=2h+1=M$ for $G=C$.
Translating $\{0,\ldots,m-1\}$ by $-(m-1)/2$ gives
\[
 \mathcal U_m:=\left\{x-\frac{m-1}{2}:x=0,\ldots,m-1\right\}
 =
 \begin{cases}
  \{\pm\tfrac12,\pm\tfrac32,\ldots,\pm(h-\tfrac12)\},&G=B,\\
  \{0,\pm1,\ldots,\pm h\},&G=C.
 \end{cases}
\]
In both cases the positive elements of $\mathcal U_m$ are precisely
the weights in $\mathcal X_G$ of Subsection~\ref{subsec:coefficient-systems}.

For $0\le d<m$, put $P_d(u)=p_d(u+(m-1)/2)$, where $p_d$ is
the monic polynomial defined before Lemma~\ref{lem:grid}.
Translation preserves the leading coefficient, and the substitution
$u=x-(m-1)/2$ gives, for $0\le d,e<m$,
\[
 \sum_{u\in\mathcal U_m}P_d(u)P_e(u)
 =\sum_{x=0}^{m-1}p_d(x)p_e(x)
 =\begin{cases}
   h_d(m),&d=e,\\
   0,&d\ne e.
  \end{cases}
\]
Since $\mathcal U_m=-\mathcal U_m$, the polynomial $(-1)^dP_d(-u)$
is also monic of degree $d$ and orthogonal to every polynomial of
lower degree. By uniqueness, $P_d(-u)=(-1)^dP_d(u)$.

For $1\le j\le n$, put $d_j=2j-1<m$. Then $P_{d_j}$ is odd.
Pairing $u$ with $-u$ and using $P_{d_j}(0)=0$, we obtain
\[
 \sum_{u\in\mathcal X_G}P_{d_i}(u)P_{d_j}(u)
 =\frac12\sum_{u\in\mathcal U_m}P_{d_i}(u)P_{d_j}(u).
\]
Let $A$ be the $n\times h$ matrix whose columns are indexed by
the elements of $\mathcal X_G$ in increasing order, with
$A_{j,u}=P_{2j-1}(u)$. By orthogonality,
\[
 AA^t=\operatorname{diag}\bigl(h_{d_j}(m)/2\bigr)_{j=1}^n.
\]
For $X=\{x_1<\cdots<x_n\}\subseteq\mathcal X_G$, let $A_X$ be
the $n\times n$ submatrix of $A$ whose $i$-th column is the
column indexed by $x_i$. Thus
\[
 A_X=\bigl(P_{2j-1}(x_i)\bigr)_{1\le j,i\le n}.
\]
Since $P_{2j-1}$ is monic and odd, subtracting linear combinations
of the preceding rows gives
\[
 \det A_X=\det\bigl(x_i^{2j-1}\bigr)_{1\le j,i\le n}=W_G(X).
\]
By Cauchy--Binet,
\[
 \sum_{|X|=n}W_G(X)^2
 =\sum_{|X|=n}(\det A_X)^2
 =\det(AA^t)=\prod_{j=1}^n \frac{h_{d_j}(m)}{2}.
\]
By induction $\binom{2d}d\ge4^d/(2\sqrt d)$ for $d\ge1$.
Substituting this bound into the product formula of
Lemma~\ref{lem:grid} and using $1-x\le e^{-x}$ gives
\[
 \frac{h_d(m)}{2}\le M(M/4)^{2d}
                  \exp\left(-M^{-2}\sum_{\ell=1}^d\ell^2\right).
\]
Since $\sum_jd_j=n^2$ and
$\sum_{j=1}^n\sum_{\ell=1}^{d_j}\ell^2
 =n(n+1)(4n^2-1)/6\ge2n^4/3$, we have
\[
 \left(\sum_X W_G(X)^2\right)^{1/2}
 \le (M/4)^{n^2}M^{n/2}\exp\left(-\frac{n^4}{3M^2}\right).
\]
On the other hand,
\[
 W_C(\rho_{C,n})\ge W_B(\rho_{B,n})
 =2^{-n}\prod_{j=1}^n(2j-1)!
 =2^{-n}(2\pi)^{n(n+1)} Z(n).
\]
Note \eqref{eq:stirling-lower}  gives
\[
 \pi^n Z(n)\ge(n/(\pi e^{3/2}))^{n^2}
         \left(\frac1e\sqrt{\frac{2\pi n^2}{n+1}}\right)^n.
\]
By Weyl's dimension formula \eqref{eq:weyl} and the
Cauchy--Schwarz inequality,
\[
 \sum_{|X|=n}D_G(X)
 =\frac{\sum_{|X|=n}W_G(X)}{W_G(\rho_{G,n})}
 \le \binom{h}{n}^{1/2}
 \frac{\bigl(\sum_{|X|=n}W_G(X)^2\bigr)^{1/2}}{W_G(\rho_{G,n})}.
\]
Substituting the preceding bounds and using $e^{3/2}<9/2$
gives the second estimate.
\end{proof}

\section{Elliptic conjugacy classes and their masses}\label{sec:lattices}

\subsection{The centralizer}\label{subsec:centralizer}
Let $\mathfrak b$ be the nondegenerate bilinear form preserved by $G$ on
the standard representation $\Q^N$, where $N=2n+[G=B]$.
In type $C$ we take the alternating form
$\mathfrak b((u,v),(u',v'))=u^tv'-v^tu'$ for $u,v,u',v'\in\Q^n$.
In types $B,D$ we take the symmetric form
\[
 \mathfrak b(x,y)=Q(x+y)-Q(x)-Q(y),
\]
where $Q(u,v,t)=u^tv+t^2$ in type $B$ and $Q(u,v)=u^tv$
in type $D$. These are the forms of Ta\"ibi
\cite[\S2, pp.~277--278]{T} after reordering the coordinates.

Let $\gamma\in G(\Q)$ represent a class contributing to the
elliptic term of the trace formula. At level one, $\gamma$ has finite order
\cite[\S3.2, first paragraph, p.~280]{T}.
Its characteristic polynomial on $\Q^N$ is
\[
           \Phi_1^a\Phi_2^b\prod_{m\ge3}\Phi_m^{r_m},
           \qquad a+b+2\sum_{m\ge3}s_m r_m=N,\quad
           s_m=\varphi(m)/2 .
\]
Here $\Phi_m$ is the $m$-th cyclotomic polynomial and
$\varphi(m)=\#(\Z/m\Z)^\times$ is Euler's totient function.
The multiplicity $b$ of $-1$ is even. Put $L=\sum_{m\ge3}s_m r_m$.

Let $\operatorname{Cent}_G(\gamma)$ be the algebraic centralizer
of $\gamma$ in $G$, defined for every commutative $\Q$-algebra $R$ by
\[
 \operatorname{Cent}_G(\gamma)(R)
 =\{g\in G(R):g\gamma=\gamma g\}.
\]
This is the centralizer of the finite cyclic subgroup
$\langle\gamma\rangle$ in the sense of
\cite[Proposition~1.92]{Milne}.
Put $I=\operatorname{Cent}_G(\gamma)^\circ$, where $H^\circ$
denotes the connected component of the identity in an algebraic
group $H$ for the Zariski topology
\cite[Proposition~1.34]{Milne}.

For $i\ge1$, put
\[
 V_i=\ker\bigl(\Phi_i(\gamma):\Q^N\longrightarrow\Q^N\bigr).
\]
Since $\gamma$ has finite order, $\Q^N=\bigoplus_{i\ge1}V_i$.
This decomposition is orthogonal for $\mathfrak b$
\cite[\S3.2.1, p.~281, immediately before Definition~3.2.1]{T}.
Write $\mathfrak b_i=\mathfrak b|_{V_i\times V_i}$.

To determine the centralizer of $\gamma$ on $V_m$ for $m\ge3$,
let $K=\Q(\zeta_m)$ act on $V_m$ by $\zeta_m x=\gamma x$.
Then $\dim_K V_m=r_m$. Put $F=\Q(\zeta_m+\zeta_m^{-1})$
and write $\bar c$ for complex conjugation on $K$.
Since $\gamma$ preserves $\mathfrak b_m$, we have
$\mathfrak b_m(cx,y)=\mathfrak b_m(x,\bar c y)$ for $c\in K$.
By nondegeneracy of the trace pairing, for each $x,y\in V_m$
there is a unique $\eta(x,y)\in K$ such that
\[
 \operatorname{Tr}_{K/\Q}\bigl(c\,\eta(x,y)\bigr)=\mathfrak b_m(cx,y)
 \qquad(c\in K).
\]
Taking $c=1$ gives $\mathfrak b_m=\operatorname{Tr}_{K/\Q}\circ\eta$.
By uniqueness, $\eta(ax,by)=a\bar b\,\eta(x,y)$ for $a,b\in K$
and $\eta(y,x)=\pm\overline{\eta(x,y)}$, with sign $-$ in
type $C$ and $+$ in types $B,D$. For the symmetric case see
\cite[Lemma~3.2.3 and its proof, pp.~282--283]{T}, and for the
alternating case see \cite[p.~283, immediately before
Proposition~3.2.4]{T}.

A $\Q$-linear automorphism of $V_m$ commutes with $\gamma$
if and only if it is $K$-linear. For such an automorphism,
the trace identity for all $c\in K$ shows that preserving $\mathfrak b_m$
is equivalent to preserving $\eta$. Thus
\[
 \operatorname{Cent}_{\operatorname{Isom}(V_m,\mathfrak b_m)}
       (\gamma|_{V_m})=\Res_{F/\Q}U(\eta),
\]
where $U(\eta)$ is the unitary group over $F$ of the
skew-hermitian or hermitian form $\eta$.
Hence $I$ is the product of these unitary factors and, for $i=1,2$,
the groups $\Sp(\mathfrak b_i)$ in type $C$ or $\SO(\mathfrak b_i)$
in types $B,D$ \cite[Proposition~3.2.4 and the discussion
following it, p.~283]{T}.

By the same proposition, the isometry classes of the forms on
the $V_i$ determine at most one rational conjugacy class under
the full isometry group. In types $B,D$ this class splits into
at most two $\SO(\mathfrak b)(\Q)$-conjugacy classes.

\begin{lemma}\label{lem:elliptic-class}
For each class $[\gamma]$ in \eqref{eq:elliptic-sum}, define
its absolute mass by
\[
 M(\gamma)=\bigl|\vol(I(\Q)\backslash I(\A))\bigr|,
 \qquad I=\operatorname{Cent}_G(\gamma)^\circ.
\]
Then
\[
 |E_{G,[\gamma]}(X)|\le M(\gamma)D_G(X).
\]
\end{lemma}
\begin{proof}
The denominator in \eqref{eq:elliptic-sum} is at least one.
Since $\gamma$ has finite order, its eigenvalues on $V_G(X)$
have absolute value one. Hence
$|\tr(\gamma\mid V_G(X))|\le\dim V_G(X)=D_G(X)$ by \eqref{eq:weyl}.
\end{proof}

\subsection{Stable lattices}\label{subsec:stable-lattices}
Let $\Lambda_0$ be the defining lattice at $p$ and
$K_p=G(\Z_p)$. Choose Haar measures $dg$ on $G(\Q_p)$ and
$\mu_p$ on $I(\Q_p)$ with $\vol_{dg}(K_p)=1$, and put
$d\dot g=dg/\mu_p$. For $\Lambda=g\Lambda_0$ we have
\[
 g^{-1}\gamma g\in K_p\iff\gamma\Lambda=\Lambda,\qquad
 I(\Q_p)_\Lambda=I(\Q_p)\cap gK_pg^{-1}.
\]
Applying the double coset formula of Yun
\cite[\S3.1.3]{Yun}
with $H=I$ and $K=K_0=K_p$, we obtain
\begin{equation}\label{eq:orbital}
 \int_{I(\Q_p)\backslash G(\Q_p)}
       \mathbf1_{K_p}(g^{-1}\gamma g)\,d\dot g
 =\sum_{[\Lambda]}\frac1{\mu_p(I(\Q_p)_\Lambda)} ,
\end{equation}
where $[\Lambda]$ runs over the $I(\Q_p)$-orbits of
$\gamma$-stable lattices in $G(\Q_p)\Lambda_0$.

Ta\"ibi \cite[\S3.1.2, p.~279]{T} gives the same formula
with $g$ replaced by $g^{-1}$ and proves that the sum is finite.

Write $\Lambda^\#$ for the dual with respect to $\mathfrak b$.
For the models of \cite[\S3.2.2, p.~284]{T},
\[
 [\Lambda^\#:\Lambda]=
 \begin{cases}2& (G=B,\ p=2),\\1&\text{otherwise}.\end{cases}
\]
In the orthogonal cases $\mathfrak b(x,x)\in2\Z_2$ for $x\in\Lambda$
at $2$.

\begin{lemma}\label{glue}
For each $i$, fix a $\gamma$-stable $\Z_p$-lattice
$N_i\subset V_i\otimes_{\Q}\Q_p$.
The number of $\gamma$-stable $\Z_p$-lattices $\Lambda\subset\Q_p^N$
satisfying
\[
 \Lambda\cap(V_i\otimes_{\Q}\Q_p)=N_i
\]
for every $i$ is equal to
\[
       \prod_{i<j}|\Res(\Phi_i,\Phi_j)|_p^{-r_i r_j},
       \qquad r_1=a,\quad r_2=b .
\]
\end{lemma}
\begin{proof}
In this proof write $V_i$ for $V_i\otimes_{\Q}\Q_p$.
Let $\operatorname{pr}_i\colon\Q_p^N=\bigoplus_j V_j\to V_i$
be the projection onto the $i$-th summand.
Put $V_{<i}=\bigoplus_{j<i}V_j$ and $V_{\le i}=V_{<i}\oplus V_i$.
First fix $L_i=\operatorname{pr}_i(\Lambda\cap V_{\le i})$ for all $i$.

Suppose $A=\Lambda\cap V_{<i}$ is already fixed.
Choose a $\Z_p$-basis $(y_j)_j$ of $L_i$. For each $j$, choose
$x_j\in V_{<i}$ such that $(x_j,y_j)\in\Lambda\cap V_{\le i}$.
Define $X\colon V_i\to V_{<i}$ by $Xy_j=x_j$ and $\Q_p$-linearity.
Then $(Xy,y)\in\Lambda\cap V_{\le i}$ for every $y\in L_i$.
For $x\in V_{<i}$ and $y\in L_i$, subtracting $(Xy,y)$ gives
\[
 (x,y)\in\Lambda\cap V_{\le i}
 \iff (x-Xy,0)\in\Lambda
 \iff x-Xy\in A.
\]
Thus
\[
 \Lambda\cap V_{\le i}
 =\{(a+Xy,y):a\in A,\ y\in L_i\}.
\]
Two maps $X,X'$ give the same lattice
if and only if $X-X'\in M_i:=\operatorname{Hom}_{\Z_p}(L_i,A)$.

Write $\gamma_{<i}$ and $\gamma_i$ for the restrictions of $\gamma$
to $V_{<i}$ and $V_i$. Every vector in $\Lambda\cap V_{\le i}$
is a sum $(a,0)+(Xy,y)$ with $a\in A$ and $y\in L_i$.
Since $\gamma(a,0)=(\gamma_{<i}a,0)\in A\oplus0$, it suffices
to check the images of $(Xy,y)$. For $y\in L_i$ we have
$\gamma_i y\in L_i$, so 
\[
 \gamma(Xy,y)=(\gamma_{<i}Xy,\gamma_i y)\in\Lambda\cap V_{\le i}
 \iff \gamma_{<i}Xy-X(\gamma_i y)\in A.
\]
Define the $\Q_p$-linear endomorphism $D_i$ of
\[
 W_i:=M_i\otimes_{\Z_p}\Q_p=\operatorname{Hom}_{\Q_p}(V_i,V_{<i})
\]
by $D_i(X)=\gamma_{<i}X-X\gamma_i$.
Thus $\Lambda\cap V_{\le i}$ is $\gamma$-stable if and only if
$D_i(X)\in M_i$.

Since $A$ and $L_i$ are $\gamma$-stable, $D_i(M_i)\subseteq M_i$.
Hence $D_i$ induces the endomorphism
\[
 \overline D_i\colon W_i/M_i\longrightarrow W_i/M_i,\qquad
 X+M_i\longmapsto D_i(X)+M_i.
\]
For fixed $A$ and $L_i$, the map
\[
 X+M_i\longmapsto\{(a+Xy,y):a\in A,\ y\in L_i\}
\]
therefore gives a bijection from
\[
 \ker\overline D_i
 =\{X+M_i:D_i(X)\in M_i\}
 =D_i^{-1}(M_i)/M_i
\]
onto the $\gamma$-stable lattices in $V_{\le i}$ whose intersection
with $V_{<i}$ is $A$ and whose projection onto $V_i$ is $L_i$.

By the definition of the spaces $V_j$, we have
\[
 \det(T-\gamma_{<i})=\prod_{j<i}\Phi_j(T)^{r_j},
 \qquad \det(T-\gamma_i)=\Phi_i(T)^{r_i}.
\]
These polynomials have no common root, since the roots of
$\Phi_j$ have order $j$. As $\gamma$ has finite order, we may
choose eigenbases of $V_{<i}$ and $V_i$ over $\overline{\Q}_p$.
If the $u$-th and $v$-th basis vectors have eigenvalues
$\alpha_u$ and $\beta_v$, respectively, then
$D_i(X)_{uv}=(\alpha_u-\beta_v)X_{uv}$. Hence
\[
 \det D_i=\prod_{u,v}(\alpha_u-\beta_v)
 =\prod_{j<i}\Res(\Phi_j,\Phi_i)^{r_jr_i}\ne0.
\]
The number of such lattices is therefore
\[
 \#\ker\overline D_i
 =[D_i^{-1}(M_i):M_i]
 =[M_i:D_i(M_i)]
 =|\det D_i|_p^{-1}
 =\prod_{j<i}|\Res(\Phi_j,\Phi_i)|_p^{-r_i r_j}.
\]
This number is independent of the choice of $A=\Lambda\cap V_{<i}$.
Multiplying over $i$ therefore gives the stated formula for
prescribed projections $L_i$.

It remains to prove the same formula for prescribed intersections $N_i$.
To each $\gamma$-stable lattice $\Lambda\subset\Q_p^N$ associate
two tuples of $\gamma$-stable lattices in the $V_i$ by
\[
 \begin{aligned}
 f_L(\Lambda)&=\bigl(\operatorname{pr}_i(\Lambda\cap V_{\le i})\bigr)_i
              =(L_i)_i,\\
 f_N(\Lambda)&=\bigl(\Lambda\cap V_i\bigr)_i=(N_i)_i.
 \end{aligned}
\]
We compare the fibres of $f_L$ and $f_N$ over the same tuple.

For $R=\Z_p$ or $\Q_p$, write
$R[\zeta_i]=R[T]/(\Phi_i(T))$, with $\zeta_i$ acting on $V_i$
by $\gamma_i$. Let $H=\prod_i\GL_{r_i}(\Q_p[\zeta_i])$ act
on $\bigoplus_i V_i$ by $(h_i)_i(x_i)_i=(h_ix_i)_i$.
Since $h$ preserves each $V_i$ and commutes with each projection,
both maps satisfy $f(h\Lambda)=h f(\Lambda)$.

Fix a tuple $T=(T_i)_i$ of $\gamma$-stable lattices $T_i\subset V_i$.
Put $K_i=\Q(\zeta_i)$. Since $\cO_{K_i}=\Z[\zeta_i]$ and
$\Phi_i$ occurs with multiplicity $r_i$, we have
\[
 \Z_p[\zeta_i]=\prod_{w\mid p}\cO_{K_{i,w}},\qquad
 V_i\simeq\prod_{w\mid p}K_{i,w}^{r_i}.
\]
Stability under $\gamma_i$ makes $T_i$ a $\Z_p[\zeta_i]$-module.
The idempotents of the product decompose $T_i$ into full
$\cO_{K_{i,w}}$-lattices in $K_{i,w}^{r_i}$. Each is free of
rank $r_i$ since $\cO_{K_{i,w}}$ is a discrete valuation ring.
Thus $T_i$ is free of rank $r_i$ over $\Z_p[\zeta_i]$.
Sending a basis of each $T_i$ to a basis of any other such
lattice proves that $H$ acts transitively on the tuples.

Fix an orbit $H\Lambda$ and write
\[
 H_\Lambda=\{h\in H:h\Lambda=\Lambda\},\qquad
 H_T=\{h\in H:h_iT_i=T_i\text{ for all }i\}.
\]
For $f\in\{f_L,f_N\}$ choose $g_f\in H$ with $g_f f(\Lambda)=T$
and put $\Lambda_f=g_f\Lambda$. By equivariance,
$f(h\Lambda_f)=T$ if and only if $h\in H_T$. Hence
\[
 f^{-1}(T)\cap H\Lambda=H_T\Lambda_f,\qquad
 H_{\Lambda_f}=g_f H_\Lambda g_f^{-1}\subseteq H_T.
\]
The stabilizers are compact open. Since $H$ is a product of
general linear groups over local fields, it is unimodular.
Thus conjugation preserves Haar measure, and
\[
 \#\bigl(f^{-1}(T)\cap H\Lambda\bigr)
 =[H_T:H_{\Lambda_f}]
 =\frac{\vol H_T}{\vol H_\Lambda}.
\]
The right hand side is independent of $f$. Summing over the
$H$-orbits gives $\#f_N^{-1}(T)=\#f_L^{-1}(T)$.
Taking $T=(N_i)_i$ proves the lemma.
\end{proof}

\subsection{Normalization of measures}\label{subsec:measures}
We use the Tamagawa measure in
\cite[\S3.2.4, Theorem~3.2.12 and (3.2.8), pp.~292--293]{T}.
For a number field $E$ with ring of integers $\cO_E$, let
$\mathfrak D_{E/\Q}$ denote the different of $E/\Q$.
Its inverse is the fractional ideal
\[
 \mathfrak D_{E/\Q}^{-1}
 =\{x\in E:\operatorname{Tr}_{E/\Q}(cx)\in\Z
       \text{ for all }c\in\cO_E\}.
\]
On endomorphisms and forms take the additive densities $dg,d\eta$
for which the following lattices have covolume one.
\[
\begin{array}{c|c|c}
  &\text{endomorphisms}&\text{forms}\\ \hline
 V_1,V_2&M_r(\Z)&
 \{\eta\in M_r(\Z):\eta^t=\pm \eta\}\\
 V_m,\ m\ge3&M_r(\cO_K)&
 \{\eta\in M_r(\mathfrak D_{K/\Q}^{-1}):\bar \eta^t=\pm \eta\}
\end{array}
\]
We call the two eigenspaces $V_1=\ker(\gamma-1)$ and
$V_2=\ker(\gamma+1)$ the \emph{sign spaces} of $\gamma$.
In the first row, $r=\dim_{\Q}V_1=a$ for $V_1$ and
$r=\dim_{\Q}V_2=b$ for $V_2$. In the second row,
$K=\Q(\zeta_m)$ and $r=\dim_K V_m=r_m$, as in
Subsection~\ref{subsec:centralizer}. In both rows the sign is
$-$ in type $C$ and $+$ in types $B,D$.
For an $\cO_K$-lattice $\Lambda\subset V_m$, the trace identity
of Subsection~\ref{subsec:centralizer} gives
\[
\begin{aligned}
 \mathfrak b_m(\Lambda,\Lambda)\subseteq\Z
 &\iff \operatorname{Tr}_{K/\Q}\bigl(c\,\eta(x,y)\bigr)\in\Z
       \quad(x,y\in\Lambda,\ c\in\cO_K)\\
 &\iff \eta(\Lambda,\Lambda)\subseteq\mathfrak D_{K/\Q}^{-1}.
\end{aligned}
\]
The first equivalence uses $c\Lambda\subseteq\Lambda$ and the
case $c=1$. 

We now use $dg$ and $d\eta$ to define a Haar measure on each
factor of the connected centralizer. Fix a summand and let $I$
denote the connected isometry group of its form $\eta$.
Fix a place $v$ of $\Q$. On $V_1$ or $V_2$, put
\[
 \mathcal E_v=M_r(\Q_v),\qquad X^*=X^t,\qquad
 \mathcal F_v=\{Y\in M_r(\Q_v):Y^t=\pm Y\}.
\]
On $V_m$ with $m\ge3$, put
\[
 \mathcal E_v=M_r(K\otimes_{\Q}\Q_v),\qquad X^*=\bar X^t,\qquad
 \mathcal F_v=\{Y\in\mathcal E_v:\bar Y^t=\pm Y\}.
\]
Here the bar acts entrywise by $a\otimes b\mapsto\bar a\otimes b$,
where $\bar a$ is the complex conjugate of $a\in K$.
In both formulas the sign is $-$ in type $C$ and $+$ in types $B,D$.

Differentiating $g^*\eta g=\eta$ at the identity gives
\[
 \operatorname{Lie}(I)\otimes_{\Q}\Q_v=\ker D_\eta,\qquad
 D_\eta\colon\mathcal E_v\longrightarrow\mathcal F_v,\quad
 X\longmapsto X^*\eta+\eta X.
\]
For $Y\in\mathcal F_v$, the identities $Y^*=\pm Y$ and
$\eta^*=\pm\eta$ have the same sign, so
$D_\eta(\tfrac12\eta^{-1}Y)=Y$. Under the isomorphism
\[
 \ker D_\eta\oplus\mathcal F_v\xrightarrow{\ \sim\ }\mathcal E_v,
 \qquad (Z,Y)\longmapsto Z+\tfrac12\eta^{-1}Y,
\]
the quotient density $|dg/d\eta|_v$ on $\ker D_\eta$ is defined by
\[
 |dg|_v=|dg/d\eta|_v\otimes |d\eta|_v.
\]
Left translation extends this density to a Haar measure on
$I(\Q_v)$. Writing $\mathfrak b$ for the matrix of the rational
pairing in the chosen integral basis, we normalize the measure by
\begin{equation}\label{eq:density}
 d\mu_v=|\det\mathfrak b|_v^u|dg/d\eta|_v,\qquad
 u=\begin{cases}
 (r-1)/2&\text{alternating on a sign space},\\
 (r+1)/2&\text{symmetric on a sign space},\\
 r/2&\text{unitary}.
 \end{cases}
\end{equation}

\begin{proposition}\label{prop:mass-formula}
\textup{(i)} The measure $\mu_v$ in \eqref{eq:density} is independent
of the choice of basis.

\textup{(ii)} For $I=\operatorname{Cent}_G(\gamma)^\circ$, take the
product of the measures \eqref{eq:density} on its factors.
For each prime $p$, choose a lattice orbit $[\Lambda_p]$ in
\eqref{eq:orbital} and put $K_p^I=I(\Q_p)_{\Lambda_p}$.
The contribution of $([\Lambda_p])_p$ to the absolute mass
$M(\gamma)$ of Lemma~\ref{lem:elliptic-class} is
\begin{equation}\label{eq:tamagawa}
  \tau(I)\,\frac{d(I_\R)}{\vol_\mu(I^c)}
                 \prod_p \mu_p(K_p^I)^{-1}.
\end{equation}
Here $\tau(I)$ is the Tamagawa number, $I^c$ is the compact
form with the transferred density, and
$d(I_\R)=\chi(I^c/K_{I,\infty})$ for a full maximal compact
subgroup $K_{I,\infty}$ of $I(\R)$.
\end{proposition}

\begin{proof}
\emph{(i)} For a change of basis $e'_j=\sum_i e_i t_{ij}$ on $V_m$,
write $t=(t_{ij})\in H(\Q)$, where
\[
 H=\begin{cases}
 \GL_r & m=1,2 \quad\text{(bases over $\Q$)},\\
 \Res_{K/\Q}\GL_r & m\ge3 \quad\text{(bases over $K$)}.
 \end{cases}
\]
Write $t_\Q$ for the matrix of $t$ on the underlying $\Q$-vector
space and ${\det}_\Q\,t$ for its determinant. We claim that
\[
 \begin{aligned}
 \det(X\mapsto t^{-1}Xt)&=1, &&X\in\mathcal E_v,\\
 \det(Y\mapsto t^*Yt)&=({\det}_\Q\,t)^{2u}, &&Y\in\mathcal F_v.
 \end{aligned}
\]
Since extension of scalars to $\Q_v$ preserves determinants, it
suffices to prove both identities over $\Q$. Both sides of each
identity are algebraic characters of $H$. Since $H$ is connected
and reductive, it is the product of its centre and its derived
group \cite[Proposition~21.60 and its proof]{Milne}. Characters
are trivial on the derived group, so it suffices to take $t=aI_r$.

Conjugation by $aI_r$ fixes every endomorphism. For $m=1,2$,
the dimension of the space of forms is $r(r-1)/2$ in the alternating
case and $r(r+1)/2$ in the symmetric case, hence $ru$ by \eqref{eq:density}.
Multiplication by $a^2$ therefore has determinant
$a^{2ru}=({\det}_\Q\,t)^{2u}$. For $m\ge3$, the hermitian or
skew-hermitian forms constitute an $F$-vector space of dimension
$r^2$. On this space $Y\mapsto t^*Yt$ is multiplication by
$a\bar a$. Since ${\det}_\Q\,t=N_{K/\Q}(a)^r$, the determinant
on forms over $\Q$ is
\[
 N_{F/\Q}(a\bar a)^{r^2}
 =N_{K/\Q}(a)^{r^2}
 =({\det}_\Q\,t)^r,\qquad 2u=r.
\]
Put $\eta'=t^*\eta t$ and $\mathfrak b'=t_\Q^t\mathfrak b t_\Q$.
Since
\[
 D_{\eta'}(t^{-1}Xt)=t^*D_\eta(X)t,
\]
conjugation $X\mapsto t^{-1}Xt$ identifies $\ker D_\eta$ with
$\ker D_{\eta'}$ and induces $Y\mapsto t^*Yt$ on the quotients
identified with $\mathcal F_v$. Under this identification of the
kernels, the definition of the quotient density before
\eqref{eq:density} gives
\[
 |dg/d\eta'|_v
 =\frac{|\det(X\mapsto t^{-1}Xt)|_v}{|\det(Y\mapsto t^*Yt)|_v}
   |dg/d\eta|_v
 =|{\det}_\Q\,t|_v^{-2u}|dg/d\eta|_v.
\]
Since $|\det\mathfrak b'|_v^u
=|{\det}_\Q\,t|_v^{2u}|\det\mathfrak b|_v^u$, the two factors
cancel in \eqref{eq:density}. Thus $\mu_v$ is independent of
the choice of basis.

\emph{(ii)} Substituting \eqref{eq:orbital} into the formula for
$d\mu_{\gamma,p}$ in Subsection~\ref{subsec:elliptic} gives
\[
 M(\gamma)=\int_{I(\Q)\backslash I(\A)}
 |d\mu_{\EP}|\prod_p
 \left(\sum_{[\Lambda_p]}
 \frac{d\mu_p}{\mu_p(I(\Q_p)_{\Lambda_p})}\right).
\]
For almost all $p$, the cyclotomic factors are pairwise coprime
modulo $p$, so the lattice splits over the $V_i$. Each summand is
unimodular and unique up to isometry \cite[\S3.2.5, step~2, p.~295]{T}.
For odd $p$, a unimodular symmetric summand admits a reflection
in a vector of unit norm. Composing with such a reflection if
necessary gives an isometry of determinant one on each sign space.
Thus only finitely many primes have more than one $I(\Q_p)$-orbit.

Fixing one orbit $[\Lambda_p]$ at each prime selects the measure
$d\mu_p/\mu_p(K_p^I)$, which gives $K_p^I$ volume one.

On each factor the product formula gives
$\prod_v|\det\mathfrak b|_v^u=1$.
Thus the normalization in \eqref{eq:density} preserves the
Tamagawa volume. Let $V=X^*(I_{\overline{\Q}})\otimes_\Z\C$
be the complexified character group of $I$ with its natural Galois
action, and let $L(s,V)$ be its Artin $L$-function. Since $\gamma$
is elliptic, $I$ has no $\Q$-split central torus. By Kaletha
\cite[Appendix~B, Definition~B.0.7]{Kaletha}, the Tamagawa measure
on $I(\A)$ is
\[
 d\mu_{\rm Tam}
 =\frac{1}{L(1,V)}\,d\mu_\infty
   \prod_p\bigl(L_p(1,V)\,d\mu_p\bigr).
\]
By Hirzebruch's proportionality principle, applied to the
Euler--Poincar\'e measure as in Serre
\cite[\S3.2, Proposition~22 and the proof of Proposition~23,
pp.~136--138]{Serre}, we have
\[
 \frac{|d\mu_{\EP}|}{d\mu_\infty}
 =\frac{\chi(I^c/K_{I,\infty})}{\vol_\mu(I^c)}
 =\frac{d(I_\R)}{\vol_\mu(I^c)}.
\]
To express the measure for the chosen orbit in terms of the
local factor of $d\mu_{\rm Tam}$, write
\[
 \frac{d\mu_p}{\mu_p(K_p^I)}
 =\frac{L_p(1,V)\,d\mu_p}{L_p(1,V)\mu_p(K_p^I)}.
\]
Replacing $d\mu_\infty\prod_p(L_p(1,V)\,d\mu_p)$ by
$L(1,V)\,d\mu_{\rm Tam}$ now gives
\[
\begin{aligned}
 &\int_{I(\Q)\backslash I(\A)}
    |d\mu_{\EP}|\prod_p\frac{d\mu_p}{\mu_p(K_p^I)}\\
 &\quad=\frac{d(I_\R)}{\vol_\mu(I^c)}
    \left(L(1,V)\prod_p\frac{1}{L_p(1,V)\mu_p(K_p^I)}\right)
    \int_{I(\Q)\backslash I(\A)}d\mu_{\rm Tam}\\
 &\quad=\tau(I)\,\frac{d(I_\R)}{\vol_\mu(I^c)}
    \prod_p\mu_p(K_p^I)^{-1}.
\end{aligned}
\]
Here $\tau(I)$ is the Tamagawa volume of $I(\Q)\backslash I(\A)$,
and the product in \eqref{eq:tamagawa} denotes the factor in
parentheses in the second line.
\end{proof}

The Tamagawa number is one for a symplectic factor and at most
two for each of the other connected factors
\cite[\S3.2.4, p.~291]{T}.

\subsection{Compact volumes and the sum over signatures}
For $m\ge3$, let $\delta=\zeta_m-\zeta_m^{-1}$ and $v=m/\gcd(2,m)$.
As in Subsection~\ref{subsec:centralizer}, $\Phi_v$ denotes the
$v$-th cyclotomic polynomial. Put
\[
 \Delta_m=|N_{K/\Q}\delta|=\Phi_v(1)^{\varphi(m)/\varphi(v)} .
\]
Since $\cO_K=\cO_F[\zeta_m]$, the relative discriminant is
generated by $\delta^2$. Thus $D_K=D_F^2\Delta_m$, where
$D_K,D_F$ are absolute discriminants. Here $\Phi_v(1)=p$
if $v$ is a power of the prime $p$, and is one otherwise.
In particular $\Delta_m\le4^{s_m}$. Indeed it is four for
a power of two, and for odd $p$ use $p\le3^{(p-1)/2}$
and $s_m\ge(p-1)/2$.

\begin{lemma}\label{arch}
For a nonzero summand $V_m$ in Subsection~\ref{subsec:centralizer},
let $I$ be the corresponding factor of $\operatorname{Cent}_G(\gamma)^\circ$.
Equip its compact form $I^c$ with the measure transferred from
\eqref{eq:density} at infinity.

\textup{(i)} For the eigenspaces $V_1=\ker(\gamma-1)$ and
$V_2=\ker(\gamma+1)$, the factor $\vol_\mu(I^c)^{-1}$ in
\eqref{eq:tamagawa} is given by
\[
 \begin{array}{c|c|c|c}
 \text{form on }V_m & \dim_\Q V_m & I^c & \vol_\mu(I^c)^{-1}\\ \hline
 \text{alternating} & 2t   & \Sp_{2t}^c   & Z(t)\\
 \text{symmetric}   & 2t   & \SO_{2t}^c   & 2^{2t}Z(t-1)g(t)\\
 \text{symmetric}   & 2t+1 & \SO_{2t+1}^c & 2^{t+1}Z(t)
 \end{array}.
\]

\textup{(ii)} For $m\ge3$, put $r=\dim_K V_m$ and $s=[F:\Q]$.
For the unitary factor $I$ we have
\[
 \vol_\mu(I^c)^{-1}\le
 (D_K^{r^2}\Delta_m^r)^{1/4}\prod_{j=1}^r g(j)^s .
\]
\end{lemma}
\begin{proof}
\emph{(i) Symplectic and orthogonal groups.}
For the standard alternating form, $\det\mathfrak b=1$ and the derivative
onto alternating matrices is split surjective over $\Z$.
Reduction modulo $p$ gives
$\mu_p(\Sp_{2t}(\Z_p))=\prod_{j=1}^t(1-p^{-2j})$.
By \eqref{eq:tamagawa} and \cite[Theorem~3.2.12, p.~292]{T},
\[
 \frac{2^t}{\vol_\mu(\Sp_{2t}^c)}\prod_{j=1}^t\zeta(2j)
 =\prod_{j=1}^t|\zeta(1-2j)|
 =2^t Z(t)\prod_{j=1}^t\zeta(2j).
\]

For a symmetric form of signature $(a,b)$, choose a real basis
in which its matrix is $J=\operatorname{diag}(1_a,-1_b)$. Then
\[
 T=\operatorname{diag}(1_a,i1_b),\qquad
 T^tJT=1_r,\qquad |\det T|=1.
\]
Applying the determinant calculation in the proof of
Proposition~\ref{prop:mass-formula}\textup{(i)} over $\C$, we
find that transfer from $J$ to $1_r$ multiplies the quotient
density by $|\det T|^{-(r+1)}=1$. Since $|\det J|=1$, we may
compute \eqref{eq:density} for $1_r$.

For $\eta=1_r$, put $Y=D_\eta(X)=X+X^t$.
The change of variables $X\mapsto((X_{ij})_{i<j},(Y_{ij})_{i\le j})$
has absolute Jacobian $2^r$, since $Y_{ii}=2X_{ii}$ and
$Y_{ij}=X_{ij}+X_{ji}$ for $i<j$. Thus \eqref{eq:density} gives
$2^{-r}\prod_{i<j}|dX_{ij}|$ at the identity.
The inner product on $\mathfrak{so}_r(\R)$ given by
\[
 \langle X,Z\rangle=\tfrac12\tr(X^tZ)=\sum_{i<j}X_{ij}Z_{ij}
\]
induces the volume density $\prod_{i<j}|dX_{ij}|$ at the identity.
By Gritsenko, Hulek
and Sankaran \cite[(2)--(3), pp.~222--223]{GHS},
\[
 \vol_\mu(\SO_r^c)
 =2^{-r}\cdot 2^{r-1}\prod_{j=1}^r\frac{\pi^{j/2}}{\Gamma(j/2)}
 =2^{-r}\prod_{j=2}^r
            \frac{2\pi^{j/2}}{\Gamma(j/2)}.
\]
For $r=2t+1$, pair the factors with indices $2j$ and $2j+1$.
Legendre's duplication formula and \eqref{eq:mass} give
\[
 \vol_\mu(\SO_{2t+1}^c)^{-1}
 =2\prod_{j=1}^t\frac{\Gamma(j)\Gamma(j+1/2)}{\pi^{2j+1/2}}
 =2\prod_{j=1}^t 2g(2j)=2^{t+1}Z(t).
\]
For $r=2t$, separating the factor with index $2t$ gives
\[
 \vol_\mu(\SO_{2t}^c)^{-1}
 =\vol_\mu(\SO_{2t-1}^c)^{-1}\frac{\Gamma(t)}{\pi^t}
 =2^t Z(t-1)\cdot 2^t g(t)=2^{2t}Z(t-1)g(t).
\]
\smallskip\noindent
\emph{(ii) Unitary groups.}
Each real embedding $\tau_j\colon F\hookrightarrow\R$ has two
complex conjugate extensions to $K$. Choose one extension
$\sigma_j\colon K\hookrightarrow\C$ for each $1\le j\le s$.
For each matrix entry $x\in K$ we use the coordinates
\[
 K\hookrightarrow\C^s\simeq\R^{2s},\qquad
 x\longmapsto(\sigma_j(x))_{j=1}^s
 \longmapsto\bigl(\operatorname{Re}\sigma_j(x),
                  \operatorname{Im}\sigma_j(x)\bigr)_{j=1}^s.
\]
This identifies $M_r(\cO_K)$ with
a lattice in $\mathcal E_\infty\simeq M_r(\C)^s\simeq\R^{2sr^2}$
whose covolume with respect to Lebesgue measure is
\[
 A=\bigl(2^{-s}\sqrt{D_K}\bigr)^{r^2}=2^{-sr^2}D_K^{r^2/2}.
\]
The density $|dg|_\infty$ of Subsection~\ref{subsec:measures}
is therefore $A^{-1}$ times Lebesgue measure on $\mathcal E_\infty$.

The same embeddings identify
\[
 \{\eta\in M_r(\mathfrak D_{K/\Q}^{-1}):\bar\eta^t=\pm\eta\}
\]
with a lattice in $\mathcal F_\infty$ as in
Subsection~\ref{subsec:measures}. The sign is $+$ for hermitian
forms and $-$ for skew-hermitian forms.
Since $\eta_{ji}=\pm\overline{\eta_{ij}}$, the independent entries
are the $r(r-1)/2$ entries above the diagonal and the $r$ diagonal entries.
Each entry above the diagonal varies in $\mathfrak D_{K/\Q}^{-1}$,
whose covolume in $\C^s$ is $2^{-s}/\sqrt{D_K}$ since
$[\mathfrak D_{K/\Q}^{-1}:\cO_K]=D_K$.
For each diagonal entry, let $C$ denote the covolume of
$\{x\in\mathfrak D_{K/\Q}^{-1}:\bar x=\pm x\}$ in $\R^s$ for
the $+$ sign and in $i\R^s$ for the $-$ sign.
Thus the covolume in $\mathcal F_\infty$ is
\[
 B_0=\bigl(2^{-s}D_K^{-1/2}\bigr)^{r(r-1)/2}C^r.
\]
The density $|d\eta|_\infty$ is therefore $B_0^{-1}$ times
Lebesgue measure in these coordinates.

To compute $C$, fix a diagonal entry $x=\eta_{ii}$. For
$a\in\cO_K$ and $b\in\cO_F$, transitivity of the trace gives
\[
 \operatorname{Tr}_{K/\Q}(bax)
 =\operatorname{Tr}_{F/\Q}\bigl(b\,\operatorname{Tr}_{K/F}(ax)\bigr).
\]
Since $ba\in\cO_K$ and we may take $b=1$, the definition of the
inverse different in Subsection~\ref{subsec:measures} gives
\[
 x\in\mathfrak D_{K/\Q}^{-1}
 \iff \operatorname{Tr}_{K/F}(ax)\in\mathfrak D_{F/\Q}^{-1}
       \quad\text{for every }a\in\cO_K.
\]

If $\eta$ is hermitian, the $(i,i)$-entry of $\bar\eta^t=\eta$
gives $\bar x=x$.
Thus $x$ belongs to the fixed field $F$ of complex conjugation
on $K$, and $\sigma_j(x)=\tau_j(x)\in\R$ for every $j$.
Put $\mathfrak t=\operatorname{Tr}_{K/F}(\cO_K)$. Since
$\operatorname{Tr}_{K/F}(ax)=x\operatorname{Tr}_{K/F}(a)$,
the condition above is $x\mathfrak t\subseteq\mathfrak D_{F/\Q}^{-1}$.
Thus the diagonal entries form the fractional ideal
$\mathfrak D_{F/\Q}^{-1}\mathfrak t^{-1}$, with
$C^{-1}=\sqrt{D_F}\,N\mathfrak t$.
Since $\delta^2=(\zeta_m+\zeta_m^{-1})^2-4\in\mathfrak t^2$,
we have $N\mathfrak t\le\sqrt{\Delta_m}$.

If $\eta$ is skew-hermitian, then $\bar x=-x$, so
$\sigma_j(x)\in i\R$ for every $j$ and
$\operatorname{Tr}_{K/F}(\zeta_m x)=(\zeta_m-\zeta_m^{-1})x=\delta x$.
Thus $\delta x\in\mathfrak D_{F/\Q}^{-1}$, and the product
of the absolute values of $\delta$ at the chosen embeddings
is $\sqrt{\Delta_m}$. In both cases
\[
 C^{-1}\le\sqrt{D_F\Delta_m}=(D_K\Delta_m)^{1/4}.
\]
At the compact form with diagonal entries $1$, or $i$
for skew-hermitian forms, $|\det\mathfrak b|=D_K^r$ by trace duality.
The derivative contributes $2^{-sr}$ and the usual compact
volume per embedding is $\prod_{j=1}^r2\pi^j/\Gamma(j)$,
again by the unit spheres. Hence the reciprocal volume is
\[
 \frac{A}{B_0}D_K^{-r^2/2}\,2^{sr}
       \prod_{j=1}^r\left(\frac{\Gamma(j)}{2\pi^j}\right)^s
 =D_K^{r(r-1)/4}C^{-r}\prod_{j=1}^r g(j)^s .
\]
Insert the bound on $C^{-1}$.
\end{proof}

\begin{lemma}\label{lem:signatures}
For each factor $I$ in Lemma~\ref{arch}, we have
\begin{equation}\label{eq:signatures}
 \sum_{\text{signatures}}d(I_\R)=
 \begin{cases}
  2^t &(\Sp_{2t}),\\
  2^{\lceil r/2\rceil}&(\SO_r),\\
  2^{sr}&(\text{unitary of rank }r).
 \end{cases}
\end{equation}
The symplectic sum has one term. We sum over all signatures
$(a,r-a)$, $0\le a\le r$, in the orthogonal case and independently
over these signatures at each of the $s=[F:\Q]$ real places of $F$
in the unitary case.
\end{lemma}
\begin{proof}
Recall from \eqref{eq:tamagawa} that $d(I_\R)=\chi(X)$, where
$X=I^c/K_{I,\infty}$. Let $T$ be a maximal torus of $I^c$,
acting on $X$ by left multiplication. Write
\[
 X^T=\{x\in X: u\cdot x=x\text{ for every }u\in T\}
\]
for the set of fixed points of this action.
In each case below $X^T$ is finite. A dense one-parameter subgroup
of $T$ induces a vector field with zero set $X^T$. At each zero
the tangent representation is a sum of nontrivial rotation planes,
so the index is one. By the Poincar\'e--Hopf theorem
\cite[\S6, p.~35]{Milnor},
\[
 d(I_\R)=\chi(X)=\#X^T.
\]

\emph{Symplectic case.}
In a symplectic basis $(e_j,f_j)_{j=1}^t$ diagonalizing $T$,
the fixed points of the Lagrangian Grassmannian are
\[
 X^T=\left\{\bigoplus_{j=1}^t L_j:
       L_j\in\{\C e_j,\C f_j\}\right\},
 \qquad d(I_\R)=2^t.
\]

\emph{Orthogonal case.}
For a form with $a$ positive and $r-a$ negative eigenvalues,
$X=\operatorname{Gr}_a(\R^r)$.
Write $r=2t+e$ with $e\in\{0,1\}$. The torus rotates $t$ planes
independently and fixes the remaining $e$-dimensional subspace.
A fixed $a$-plane is the sum of $i$ rotation planes and $j$ fixed
lines, where $2i+j=a$. Hence
\[
 d(I_\R)=\sum_{\substack{0\le i\le t,\ 0\le j\le e\\2i+j=a}}
             \binom ti\binom ej.
\]
As $a$ runs from $0$ to $r$, each pair $(i,j)$ occurs exactly once,
for $a=2i+j$. Thus
\[
 \sum_{\text{signatures}}d(I_\R)
 =\sum_{i=0}^t\sum_{j=0}^e\binom ti\binom ej
 =2^{t+e}=2^{\lceil r/2\rceil}\le 2^{t+1}.
\]

\emph{Unitary case.}
For a skew-hermitian form $\eta$ we take the signature of $i\eta$.
For signatures $(a_\nu,r-a_\nu)$ at the $s$ real places of $F$,
\[
 X=\prod_{\nu=1}^s\operatorname{Gr}_{a_\nu}(\C^r).
\]
The fixed points in each Grassmannian are the coordinate subspaces,
so $d(I_\R)=\prod_{\nu=1}^s\binom r{a_\nu}$. Summing independently
over the $a_\nu$ gives
\[
 \sum_{\text{signatures}}d(I_\R)
 =\prod_{\nu=1}^s\left(\sum_{a_\nu=0}^r\binom r{a_\nu}\right)
 =2^{sr}.\qedhere
\]
\end{proof}

\section{Local estimates for the orbital integrals}\label{sec:local}

\subsection{Reduction to integrals over forms}\label{subsec:local-forms}
Fix a prime $p$. Extending scalars in the orthogonal decomposition
of Subsection~\ref{subsec:centralizer}, we write
\[
 \Q_p^N=\bigoplus_i V_i,\qquad
 V_i=\ker\bigl(\Phi_i(\gamma)\colon\Q_p^N\to\Q_p^N\bigr),
\]
omitting the zero summands. We call $V_i$ \emph{bad at $p$} if
$\Phi_i$ and $\Phi_j$ have a common root in $\overline{\mathbf F}_p$
for some other summand $V_j$, or if $i\ge3$ and $p\mid i$.
At $p=2$ we also declare the sign spaces $V_1$ and $V_2$ of
Subsection~\ref{subsec:measures} bad.
All other summands are \emph{good at $p$}.

Put $N_i=\Lambda\cap V_i$. Applying the definition of the dual
lattice in Subsection~\ref{subsec:stable-lattices} to $\mathfrak b_i$,
we have
\[
 N_i^\#=\{x\in V_i:\mathfrak b_i(x,y)\in\Z_p
                  \text{ for every }y\in N_i\}.
\]
For each good $V_i$, B\'ezout's identity over $\Z_p$ gives
\[
 \Lambda=N_i\oplus\Bigl(\Lambda\cap\bigoplus_{j\ne i}V_j\Bigr).
\]
Thus $N_i$ is self-dual whenever $\Lambda$ is self-dual.
In the odd orthogonal case at $2$, $N_i^\#/N_i$ is a direct
summand of $\Lambda^\#/\Lambda$, which has order two and trivial
$\gamma$-action. Since $\Phi_i(\gamma)$ kills $N_i^\#/N_i$ and
$\Phi_i(1)$ is odd for a good $V_i$, we again have $N_i^\#=N_i$.

\begin{lemma}\label{lem:good-lattice-orbit}
Let $I_i$ be the factor of $I$ acting on $V_i$ in
Subsection~\ref{subsec:centralizer}. If $V_i$ is good at $p$ and
$N_i,N_i'\subset V_i$ are $\gamma$-stable self-dual lattices,
then $gN_i=N_i'$ for some $g\in I_i(\Q_p)$.
\end{lemma}
\begin{proof}
For $i=1,2$, $\gamma$ acts by a scalar and $p$ is odd.
If $\mathfrak b_i$ is alternating, an isometry carrying a symplectic
basis of $N_i$ to one of $N_i'$ gives the required $g$.
If $\mathfrak b_i$ is symmetric, self-duality makes the Gram
determinant a $p$-adic unit in either lattice basis. Hence
\cite[Theorem~6.1]{GrossIncoherent} gives an isometry in
$\SO(\mathfrak b_i)(\Q_p)$.

Suppose $i\ge3$. Since $p\nmid i$, $\cO_i=\Z_p[\zeta_i]$ is
finite \'etale over $\Z_p$. Both lattices are $\cO_i$-modules
since $\zeta_i$ acts by $\gamma$. The trace pairing on $\cO_i$
is perfect, so the trace identity of Subsection~\ref{subsec:centralizer}
gives, for $L\in\{N_i,N_i'\}$,
\[
 L^\#=\{x\in V_i:\eta_i(x,L)\subseteq\cO_i\},
\]
where $\eta_i$ is the form over $\Q_p[\zeta_i]$ with trace
$\mathfrak b_i$. If $\eta_i$ is skew-hermitian, multiplication
by the unit $\zeta_i-\zeta_i^{-1}$ makes it hermitian without
changing the dual lattices or the isometry group.

As in Subsection~\ref{subsec:centralizer}, put $K=\Q(\zeta_i)$
and $F=\Q(\zeta_i+\zeta_i^{-1})$, the fixed field of complex
conjugation on $K$. For each place $w$ of $F$ above $p$, let
$F_w$ be the completion of $F$ at $w$. The decomposition
\[
 K\otimes_\Q\Q_p=\prod_{w\mid p}(K\otimes_F F_w)
\]
has idempotents $e_w\in\cO_i$ projecting onto the respective
factors. Thus $L=\bigoplus_{w\mid p}L_w$ with $L_w=e_wL$
for $L\in\{N_i,N_i'\}$.
Since $p\nmid i$, each $K\otimes_F F_w$ is either an unramified
quadratic extension of $F_w$ or $F_w\times F_w$.
In the field case the self-dual lattices $(N_i)_w$ and $(N_i')_w$ are
isometric by \cite[Theorem~7.1]{GrossIncoherent}, also at $p=2$.
In the split case conjugation exchanges the two factors, so the
idempotents $(1,0)$ and $(0,1)$ decompose $L_w$ into two
summands in perfect duality.
Map a basis of the first summand and its dual basis in
the second to the corresponding bases of the other lattice.
The product of these isometries over $w\mid p$ gives an
$\cO_i$-linear isometry $N_i\to N_i'$ that commutes
with $\gamma$ and extends to an element of $I_i(\Q_p)$.
\end{proof}

In the rest of this subsection, $i$ ranges only over the indices
for which $V_i$ is bad at $p$. Fix a $\Z_p[\zeta_i]$-basis of
each $N_i$ and put
\[
 \cO_i=\Z_p[\zeta_i],\qquad H_0=\prod_i\GL_{r_i}(\cO_i),\qquad
 c_i=\begin{cases}2&\text{on a sign space in types } B,D,\\
                   1&\text{otherwise}.\end{cases}
\]
In the additive coordinates of Section~\ref{sec:lattices},
\begin{equation}\label{eq:volume-H0}
 \vol(H_0)=\prod_i\prod_{w\mid p}g_{r_i}(q_w),\qquad
 g_r(q)=\prod_{j=1}^r(1-q^{-j}),
\end{equation}
where $q_w$ is the residue cardinality. Let $\mathcal L$ be
the set of lattices of Lemma~\ref{glue} with these intersections.

Let $\eta=(\eta_i)_i$ range over tuples of nonsingular integral
forms on the $N_i$ as in Subsection~\ref{subsec:measures}.
Write $I$ for the product of the connected isometry groups of
these forms, as in Subsection~\ref{subsec:centralizer}. Put
\[
 H_\eta=\{g\in H_0:g^*\eta g=\eta\},\qquad
 I_N=H_\eta\cap I(\Q_p),\qquad
 (I_N)_\Lambda=\{g\in I_N:g\Lambda=\Lambda\}.
\]
Let $\mathcal L_\eta$ consist of the lattices in $\mathcal L$
satisfying the duality and parity conditions of
Subsection~\ref{subsec:stable-lattices} for $\eta$.

\begin{lemma}\label{coarea}
Let $[\eta]$ run over the $H_0$-orbits of tuples of forms. Then
\begin{equation}\label{eq:orbitbound}
 \sum_{[\eta]}\sum_{[\Lambda]\in I_N\backslash\mathcal L_\eta}
       \frac{1}{\mu_p((I_N)_\Lambda)}
 \;=\; \frac{\prod_i c_i}{\vol(H_0)}
 \sum_{\Lambda\in\mathcal L}
 \int_{\{\eta:\,\Lambda\in\mathcal L_\eta\}}
          \prod_i|\det \mathfrak b_i|_p^{-u_i}\,\prod_i d\eta_i .
\end{equation}
\end{lemma}
\begin{proof}
For fixed $\eta$, the orbit-stabilizer formula gives
\begin{equation}\label{eq:indices}
 \sum_{[\Lambda]\in I_N\backslash\mathcal L_\eta}
 \frac1{\mu_p((I_N)_\Lambda)}
 =\frac{\sum_{[\Lambda]}[I_N:(I_N)_\Lambda]}{\mu_p(I_N)}
 =\frac{\#\mathcal L_\eta}{\mu_p(I_N)} .
\end{equation}
Let $S$ be the set of indices $i$ for which $V_i$ is a sign space
in types $B,D$. By the description of $I$ in
Subsection~\ref{subsec:centralizer}, $I_N$ is the kernel of
\[
 H_\eta\longrightarrow\prod_{i\in S}\{\pm1\},\qquad
 (g_i)_i\longmapsto(\det g_i)_{i\in S}.
\]
For $i\in S$, put $Q(x)=\mathfrak b_i(x,x)/2$ and choose $v\in N_i$
such that $Q(v)$ has minimal $p$-adic valuation among the nonzero
values of $Q$ on $N_i$. For every $x\in N_i$,
\[
 \mathfrak b_i(x,v)=Q(x+v)-Q(x)-Q(v)\in Q(v)\Z_p.
\]
Hence the reflection
\[
 x\longmapsto x-\frac{\mathfrak b_i(x,v)}{Q(v)}v
\]
preserves $N_i$ even at $p=2$. It sends $v$ to $-v$ and fixes
$v^\perp$ pointwise, so its determinant is $-1$. Extending each
reflection by the identity on the other summands gives every
coordinate sign change. Thus the determinant map is surjective and
\[
 [H_\eta:I_N]=2^{|S|}=\prod_i c_i.
\]
Composing with these reflections also shows that the $H_0$-orbit
of $\eta$ determines the tuple of intersections up to $I(\Q_p)$.

Write $\mathcal E_{i,p}$ and $\mathcal F_{i,p}$ for the endomorphism
and form spaces of Subsection~\ref{subsec:measures} on $V_i$.
Consider the orbit map
\[
 f\colon\prod_i\mathcal E_{i,p}^{\times}\longrightarrow
          \prod_i\mathcal F_{i,p},\qquad g\longmapsto g^*\eta g .
\]
Let $1=(1_{r_i})_i$ be the identity of $H_0$. For
$X\in\prod_i\mathcal E_{i,p}$, we have
\[
 (df)_1(X)
 =\left.\frac{d}{dt}\right|_{t=0}(1+tX)^*\eta(1+tX)
 =X^*\eta+\eta X=D_\eta(X).
\]
Thus $(df)_1$ has right inverse $Y\mapsto\tfrac12\eta^{-1}Y$.
The identity $f(hg)=g^*f(h)g$ shows that $f$ is smooth everywhere.

Denote by $T_gM$  the tangent space of a $\Q_p$-analytic manifold
$M$ at $g\in M$.  For $\eta'=f(g)$, the tangent space
to the fibre is $T_g f^{-1}(\eta')=\ker (df)_g$. The exact sequence
\[
 0\longrightarrow T_g f^{-1}(\eta')
 \longrightarrow \prod_i\mathcal E_{i,p}
 \xrightarrow{(df)_g}\prod_i\mathcal F_{i,p}\longrightarrow0
\]
identifies the density space of the middle term with the tensor
product of those of the two outer terms. The quotient density on
the fibre is therefore uniquely determined by
\[
 |dg|_p=\left|\frac{dg}{f^*d\eta'}\right|_p\otimes |d\eta'|_p.
\]
At $g=1$ we have $f(1)=\eta$ and $T_1 f^{-1}(\eta)=\ker D_\eta$,
so the fibre density is exactly $|dg/d\eta|_p$ of
Subsection~\ref{subsec:measures}.

Applying the fibre integration formula of Aizenbud and Avni
\cite[Proposition~3.5\textup{(2)}]{AA} to $\mathbf1_{H_0}$ gives
\[
 \vol(H_0)=\int_{H_0\cdot\eta}
   \left(\int_{f^{-1}(\eta')\cap H_0}
      \left|\frac{dg}{f^*d\eta'}\right|_p\right)|d\eta'|_p .
\]
For $\eta'=f(g)$ with $g\in H_0$, we have
\[
 f^{-1}(\eta')\cap H_0=H_\eta g
 =\bigsqcup_{h\in H_\eta/I_N} hI_Ng.
\]
For each representative $h$, the maps $x\mapsto hxg$ and
$Y\mapsto g^*Yg$ preserve the respective integral lattices and
satisfy $f(hxg)=g^*f(x)g$. Hence the defining identity for the
quotient density gives
\[
 \int_{hI_Ng}\left|\frac{dg}{f^*d\eta'}\right|_p
 =\int_{I_N}|dg/d\eta|_p
 =\vol_{|dg/d\eta|_p}(I_N).
\]
Summing over the cosets and integrating over $H_0\cdot\eta$ gives
\[
 \vol(H_0)=\vol_{d\eta}(H_0\cdot\eta)\,
            [H_\eta:I_N]\,\vol_{|dg/d\eta|_p}(I_N).
\]
Since each $|\det\mathfrak b_i|_p$ is constant on $H_0\cdot\eta$,
\eqref{eq:density} gives
\[
 \frac{1}{\mu_p(I_N)}
 =\frac{\prod_i c_i}{\vol(H_0)}
      \int_{H_0\cdot \eta}\prod_i|\det \mathfrak b_i|_p^{-u_i}\,\prod_i d\eta_i .
\]
Substitute this identity into \eqref{eq:indices}. Since $H_0$
permutes $\mathcal L$, the number
$\#\mathcal L_\eta=\sum_{\Lambda\in\mathcal L}\mathbf1_{\mathcal L_\eta}(\Lambda)$
is constant on $H_0\cdot\eta$. Summing over $[\eta]$ and interchanging
the finite sum over $\Lambda$ with the integral gives \eqref{eq:orbitbound}.
\end{proof}

\subsection{The integral for a fixed lattice}
\begin{lemma}\label{entry}
For $\Lambda\in\mathcal L$, the integral in \eqref{eq:orbitbound}
is at most the product of the following factors, one for each bad
summand $V_i$, where $r_i=\operatorname{rank}_{\cO_i}N_i$.
\[
\begin{array}{l|c}
 \text{form }\eta_i\text{ on }V_i&\text{factor}\\ \hline
 \text{symmetric},\ p=2&2^{-r_i+\min(r_i,N-r_i+1)}\\
 \text{unitary}&\prod_v q_v^{r_i/2}\\
 \text{otherwise}&1
\end{array}
\]
In the unitary row, $v$ runs over the places above $p$ of
$F=\Q(\zeta_i+\zeta_i^{-1})$ ramified in $\Q(\zeta_i)$, with
$q_v$ the size of the residue field of $F_v$.
In type $B$ at $2$, multiply the product once by $2^N$.
\end{lemma}
\begin{proof}
Write $r=r_i$ when considering $V_i$.
Since $N_i=\Lambda\cap V_i$, the natural map
$\Lambda/N_i\hookrightarrow\Q_p^N/V_i$ is injective.
Thus $\Lambda/N_i$ is a finitely generated torsion-free
$\Z_p$-module, hence free. It follows that $N_i$ is a direct
summand of $\Lambda$, so every $\Z_p$-linear map $N_i\to\Z_p$
extends to $\Lambda$. By orthogonality,
\[
 \mathfrak b(x,y)=\mathfrak b_i(\operatorname{pr}_i(x),y)
 \qquad (x\in\Lambda^\#,\ y\in N_i).
\]
Thus restriction of functionals gives
$\operatorname{pr}_i(\Lambda^\#)=N_i^\#$.

If $\Lambda^\#\ne\Lambda$, then $G=B$, $p=2$, and
\[
 \Lambda^\#/\Lambda\subset\tfrac12\Lambda/\Lambda\simeq\mathbf F_2^N,
 \qquad \#(\Lambda^\#/\Lambda)=2 .
\]
There are $2^N-1$ possible lines. Fix $\Lambda^\#$, hence
all $N_i^\#$.

\smallskip\noindent
\emph{(i) Alternating and symmetric forms.}

For a sign space $V_i$, apply the elementary divisor theorem to
$N_i\subseteq N_i^\#$ to choose a $\Z_p$-basis $e_1,\ldots,e_r$
of $N_i$ such that
\[
 N_i=\bigoplus_{j=1}^r\Z_p e_j,\qquad
 N_i^\#=\bigoplus_{j=1}^r p^{-\ell_j}\Z_p e_j,\qquad
 \ell_j\ge0.
\]
Then $|\det \mathfrak b_i|_p^{-1}=p^{\sum\ell_j}$ and the $jk$-entry
is divisible by $p^{\max(\ell_j,\ell_k)}$.
The volume from the entries above the diagonal is bounded by
\[
 p^{-\sum_{j<k}\max(\ell_j,\ell_k)}
 \le p^{-(r-1)\sum_j\ell_j/2}.
\]
This cancels $|\det \mathfrak b_i|_p^{-u_i}$ for alternating forms.
For symmetric forms the diagonal gives another $p^{-\sum_j\ell_j}$.
At $2$ it also gives $2^{-\#\{j:\ell_j=0\}}$, since the
diagonal must be even. Put $U=N_i/2N_i\subset W=\Lambda/2\Lambda$.
By Subsection~\ref{subsec:stable-lattices}, $[\Lambda^\#:\Lambda]\le2$,
so $2\Lambda^\#\subseteq\Lambda$. The radical of $\mathfrak b$
modulo $2$ on $W$ is
\[
 R=\{x\in\Lambda:\mathfrak b(x,\Lambda)\subseteq2\Z_2\}/2\Lambda
   =2\Lambda^\#/2\Lambda\simeq\Lambda^\#/\Lambda.
\]
Thus $\dim R\le1$. Since the induced form on $W/R$ is nondegenerate,
\[
 \dim U^\perp=\dim W-r+\dim(U\cap R)\le N-r+1.
\]
Hence
\[
 \#\{j:\ell_j>0\}=\dim(U\cap U^\perp)\le\min(r,N-r+1).
\]

\smallskip\noindent
\emph{(ii) Hermitian and skew-hermitian forms.}\par\nobreak

Put $K=\Q(\zeta_i)$. Fix $v\mid p$ in $F$ and write $q=q_v$.
For $w\mid v$ in $K$, write $e,f$ for the ramification index and
residue degree of $K_w/F_v$, and $\mathfrak p_w,\mathfrak p_v$ for
the respective maximal ideals. As in \textup{(i)}, choose a basis
of the $w$-component of $N_i$ such that
\[
 N_{i,w}=\bigoplus_{j=1}^r\cO_{K_w}e_{w,j},\qquad
 N_{i,w}^\#=\bigoplus_{j=1}^r\mathfrak p_w^{-\ell_{w,j}}e_{w,j},
 \qquad \ell_{w,j}\ge0 .
\]
Since $u_i=r/2$, the factor at $v$ in
$|\det\mathfrak b_i|_p^{-u_i}=[N_i^\#:N_i]^{r/2}$ is
\[
 \prod_{w\mid v}[N_{i,w}^\#:N_{i,w}]^{r/2}
 =q^{(fr/2)\sum_{w\mid v}\sum_j\ell_{w,j}}.
\]
Let $\bar w$ be the conjugate of $w$ and put
$\mathfrak D_w=\mathfrak D_{K_w/\Q_p}$.
Applying trace duality in each variable as in
Subsection~\ref{subsec:measures} gives
\[
 \eta_{jk,w}:=\eta_i(e_{w,j},e_{\bar w,k})
 \in \mathfrak p_w^{\ell_{w,j}}\mathfrak D_w^{-1}
      \cap\mathfrak p_w^{\ell_{\bar w,k}}\mathfrak D_w^{-1}=\mathfrak p_w^{\max(\ell_{w,j},\ell_{\bar w,k})}\mathfrak D_w^{-1}.
\]

For each independent entry in $K_w$, the normalization in
Subsection~\ref{subsec:measures} gives
\[
 \vol(\mathfrak p_w^a\mathfrak D_w^{-1})
 =[\mathfrak D_w^{-1}:\mathfrak p_w^a\mathfrak D_w^{-1}]^{-1}
 =q^{-fa}\qquad(a\ge0).
\]

If $v$ splits, only the $r^2$ entries at $w$ are independent,
since $\eta_{kj,\bar w}=\pm\overline{\eta_{jk,w}}$.
Put $\ell_j=\ell_{w,j}$ and $\ell'_k=\ell_{\bar w,k}$.
Since $\max(a,b)\ge(a+b)/2$, the local factor is at most
\[
 q^{\frac r2(\sum_j\ell_j+\sum_k\ell'_k)}
 \prod_{j,k}q^{-\max(\ell_j,\ell'_k)}\le1 .
\]

If $v$ does not split, put $\ell_j=\ell_{w,j}$ and
$L^\pm=\{x\in\mathfrak D_w^{-1}:\bar x=\pm x\}$.
Since $\mathfrak p_v\cO_{K_w}=\mathfrak p_w^e$,
\[
 \eta_{jj,w}\in L^\pm\cap\mathfrak p_w^{\ell_j}\mathfrak D_w^{-1}
 \subseteq\mathfrak p_v^{\lfloor\ell_j/e\rfloor}L^\pm .
\]
Since $L^\pm$ has rank one over $\cO_{F_v}$, the $j$-th diagonal
entry has volume at most $q^{-\lfloor\ell_j/e\rfloor}$.
The local factor is therefore at most
\[
 q^{(fr/2)\sum_j\ell_j}
   \prod_{j<k}q^{-f\max(\ell_j,\ell_k)}
   \prod_j q^{-\lfloor\ell_j/e\rfloor}\le\prod_j q^{f\ell_j/2-\lfloor\ell_j/e\rfloor}
 \le\begin{cases}
  1 &(e,f)=(1,2),\\
  q^{r/2} &(e,f)=(2,1).
 \end{cases}
\]
\end{proof}

\subsection{Local bounds for the \texorpdfstring{$\pm 1$}{±1} eigenspaces}
Fix $\varepsilon\in\{1,-1\}$ and suppose that
$S=\ker(\gamma-\varepsilon)$ has dimension $r>0$.
In the notation of Subsections~\ref{subsec:measures}
and~\ref{subsec:local-forms}, $S=V_1$ if $\varepsilon=1$
and $S=V_2$ if $\varepsilon=-1$.
Put $T=S^\perp$ and
$p^e=|\det(\gamma-\varepsilon\mid T)|_p^{-1}$.
Put $u=(r-1)/2$ in type $C$ and $u=(r+1)/2$ otherwise,
as in~\eqref{eq:density}. The Gaussian binomial coefficient
$\genfrac{[}{]}{0pt}{}{e}{j}_p$ counts the $j$-dimensional subspaces
of $\mathbf F_p^e$. For $0<j<e$ it satisfies the recurrence
\cite[(17.2.31)]{DLMF}
\begin{equation}\label{eq:gaussian-recurrence}
 \genfrac{[}{]}{0pt}{}{e}{j}_p
 =\genfrac{[}{]}{0pt}{}{e-1}{j-1}_p
 +p^j\genfrac{[}{]}{0pt}{}{e-1}{j}_p .
\end{equation}
Set
\[
 V_G(p,r,e)=\min\left\{p^{re},\
   \sum_{j=0}^{\min(e,r)} \genfrac{[}{]}{0pt}{}{e}{j}_p\,
                 p^{(r-u)j}\right\}.
\]

Fix the intersections $N_i=\Lambda\cap V_i$.
Let $B_T$ be the product of the resultant factors in Lemma~\ref{glue} for
pairs $V_i,V_j\subseteq T$ and the factors in the table of
Lemma~\ref{entry} for bad summands $V_i\subseteq T$.

\begin{lemma}\label{projection}
The sum of the integrals in \eqref{eq:orbitbound} satisfies
\[
 \sum_{\Lambda\in\mathcal L}
   \int_{\{\eta:\,\Lambda\in\mathcal L_\eta\}}
      \prod_i|\det\mathfrak b_i|_p^{-u_i}\,\prod_i d\eta_i
 \;\le\; B_T\,V_G(p,r,e)
 \begin{cases}
  2^{-r}\bigl(2^{N-r}+\ceil{2^u}\bigr)&(p=2,\ G=B),\\
  2^{-r}&(p=2,\ G=D),\\
  1&\text{otherwise}.
 \end{cases}
\]
\end{lemma}
\begin{proof}
By Lemma~\ref{glue}, the number of choices for $C=\Lambda\cap T$ is
\[
 R_T=\prod_{\substack{i<j\\ V_i,V_j\subseteq T}}
          |\Res(\Phi_i,\Phi_j)|_p^{-r_i r_j}.
\]
By Subsection~\ref{subsec:local-forms}, for every $V_i$ good at $p$,
the lattice $N_i=\Lambda\cap V_i$ is a self-dual direct summand
of $\Lambda$. We may therefore restrict the argument to the $V_i$
bad at $p$. If $S$ is good at $p$, then $e=0$ and
Lemma~\ref{entry} suffices.

For $\Lambda\in\mathcal L$, put
\[
 A=\Lambda\cap S,\quad
 P=\operatorname{pr}_S\Lambda,\quad Q=\operatorname{pr}_T\Lambda.
\]
Since $\Lambda/(A\oplus C)$ is a finite $p$-group, define
\[
 j(\Lambda):=\log_p[\Lambda:A\oplus C]\in\Z_{\ge 0}.
\]
The projections onto $S$ and $T$ have kernels $C$ and $A$ on
$\Lambda$, respectively. They induce isomorphisms
\[
 P/A\xleftarrow{\ \sim\ }\Lambda/(A\oplus C)
       \xrightarrow{\ \sim\ }Q/C.
\]
Hence $[P:A]=[Q:C]=p^{j(\Lambda)}$.
We first bound the summand corresponding to each $\Lambda\in\mathcal L$
by a constant times $p^{-uj(\Lambda)}$ and then sum over $\mathcal L$.

\smallskip\noindent
\emph{(i) The integral for a fixed lattice.}
Write $j=j(\Lambda)$. As in the proof of Lemma~\ref{entry},
$A^\#=\operatorname{pr}_S\Lambda^\#$ and
$C^\#=\operatorname{pr}_T\Lambda^\#$. Since
$[\Lambda:A\oplus C]=p^j$, we have
\[
 [A^\#:P][C^\#:Q]
 =\frac{[A^\#\oplus C^\#:A\oplus C]}{p^{2j}}
 =[\Lambda^\#:\Lambda].
\]

For each $V_i\subseteq T$, fix a nonsingular integral form $\eta_i$
on $N_i$ as in Subsection~\ref{subsec:local-forms}. Write
$\mathfrak b_T=\bigoplus_{V_i\subseteq T}\mathfrak b_i$.
Fix a $\Z_p$-basis $a_1,\ldots,a_r$ of $A$. Let $\mathfrak b_S$ vary
over nonsingular forms on $S$, alternating in type $C$ and symmetric
in types $B,D$. For $\mathfrak b=\mathfrak b_S\oplus\mathfrak b_T$,
write $\Lambda^\#$ for the dual of $\Lambda$ with respect to
$\mathfrak b$. By Subsection~\ref{subsec:stable-lattices}, the domain
of integration on $S$ is
\[
 \mathcal Y:=
 \left\{
 \bigl(\mathfrak b_S(a_i,a_j)\bigr)_{1\le i,j\le r}
 \;\middle|\;
 \begin{array}{l}
  \Lambda\subseteq\Lambda^\#,\quad
  [\Lambda^\#:\Lambda]=
  \begin{cases}
   2 & (G=B,\ p=2),\\
   1 & \text{otherwise},
  \end{cases}\\[4pt]
  \mathfrak b(x,x)\in 2\Z_2\ \text{for all }x\in\Lambda
  \ \text{if }p=2\text{ and }G\in\{B,D\}
 \end{array}
 \right\}.
\]
To bound $\vol(\mathcal Y)$, let $\mathfrak b_S$ and $\mathfrak b'_S$
have Gram matrices in $\mathcal Y$ and put
$\mathfrak b'=\mathfrak b'_S\oplus\mathfrak b_T$.
For any $(x,y),(x',y')\in\Lambda$,
\[
 (\mathfrak b_S-\mathfrak b'_S)(x,x')
 =(\mathfrak b-\mathfrak b')((x,y),(x',y'))\in\Z_p.
\]
Let $M$ be the matrix of the inclusion $A\hookrightarrow P$ with
respect to $a_1,\ldots,a_r$ and a fixed $\Z_p$-basis of $P$.
Restriction of forms from $P$ to $A$ is given by $Y\mapsto M^tYM$. Put
\[
 \mathcal U=\{Y\in\mathcal F_p\cap M_r(\Z_p):
                  Y_{ii}\in2\Z_p\ (1\le i\le r)\},\qquad
 \vol(\mathcal U)=
 \begin{cases}
  2^{-r}&(p=2,\ G=B,D),\\
  1&\text{otherwise}.
 \end{cases}
\]
Since $P=\operatorname{pr}_S\Lambda$, the preceding identity and
the parity condition give
\[
 \mathcal Y\subseteq Y_0+M^t\mathcal U M\qquad(Y_0\in\mathcal Y).
\]
By the proof of Proposition~\ref{prop:mass-formula}\textup{(i)},
\[
 \vol(\mathcal Y)\le\vol(M^t\mathcal U M)
 =|\det M|_p^{2u}\vol(\mathcal U)=p^{-2uj}\vol(\mathcal U).
\]
For $Y\in\mathcal Y$, $|\det Y|_p^{-1}=[A^\#:A]=p^j[A^\#:P]$,
where $[A^\#:P]=[\Lambda^\#:\Lambda]/[C^\#:Q]$ is fixed. Hence
\[
 \int_{\mathcal Y}|\det Y|_p^{-u}\,dY
 \le (p^j[A^\#:P])^u p^{-2uj}\vol(\mathcal U)
 =p^{-uj}[A^\#:P]^u\vol(\mathcal U).
\]

For fixed $C^\#$, the proof of Lemma~\ref{entry} bounds the integral
on $T$ by $B_T/R_T$, since $N_i^\#=\operatorname{pr}_i C^\#$
for $V_i\subseteq T$. If $\Lambda^\#=\Lambda$, both indices
$[A^\#:P]$ and $[C^\#:Q]$ equal $1$.

In type $B$ at $2$ their product is $2$. If $C^\#=Q$, the factor
$[A^\#:P]^u=2^u$ applies without fixing $A^\#$. Otherwise
$A^\#=P$ and $C^\#/Q$ is a line in $\tfrac12 Q/Q$. Thus
\[
 \sum_{C^\#}[A^\#:P]^u
 \le 2^u+(2^{N-r}-1)\le 2^{N-r}+\ceil{2^u}.
\]
Combining the bounds on $S$ and $T$, we obtain
\[
 \int_{\{\eta:\,\Lambda\in\mathcal L_\eta\}}
      \prod_i|\det\mathfrak b_i|_p^{-u_i}\,\prod_i d\eta_i
 \;\le\; \frac{B_T}{R_T}\,p^{-uj(\Lambda)}
 \begin{cases}
  2^{-r}\bigl(2^{N-r}+\ceil{2^u}\bigr)&(p=2,\ G=B),\\
  2^{-r}&(p=2,\ G=D),\\
  1&\text{otherwise}.
 \end{cases}
\]

\smallskip\noindent
\emph{(ii) The weighted sum.}
It remains to prove
\[
 \sum_{\Lambda\in\mathcal L}p^{-uj(\Lambda)}\le R_T V_G(p,r,e).
\]
Since $u\ge0$, Lemma~\ref{glue} gives the first bound
\[
 \sum_{\Lambda\in\mathcal L}p^{-uj(\Lambda)}
 \le\#\mathcal L=R_T\prod_{V_i\subseteq T}|\Phi_i(\varepsilon)|_p^{-rr_i}
 =R_T|\det(\gamma-\varepsilon\mid T)|_p^{-r}=R_Tp^{re}.
\]

For the second bound, fix $C$. The projections give an injection
\[
 \phi\colon D:=Q/C\hookrightarrow S/A,\qquad
 y+C\longmapsto x+A\quad ((x,y)\in\Lambda).
\]
The pair $(D,\phi)$ determines $\Lambda$ since
\[
 (x,y)\in\Lambda\iff y+C\in D\quad\text{and}\quad x+A=\phi(y+C).
\]
Since $(\gamma-\varepsilon)(x,y)=(0,(\gamma-\varepsilon)y)\in\Lambda$,
\[
 D\subseteq U:=(\gamma-\varepsilon)^{-1}C/C,\qquad
 |U|=[C:(\gamma-\varepsilon)C]=p^e .
\]
For $|D|=p^j$, there are at most
$\#\operatorname{Hom}_{\Z_p}(D,S/A)=|D|^r=p^{rj}$ choices for $\phi$.
Indeed, $S/A\simeq(\Q_p/\Z_p)^r$ and each cyclic summand of $D$
of order $p^a$ has $p^a$ homomorphisms to $\Q_p/\Z_p$.

To count subgroups of order $p^j$ in any abelian group $U$ of
order $p^e$, induct on $e$. For $j=0,e$ there is one choice.
Otherwise fix $L\le U$ of order $p$. If $L\subseteq D$,
then $D/L$ has order $p^{j-1}$. Otherwise $D$ maps isomorphically
onto its image in $U/L$, with at most $p^j$ lifts per image
since two sections differ by a homomorphism to $L$.
By induction and \eqref{eq:gaussian-recurrence},
\[
 \#\{D\le U:|D|=p^j\}\le
 \genfrac{[}{]}{0pt}{}{e-1}{j-1}_p
 +p^j\genfrac{[}{]}{0pt}{}{e-1}{j}_p
 =\genfrac{[}{]}{0pt}{}{e}{j}_p .
\]
Each $D$ contributes at most $p^{rj}p^{-uj}=p^{(r-u)j}$.
This proves the second bound for $e<r$. If $e\ge r$, use
this count only for $j<r$. For $j\ge r$ we have
\[
 \sum_{\substack{\Lambda\in\mathcal L\\j(\Lambda)\ge r}}
 p^{-u j(\Lambda)}
 \le p^{-ur}\#\mathcal L
 =R_T p^{r(e-r)}p^{(r-u)r}
 \le R_T\genfrac{[}{]}{0pt}{}{e}{r}_p p^{(r-u)r}.
\]
Indeed, the $p^{r(e-r)}$ linear maps $\mathbf F_p^r\to\mathbf F_p^{e-r}$
have distinct graphs of dimension $r$ in $\mathbf F_p^e$.
Thus the term $j=r$ suffices for all $j(\Lambda)\ge r$.
\end{proof}

\section{The global factors}\label{sec:global}

\subsection{The good places}
Fix the characteristic polynomial of $\gamma$ and a nonzero summand
$V_i=\ker\Phi_i(\gamma)$. As in Subsection~\ref{subsec:centralizer},
write $\mathfrak b_i=\mathfrak b|_{V_i\times V_i}$ and let
$K=\Q(\zeta_i)$ act on $V_i$ by $\zeta_i x=\gamma x$.

For $i=1,2$, we have $K=\Q$. The bilinear form $\mathfrak b_i$ on
$V_i$ is alternating in type $C$ and symmetric in types $B,D$.

For $i\ge3$, put $F=\Q(\zeta_i+\zeta_i^{-1})$.
The rational form $\mathfrak b_i$ determines a unique $K$-valued
form $\eta_i$ by
\[
 \operatorname{Tr}_{K/\Q}\bigl(c\,\eta_i(x,y)\bigr)
 =\mathfrak b_i(cx,y)\qquad(c\in K,\ x,y\in V_i).
\]
The form $\eta_i$ is skew-hermitian over $K/F$ in type $C$ and
hermitian over $K/F$ in types $B,D$.

Good and bad primes for $V_i$ are defined in
Subsection~\ref{subsec:local-forms}.

\begin{lemma}\label{lem:global-isometry}
Let $\beta,\beta'$ be nondegenerate forms on $V_i$ of the type
described above, each admitting a self-dual lattice at every good
prime. If their signatures at infinity agree
(Lemma~\ref{lem:signatures}) and they are isometric over
$K\otimes_\Q\Q_p$ at every bad prime $p$, then there exists
$g\in\GL_K(V_i)$ such that
\[
 \beta'(gx,gy)=\beta(x,y)\qquad(x,y\in V_i).
\]
\end{lemma}
\begin{proof}
For alternating forms, both $\beta$ and $\beta'$ admit symplectic
bases by Elman--Karpenko--Merkurjev \cite[Proposition~1.8]{EKM}.

For symmetric forms, $\det\beta/\det\beta'$ is positive by equality
of signatures and has even valuation at every prime by self-duality
at good primes and local isometry at bad primes. Thus the determinants
agree modulo $\Q^{\times2}$. At every good prime both Hasse invariants
are $1$ by \cite[Theorem~6.1]{GrossIncoherent}. Apply
\cite[Chapter~IV, \S3.3, Corollary to Theorem~9]{SerreArithmetic}.

For hermitian forms apply \cite[\S3, Theorems~3.1 and~7.1]{GrossIncoherent}.
In the skew-hermitian case apply the same results to
$(\zeta_i-\zeta_i^{-1})\beta$ and $(\zeta_i-\zeta_i^{-1})\beta'$,
since $\zeta_i-\zeta_i^{-1}$ is a unit at every good prime.
\end{proof}

Let $I_m$ be the factor of $I$ acting on $V_m$ as in
Subsection~\ref{subsec:centralizer}. For every prime $p$ at which
$V_m$ is good, put
\[
 N_m=\Lambda_p\cap(V_m\otimes_\Q\Q_p),\qquad
 K_p^{I_m}=\{g\in I_m(\Q_p):gN_m=N_m\}.
\]
By Subsection~\ref{subsec:local-forms}, $N_m$ is self-dual,
as required in Lemma~\ref{lem:global-isometry}.

Put $h_m=\sum_{i=1}^{m-1}1/i$.
\begin{lemma}\label{lem:euler}
With the normalization of \eqref{eq:density} and the product
convention of \eqref{eq:tamagawa}, we have
\[
 \prod_{p:\,V_m\text{ good at }p}\frac{1}{\mu_p(K_p^{I_m})}
 \le
 \begin{cases}
  3 & I_m=\Sp_{2t}\text{ or }\SO_{2t+1},\\
  4 & I_m=\SO_{2t},\ t\ge2,\\
  8\cdot2^{L/2}\prod_{p\in S}(1+p^{-1}) & I_m=\SO_2,\\
  (3^{[r_m>1]}h_m)^{[F:\Q]}\prod_{w\in S}(1+q_w^{-1})
      & I_m=\Res_{F/\Q}U(\eta_m).
 \end{cases}
\]
In the last two rows, $S$ consists of the places above bad primes
for $V_m$ that are unramified in the discriminant field of $\SO_2$
or in $K/F$, respectively. Here $K=\Q(\zeta_m)$,
$F=\Q(\zeta_m+\zeta_m^{-1})$ and $q_w$ is the residue cardinality at $w$.
\end{lemma}
\begin{proof}
At a good prime $p$, let $\mathcal I_m$ be the $\Z_p$-model of
$I_m$ defined by the self-dual lattice $N_m$, so that
$\mathcal I_m(\Z_p)=K_p^{I_m}$. The differential $D_\eta$ of
Subsection~\ref{subsec:measures} is surjective over $\Z_p$
(use the surjectivity of the trace in the unramified unitary case).
Thus $\mathcal I_m$ is smooth. Since $|\det(\mathfrak b_m|_{N_m})|_p=1$,
the density \eqref{eq:density} gives the tangent lattice
$\operatorname{Lie}(\mathcal I_m)$ at the identity volume $1$.
By Weil's volume formula
\cite[\S2.2.5]{WeilAdeles},
\[
 \mu_p(K_p^{I_m})=\frac{\#\mathcal I_m(\mathbf F_p)}{p^{\dim I_m}}.
\]
By \cite[Theorem~1.6.22 and Table~1.3]{BHR}, using
$[\mathrm O_d(\mathbf F_p):\SO_d(\mathbf F_p)]=2$ for odd $p$,
\[
 \frac{\#\mathcal I_m(\mathbf F_p)}{p^{\dim I_m}}
 =\begin{cases}
  \prod_{i=1}^t(1-p^{-2i}) & I_m=\Sp_{2t}\text{ or }\SO_{2t+1},\\
  (1-\chi(p)p^{-t})\prod_{i=1}^{t-1}(1-p^{-2i}) & I_m=\SO_{2t},\\
  \prod_{w\mid p}\prod_{j=1}^{r_m}(1-\chi(w)^jq_w^{-j})
      & I_m=\Res_{F/\Q}U(\eta_m),
 \end{cases}
\]
where $\chi$ is the discriminant character of $\SO_{2t}$ or the
quadratic character of $K/F$, respectively. Integral comparison gives
\[
 \zeta(2)<5/3,\qquad
 \log\zeta(j)\le2^{-j}(1+2/(j-1))\quad(j\ge3).
\]
Hence
\[
 \prod_{i\ge1}\zeta(2i)\le\prod_{j\ge2}\zeta(j)
 \le\tfrac53 e^{1/2}<3,\qquad
 \zeta(t)\prod_{i=1}^{t-1}\zeta(2i)
 \le(\tfrac53)^2e^{1/6}<4\quad(t\ge2).
\]

For $\SO_2$ and the unitary groups, with $q_p=p$ over $\Q$,
\[
 \prod_{w\text{ good}}(1-\chi(w)q_w^{-1})^{-1}
 =L(1,\chi)\prod_{w\in S}(1-\chi(w)q_w^{-1})
 \le L(1,\chi)\prod_{w\in S}(1+q_w^{-1}).
\]

To bound $L(1,\chi)$ in both cases, we use
$|L(1,\psi)|\le h_d$ for any nonprincipal Dirichlet character
$\psi$ modulo $d$. Indeed, $\sum_{a=1}^d\psi(a)=0$, so for each
$\ell\ge0$,
\[
 \left|\sum_{a=1}^d\frac{\psi(a)}{\ell d+a}\right|
 =\left|\sum_{a=1}^{d-1}\psi(a)
   \left(\frac1{\ell d+a}-\frac1{(\ell+1)d}\right)\right|\le\sum_{a=1}^{d-1}
   \left(\frac1{\ell d+a}-\frac1{(\ell+1)d+a}\right).
\]
Summing over $\ell$, the intermediate terms cancel for each $a$,
giving $|L(1,\psi)|\le\sum_{a=1}^{d-1}1/a=h_d\le 2+\log d$.

For $\SO_2$, ellipticity makes $\chi$ nontrivial. Let $d$ be its conductor.
An odd prime $p\mid d$ requires a factor of order $p^v$
or $2p^v$, using at least $(p-1)/2$ of the $L$ positions.
Consequently
\[
 d\le8\prod_{\substack{p\ {\rm bad}\\ p>2}}p
 \le8\cdot3^L,\qquad 2+\log(8\cdot3^L)\le 8\cdot2^{L/2},
\]
where the product is for this sign space. For the unitary group
\[
 L(1,\chi)=\lim_{z\to1}\frac{\zeta_K(z)}{\zeta_F(z)}
 =\prod_{\substack{\psi\bmod m\\\psi(-1)=-1}}L(1,\psi^*)
 \le h_m^{[F:\Q]},
\]
where $\psi^*$ is the primitive character inducing $\psi$.
Each $\psi^*$ is odd and has conductor $d\mid m$, so
$|L(1,\psi^*)|\le h_d\le h_m$.
For the remaining degrees use
$\prod_{j\ge2}\zeta_F(j)\le3^{[F:\Q]}$.
\end{proof}

\subsection{The mass for a fixed characteristic polynomial}
Recall from Subsection~\ref{subsec:centralizer} that the standard
representation of $G_n$ has dimension $N=2n+[G=B]$.
Fix the characteristic polynomial of $\gamma$ on $\Q^N$
\[
 P=\Phi_1^a\Phi_2^b\prod_{m\ge3}\Phi_m^{r_m},
 \qquad L=\sum_{m\ge3}s_mr_m,\qquad s_m=\varphi(m)/2 .
\]
The sign spaces $V_1=\ker(\gamma-1)$ and $V_2=\ker(\gamma+1)$
of Subsection~\ref{subsec:measures} have dimensions $a$ and $b$,
respectively. Put $A_G(0,N)=1$. For a sign space of dimension
$r>0$, put $t=\lfloor r/2\rfloor$ and set
\begin{equation}\label{eq:signvol}
\begin{split}
 A_C(2t,N)&=12\cdot 2^t Z(t),\\
 A_B(r,N)=A_D(r,N)&=
 2^{1+t[r\text{ even}]}\cdot32\cdot2^{\min(r,N-r+1)}
 8\cdot2^{L/2}
 \begin{cases}Z(t)&r\text{ odd},\\Z(t-1)g(t)&r\text{ even}.\end{cases}
\end{split}
\end{equation}

For $m\ge3$ and $r=r_m>0$, put $s=s_m$, $K=\Q(\zeta_m)$,
$F=\Q(\zeta_m+\zeta_m^{-1})$ and
\begin{equation}\label{eq:unitary}
 J(m,r)=2\cdot 2^{sr}(D_K^{r^2}\Delta_m^r)^{1/4}
  \left(3^{[r>1]}h_m\prod_{j=1}^r g(j)\right)^s
                 \prod_{p\mid m} B_p(m,r).
\end{equation}
For $p^v\Vert m$, set $b_0=m/p^v$ and $e=\varphi(p^v)$. Define
\begin{equation}\label{eq:unitprime}
 B_p(m,r)=
 \begin{cases}
  4p^{r/2},&b_0\le2,\ p=2,\\
  12p^{r/2},&b_0\le2,\ p>2,\\
  \left(1+\dfrac{1}{p^f-2}\right)^{2k}
    (1+p^{-\lceil f/2\rceil})^{2k},&b_0>2 .
 \end{cases}
\end{equation}
In the last row, $f$ is the multiplicative order of $p$ modulo
$b_0$, which is well defined since $p\nmid b_0$. Explicitly,
\[
 f=\ord_{b_0}(p)=\min\{d\in\Z_{\ge1}:p^d\equiv1\pmod{b_0}\},
 \qquad k=\frac{2s}{ef}.
\]

For each $V_i$ bad at $p$, let $b_{i,p}$ be its entry in the table
of Lemma~\ref{entry}. In the notation of \eqref{eq:orbitbound}, put
\begin{equation}\label{eq:local-mass-ratio}
 C_p=
 \left(\prod_{i:\,V_i\text{ bad at }p}b_{i,p}\right)^{-1}
 \sum_{\Lambda\in\mathcal L}
 \int_{\{\eta:\,\Lambda\in\mathcal L_\eta\}}
       \prod_i|\det\mathfrak b_i|_p^{-u_i}\,\prod_i d\eta_i .
\end{equation}
If every summand is good at $p$, set $C_p=1$. In type $B$ the
additional factor $2^N$ of Lemma~\ref{entry} enters the bound for $C_2$.

\begin{proposition}\label{prop:fixed-polynomial-mass}
For the classes $[\gamma]$ of Lemma~\ref{lem:elliptic-class}
with characteristic polynomial $P$, we have
\begin{equation}
\label{eqn: bounding-M-gamma}
 \sum_{[\gamma]}M(\gamma)
 \le 2\,A_G(a,N)A_G(b,N)
       \prod_{\substack{m\ge3\\r_m>0}} J(m,r_m)\prod_p C_p .
\end{equation}
\end{proposition}
\begin{proof}
By Lemma~\ref{lem:global-isometry}, the signatures and the local
isometry classes at the bad primes determine at most one tuple of
global forms. By Subsection~\ref{subsec:centralizer}, each tuple
determines at most one conjugacy class under the full group of
rational isometries of $\mathfrak b$. In type $C$ this group is
$G(\Q)$. In types $B,D$, if $g_1,g_2\in\mathrm O(\mathfrak b)(\Q)$
have the same determinant, then $h=g_2g_1^{-1}\in\SO(\mathfrak b)(\Q)$
and
\[
 g_2\gamma g_2^{-1}=h(g_1\gamma g_1^{-1})h^{-1}.
\]
Thus the two possible determinants $\pm1$ give at most two
$G(\Q)$-conjugacy classes per tuple, which accounts for the factor $2$ in \eqref{eqn: bounding-M-gamma}.
In type $B$, $N$ is odd, so replacing $g$ by $-g$ reverses the
sign of its determinant without changing $g\gamma g^{-1}$.
Only type $D$ can therefore require the factor $2$.

For each $V_i$ good at $p$, Lemma~\ref{lem:good-lattice-orbit}
gives a single $I_i(\Q_p)$-orbit of $\gamma$-stable self-dual
lattices. Thus the local sum for $V_i$ consists of the single
term $1/\mu_p(K_p^{I_i})$ of Lemma~\ref{lem:euler}.

In the next display, the products over $i$ are restricted to
the summands $V_i$ bad at $p$. By \eqref{eq:local-mass-ratio}, the sum of
integrals in \eqref{eq:orbitbound} is $C_p\prod_i b_{i,p}$.
Substituting this value and the formula for $\vol(H_0)$
in \eqref{eq:volume-H0} into \eqref{eq:orbitbound} gives
\[
 \sum_{[\eta]}\sum_{[\Lambda]\in I_N\backslash\mathcal L_\eta}
       \frac{1}{\mu_p((I_N)_\Lambda)}
 =\frac{\prod_i c_i}{\vol(H_0)}\,C_p\prod_i b_{i,p}
 =C_p\prod_i\frac{c_i b_{i,p}}{\prod_{w\mid p}g_{r_i}(q_w)} .
\]
We use
\[
 g_r(2)\ge(1-2^{-1})(1-2^{-2})
            \left(1-\sum_{j\ge3}2^{-j}\right)>\tfrac14,\qquad
 g_r(q)^{-1}\le\left(1-\sum_{j\ge1}q^{-j}\right)^{-1}
             =1+\frac1{q-2}\quad(q\ge3).
\]

\emph{Sign spaces.}
Combine \eqref{eq:tamagawa} with Lemmas~\ref{arch},
\ref{lem:signatures} and~\ref{lem:euler}. For $\Sp_{2t}$ this gives
$2^t Z(t)\cdot4\cdot3=A_C(2t,N)$, with $4$ bounding
$g_{2t}(2)^{-1}$.

In types $B,D$, let $V_i$ be a sign space of dimension $r$ and put
$I_i=\SO(\mathfrak b_i)$. Since $V_i$ is bad at $2$, its factor
in the local sum above is $c_i b_{i,2}/g_r(2)$, with $c_i=2$
by Subsection~\ref{subsec:local-forms}. We include $b_{i,2}$ in
the calculation below. By the bound following
Proposition~\ref{prop:mass-formula}, $\tau(I_i)\le2$.
Among the orthogonal groups in Lemma~\ref{lem:euler}, only
$\SO_2$ has a factor $1+p^{-1}$ for each $p\in S$.
Thus the constant $32$ in \eqref{eq:signvol} comes from
\[
 \tau(I_i)\,g_r(2)^{-1}c_i
 \begin{cases}
  (1+2^{-1}) & r=2,\ 2\in S,\\
  1 & \text{otherwise}
 \end{cases}
 \ \le\ 2\cdot4\cdot2\cdot2=32.
\]
After removing the factors $1+p^{-1}$ for $p\in S$, the three
orthogonal bounds in Lemma~\ref{lem:euler} are $3$, $4$ and
$8\cdot2^{L/2}$, all at most $8\cdot2^{L/2}$.
The first row of the table in Lemma~\ref{entry} gives
$b_{i,2}=2^{-r+\min(r,N-r+1)}$ for a sign space in types $B,D$.
Multiplying the powers of $2$ in Lemma~\ref{arch}\textup{(i)}
and \eqref{eq:signatures} by $b_{i,2}$ gives
\[
 \begin{aligned}
  2^{2t}\cdot 2^{t+1}\cdot 2^{-2t+\min(r,N-r+1)}
    &=2^{t+1}\cdot 2^{\min(r,N-r+1)} &&(r=2t),\\
  2^{t+1}\cdot 2^{t+1}\cdot 2^{-(2t+1)+\min(r,N-r+1)}
    &=2\cdot 2^{\min(r,N-r+1)} &&(r=2t+1).
 \end{aligned}
\]
This gives \eqref{eq:signvol}. The second row of \eqref{eq:unitprime}
includes the factors for sign spaces at bad odd primes.

\emph{Unitary factors.}
Let $m\ge3$, $r=r_m>0$, $s=[F:\Q]=s_m$ and
$I_m=\Res_{F/\Q}U(\eta_m)$ as in Subsection~\ref{subsec:centralizer}.
By the bound following Proposition~\ref{prop:mass-formula}
and Lemma~\ref{arch}\textup{(ii)},
\[
 \tau(I_m)\le2,\qquad
 \frac{1}{\vol_\mu(I_m^c)}
 \le (D_K^{r^2}\Delta_m^r)^{1/4}
      \left(\prod_{j=1}^r g(j)\right)^s .
\]
Let $S$ consist of the places $w$ of $F$ unramified in $K/F$
above primes at which $V_m$ is bad. Lemma~\ref{lem:euler} gives
\[
 \prod_{p:\,V_m\text{ good at }p}\frac{1}{\mu_p(K_p^{I_m})}
 \le (3^{[r>1]}h_m)^s\prod_{w\in S}(1+q_w^{-1}).
\]
These bounds are independent of the signatures at the $s$ real
places of $F$. By \eqref{eq:signatures}, summing $d((I_m)_\R)$
over the signatures gives $2^{sr}$. Thus the Tamagawa number,
the archimedean factor and the product over good primes in
\eqref{eq:tamagawa} together give at most
\[
 2\cdot 2^{sr}(D_K^{r^2}\Delta_m^r)^{1/4}
 \left(3^{[r>1]}h_m\prod_{j=1}^r g(j)\right)^s
 \prod_{w\in S}(1+q_w^{-1}).
\]
By \eqref{eq:unitary}, the factor preceding the product over $S$
is $J(m,r)/\prod_{p\mid m}B_p(m,r)$. For each $p$ at which
$V_m$ is bad, multiply the factor for $V_m$ in the local sum
\eqref{eq:orbitbound} by the factors indexed by $w\in S$ above
$p$. Since $c_m=1$ by Subsection~\ref{subsec:local-forms},
the product to be bounded is
\begin{equation}\label{eq:unitary-local}
 T_{m,p}:=b_{m,p}\prod_{u\mid p}g_r(q_u)^{-1}
        \prod_{\substack{w\in S\\w\mid p}}(1+q_w^{-1}).
\end{equation}
Here $u$ runs over places of $K$ and $w$ over places of $F$.

\emph{Bad primes.}
Fix $p$ and keep $C_p$ separate as in \eqref{eqn: bounding-M-gamma}.
For $p=2$ omit the sign spaces throughout, since \eqref{eq:signvol}
already includes their factors at $2$. For each summand $V_i$ of
the decomposition $\Q_p^N=\bigoplus_i V_i$ in
Subsection~\ref{subsec:local-forms} that is bad at $p$, write
$i=b_0p^v$, where $p\nmid b_0$ and $v\ge0$. Group the summands
by $b_0$.

Note that the product in \eqref{eq:unitary} contains $B_p(m,r_m)$ only
when $p\mid m$. Since $p\nmid b_0$, there is no separate factor
$B_p(b_0,r_{b_0})$ for $V_{b_0}$.
For $V_{b_0}\ne0$, we have
\[
 \begin{aligned}
 V_{b_0}\text{ is bad at }p
 &\iff p\mid\Res(\Phi_{b_0},\Phi_j)
     \quad\text{for some }j\ne b_0\text{ with }V_j\ne0\\
 &\iff V_{b_0p^v}\ne0\quad\text{for some }v\ge1.
 \end{aligned}
\]
The first equivalence is the common root condition in
Subsection~\ref{subsec:local-forms}. For the second, use
Apostol's formula \cite[Theorem~4]{Apostol} when $\min(b_0,j)>1$
and $|\Res(\Phi_1,\Phi_m)|=\Phi_m(1)$ when one index is $1$
and the other is $m>1$ (see the formula before Lemma~\ref{arch}).

For a sign space $V_i$ ($i=1,2$), put
\[
 T_{i,p}=
 \begin{cases}
  1 & p=2 \quad\text{(already included in \eqref{eq:signvol})},\\
  c_i(1+p^{-1})/g_{r_i}(p) & p>2 \quad\text{by \textup{(i)} below}.
 \end{cases}
\]
For each $m=b_0p^v\ge3$ with $v\ge1$ and $r=r_m>0$, we show below
that $B_p(m,r)$ in \eqref{eq:unitprime} satisfies
\[
 T_{m,p}\le B_p(m,r),\qquad
 T_{b_0,p}\,T_{m,p}\le B_p(m,r)\quad\text{if }V_{b_0}\ne0.
\]
When $V_{b_0}$ is bad at $p$, the equivalence above guarantees
at least one such $m$. We use the second inequality for one
such $m$ and the first for all the others, so that $T_{b_0,p}$
is counted exactly once.

\textup{(i) $b_0\le2$.}
Here $K=\Q(\zeta_{p^v})$. Since $\Phi_{p^v}(1+X)$ is Eisenstein
at $p$, the prime $p$ is totally ramified in $K$. The unique
places $u$ of $K$ and $w$ of $F$ above $p$ satisfy $q_u=q_w=p$,
and $w$ ramifies in $K/F$. Hence $w\notin S$ and
$b_{m,p}=p^{r/2}$ by Lemma~\ref{entry}. Thus
\eqref{eq:unitary-local} reduces to
\[
 T_{m,p}=\frac{p^{r/2}}{g_r(p)}
 \le \begin{cases}
  4p^{r/2} & p=2,\\
  2p^{r/2} & p>2,
 \end{cases}
\]
since $g_r(2)^{-1}<4$ and $g_r(p)^{-1}\le1+1/(p-2)\le2$ for $p>2$.
This proves the first row of \eqref{eq:unitprime}.

For odd $p$ and $V_{b_0}\ne0$, we have $b_{b_0,p}=1$ by
Lemma~\ref{entry} and $c_{b_0}\le2$ by Subsection~\ref{subsec:local-forms}.
Lemma~\ref{lem:euler} gives at most $1+p^{-1}$ for the possible
$\SO_2$ factor at $p$. This justifies the bound $T_{b_0,p}$
for the sign space. Multiplying by $T_{m,p}$ in \eqref{eq:unitary-local}
gives
\[
 T_{b_0,p}\,T_{m,p}
 =\frac{c_{b_0}(1+p^{-1})}{g_{r_{b_0}}(p)}
 \frac{p^{r/2}}{g_r(p)}
 \le 2p^{r/2}\cdot2\cdot2(1+p^{-1})<12p^{r/2},
\]
as in the second row of \eqref{eq:unitprime}.

\textup{(ii) $b_0>2$.}
Since $p\nmid b_0$, the $b_0$-th roots of unity in
$\overline{\mathbf F}_p$ form a cyclic group of order $b_0$.
For any generator $\xi$, the primitive roots are precisely
$\xi^a$ with $a\in(\Z/b_0\Z)^\times$, so there are $\varphi(b_0)$
of them. For $\operatorname{Frob}_p(x)=x^p$ and $d\ge1$,
\[
 \operatorname{Frob}_p^d(\xi)=\xi
 \iff \xi^{p^d-1}=1
 \iff p^d\equiv1\pmod{b_0}.
\]
Thus each orbit has length $f=\ord_{b_0}(p)$. The orbits give
$\varphi(b_0)/f$ distinct irreducible factors of $\Phi_{b_0}$
modulo $p$, each of degree $f$. Since
\[
 \cO_{\Q(\zeta_{b_0})}/p\cO_{\Q(\zeta_{b_0})}
 \simeq \mathbf F_p[X]/(\Phi_{b_0}(X))
 \simeq \prod_{j=1}^{\varphi(b_0)/f}\mathbf F_{p^f},
\]
there are $\varphi(b_0)/f$ places of $\Q(\zeta_{b_0})$ above $p$,
all unramified of residue degree $f$. Adjoining $\zeta_{p^v}$ is
totally ramified at each of these places, since
$\Phi_{p^v}(1+X)$ remains Eisenstein there. Since $m=b_0p^v$
and $p\nmid b_0$, the integer $k$ defined after
\eqref{eq:unitprime} satisfies
\[
 k=\frac{2s}{ef}
   =\frac{\varphi(m)}{\varphi(p^v)f}=\frac{\varphi(b_0)}{f}.
\]
Thus both $\Q(\zeta_{b_0})$ and $\Q(\zeta_m)$ have $k$ places
above $p$, each with residue cardinality $p^f$.

For $i=m$ or $b_0$, put $K_i=\Q(\zeta_i)$ and
$F_i=\Q(\zeta_i+\zeta_i^{-1})$. Complex conjugation sends
$\zeta_{b_0}$ to $\zeta_{b_0}^{-1}$, which has a different
reduction since $b_0>2$. Hence no inertia group above $p$ contains
complex conjugation. Thus $K_i/F_i$ is unramified above $p$
and $b_{i,p}=1$ by Lemma~\ref{entry}. There are at most $k$ places
$w$ of $F_i$ above $p$. For $u\mid w$ in $K_i$, the residue
degree of $u$ over $w$ is $1$ or $2$, so $q_w\ge p^{\lceil f/2\rceil}$.
Since $b_0\mid p^f-1$, we have $p^f>2$. For each nonzero $V_i$,
the two products in \eqref{eq:unitary-local} satisfy
\[
 \prod_{u\mid p}g_{r_i}(q_u)^{-1}
 \le\left(1+\frac1{p^f-2}\right)^k,\qquad
 \prod_{w\mid p}(1+q_w^{-1})
 \le(1+p^{-\lceil f/2\rceil})^k .
\]
Thus $T_{m,p}$ and, if $V_{b_0}\ne0$, $T_{b_0,p}$ are each at most
$B_p(m,r)^{1/2}$ by the last row of \eqref{eq:unitprime}.

For each $p$ the remaining factors are therefore bounded by
$\prod_{m\ge3,\,p\mid m,\,r_m>0}B_p(m,r_m)$. Multiplying over
$p$ gives the products in \eqref{eq:unitary} and proves
\eqref{eqn: bounding-M-gamma}.
\end{proof}

\subsection{The factors of order greater than two}
For $1\le i<j$, let $R_{ij}=|\Res(\Phi_i,\Phi_j)|$. Then
$R_{ij}=p^{\varphi(i)}$ if $j/i$ is a positive power of a prime
$p$, and $R_{ij}=1$ otherwise. This follows from
\cite[Theorem~4]{Apostol} for $i>1$ and from $R_{1j}=\Phi_j(1)$
for $i=1$.
For each integer $L\ge0$, put
\begin{equation}\label{eq:UL}
 U_L=\sum_{\sum_{m\ge3}s_m r_m=L}
      \prod_{m:\,r_m>0}J(m,r_m)
      \prod_{3\le i<j} R_{ij}^{r_i r_j}.
\end{equation}
We take $U_0=1$. For $L\ge1$ put
\[
 q_L=\max\{3/5,\tfrac12\log_2(2L/27)\},\qquad q_0=3/5 .
\]

We bound each summand of \eqref{eq:UL} by $2^{q_LL^2+11L/2+8}$
and the number of summands by $2^{3L/2+7}$. The term $-x^2/10$
in \eqref{orderbound} will be used for the resultant $R_{4,12}$.

\begin{lemma}\label{lem:oneorder}
Let $m\ge3$, $s=\varphi(m)/2$, $r\ge1$ and $x=sr\le L$.
For $s\ge2$ we have
\begin{equation}\label{orderbound}
 \log_2 J(m,r)\le \tfrac{11}2 x+(q_L-\tfrac1{10})x^2 .
\end{equation}
For $s=1$, put $a_3=2$, $a_4=1$ and $a_6=5$. Then
\begin{equation}\label{smallorder}
 \log_2 J(m,r)\le \tfrac{11}2 r+a_m+
        \tfrac{r^2}{2}\log_2\bigl(\sqrt{D_K}\,r/27\bigr).
\end{equation}
\end{lemma}
\begin{proof}
The cyclotomic discriminant formula gives
\[
 D_K^{1/(2s)}=m\prod_{p\mid m}p^{-1/(p-1)}
 \le\varphi(m)=2s,
 \qquad (1+1/(p-1))^{p-1}\le p.
\]
By concavity of $(r-t)\log t$, the trapezoidal rule gives
\[
 \log\prod_{j=1}^r(j-1)!
 =\sum_{\ell<r}(r-\ell)\log\ell
 \le\int_1^r(r-t)\log t\,dt
 =\tfrac{r^2}2\log r-\tfrac{3r^2}4+r-\tfrac14.
\]
Since $2\pi e^{3/2}>28$ and $1-\tfrac12\log(2\pi)<1/10$,
\[
 \log\prod_{j=1}^r g(j)
 \le \tfrac{r^2}2\log(r/28)+r/10-1/4
 \le \tfrac{r^2}2\log(r/27),
\]
where $r/10-1/4\le r^2/56\le\tfrac12 r^2\log(28/27)$. Hence
\begin{equation}\label{unitgamma}
 D_K^{r^2/4}\left(\prod_{j\le r}g(j)\right)^s
 \le\left(\frac{D_K^{1/(2s)}r}{27}\right)^{x^2/(2s)}
 \le 2^{q_Lx^2/s}.
\end{equation}

\smallskip\noindent
\emph{The case $s\ge2$.}
We first show that
\begin{equation}\label{unitfinite}
 \prod_{p\mid m} B_p(m,r)\le 2^{3s+x}.
\end{equation}
Write $B_p=B_p(m,r)$. Suppose first that $b_0>2$ for every
$p\mid m$. In \eqref{eq:unitprime}, $2k=4s/(ef)$ and $f\ge2$
for $p=2,3$. Thus, when present,
\[
 B_2^{1/s}\le\tfrac94,\qquad B_3^{1/s}\le\tfrac87\cdot\tfrac43,
 \qquad \tfrac94\cdot\tfrac87\cdot\tfrac43<4.
\]
Indeed, at $2$ either $f=2$, so $b_0=3$, $e=s$ and
$B_2=(9/4)^2$, or $f\ge3$ and
$B_2^{1/s}\le(7/6\cdot5/4)^{4/3}<2$.
For $p\ge5$, use $e\ge p-1$ and $\log(1+t)\le t$ to obtain
\[
 \frac{\log_2 B_p}{s}
 \le\frac6{p-1}\left(\frac1{p-2}+\frac1p\right)
 =\frac{12}{p(p-2)},\qquad
 \sum_{\substack{a\ge5\\a\ {\rm odd}}}\frac{12}{a(a-2)}=2 .
\]
Thus $\prod_{p\mid m}B_p\le2^{4s}\le2^{3s+x}$.

If $b_0\le2$ for some $p\mid m$, then $m=p^v$ or $2p^v$
with $p$ odd in the latter case.
Since $p\le 2s+1\le4^s$, we have $B_p\le12p^{r/2}\le2^{2s+x}$.
The only possible extra factor is $B_2$ with $f\ge3$, proving
\eqref{unitfinite}.

We have $m\le4s^2$, since
$\varphi(m)^2/m=\prod_{p^v\Vert m}p^{v-2}(p-1)^2\ge1$
except for $m=2,6$. Indeed only $2\Vert m$ gives a factor below
one, and every odd prime power other than $3$ gives a factor above two.
Hence
\[
 h_m\le1+\log(4s^2)\le 2\sqrt{2s}\le2s,
\]
where the middle inequality follows from $\log u\le\log2+(u-2)/2$
at $u=\sqrt{2s}$. Combining \eqref{eq:unitary} and \eqref{unitfinite}
with $\Delta_m\le4^s$ and $3^{[r>1]}\le4^{r-1}$ gives
\[
 \frac{\log_2 J(m,r)}s-\frac{11r}2
 \le \frac1s+\log_2 h_m-(r-1)+
 \begin{cases}
  \log_2(\sqrt{2s}/(2\pi)),&r=1,\\
  q_Lr^2,&r\ge2 .
 \end{cases}
\]
Here we used $g(1)=1/(2\pi)$ for $r=1$ and \eqref{unitgamma}
for $r\ge2$. For $r=1$ the right side is at most
\[
 \frac1s+\log_2(2s/\pi)\le\frac s2\le(q_L-\tfrac1{10})s,
\]
since $2/\pi<2^{-1/2}$ and $1/s+\log_2 s\le(s+1)/2$.
The latter holds at $s=2,3$ and follows by induction from
$\log_2(1+1/s)<1/2$ for $s\ge3$.
For $r\ge2$, use $h_m\le2s\le2^s$ to obtain
\[
 \frac1s+\log_2 h_m-(r-1)
 \le s-\tfrac12\le(\tfrac s2-\tfrac35)r^2
 \le\bigl((s-1)q_L-s/10\bigr)r^2 .
\]
This proves \eqref{orderbound}.

\smallskip\noindent
\emph{The case $s=1$.}
For $m=3,4,6$ we have $D_K=\Delta_m=3,4,3$, respectively.
Substitution in \eqref{eq:unitary} and \eqref{eq:unitprime} gives
\[
 \frac{J(m,r)}{D_K^{r^2/4}\prod_{j=1}^r g(j)}
 =3^{[r>1]}
 \begin{cases}
  24h_3(2\cdot3^{3/4})^r,&m=3,\\
  8h_4\,4^r,&m=4,\\
  24h_6(9/4)^2(2\cdot3^{3/4})^r,&m=6 .
 \end{cases}
\]
Since $(h_3,h_4,h_6)=(3/2,11/6,137/60)$ and $2\cdot3^{3/4}<5$,
the quotient is at most
\[
 9\cdot2^{a_m}3^{r-1}5^r
 =2^{a_m}\cdot45\cdot15^{r-1}\le 2^{a_m+11r/2}.
\]
Now \eqref{unitgamma} gives \eqref{smallorder}.
\end{proof}

\begin{lemma}\label{cyclo}
For $L\ge1$ we have $U_L\le2^{q_LL^2+7L+15}$.
Moreover $U_1<2^9$.
\end{lemma}
\begin{proof}
Since $s_m=1$ only for $m=3,4,6$, \eqref{smallorder} gives
\begin{equation}\label{eq:three-J}
 U_1=J(3,1)+J(4,1)+J(6,1)
 \le (4+2+32)\,2^{11/2}\sqrt{2/27}<2^9 .
\end{equation}

Fix a tuple in \eqref{eq:UL} and put $x_m=s_mr_m$, so
$\sum_m x_m=L$. For $j=ip^v$ with $i\ge3$ and $v\ge1$,
\[
 r_i r_j\log_2 R_{ij}=2x_ix_j\frac{\log_2 p}{s_j},
 \qquad
 \frac{s_j}{s_i}=
 \begin{cases}p^v,&p\mid i,\\ p^{v-1}(p-1),&p\nmid i.\end{cases}
\]
For $p\ge5$ we have $\log_2 p/(p-1)\le3/5$.
For $p=2,3$ the ratio $\log_2 p/s_j$ exceeds $3/5$ only for
$(i,j)=(3,6),(4,12)$, respectively. Since $q_L\ge3/5$ and
$\log_2 3<8/5$, we obtain
\[
 \sum_{3\le i<j} r_i r_j\log_2 R_{ij}
 \le 2q_L\sum_{3\le i<j}x_ix_j
       +\tfrac25(2x_3x_6+x_4x_{12}).
\]

We retain the term $-x_{12}^2/10$ in \eqref{orderbound}.
For $m=3,4,6$ we use \eqref{smallorder} with
$\sqrt{D_K}/2=\sqrt3/2,1,\sqrt3/2$, respectively.
Since $\sqrt3/2<2^{-1/5}$ and $a_3+a_4+a_6=8$, we obtain
\[
\begin{aligned}
 \sum_{r_m>0}\log_2 J(m,r_m)
 &\le \tfrac{11}2 L+8+q_L\sum_m x_m^2\\
 &\quad-\sum_{m\in\{3,4,6\}}\frac{x_m^2}2\log_2\frac L{x_m}
 -\frac{x_3^2+x_6^2+x_{12}^2}{10},
\end{aligned}
\]
where terms with $x_m=0$ are omitted.

For $a,b>0$ with $a+b\le L$, convexity of $1/u$ gives
$\log_2(L/a)\ge\int_a^{a+b}du/u\ge2b/(2a+b)$. Thus
\[
 \frac{a^2}2\log_2\frac La+\frac{b^2}{10}
 \ge\frac{a^2b}{2a+b}+\frac{b^2}{10}
 =\frac25ab+\frac{b\bigl(a^2+(a-b)^2\bigr)}{10(2a+b)} .
\]
Applying this inequality to $(x_3,x_6)$, $(x_6,x_3)$ and
$(x_4,x_{12})$ whenever both entries are positive cancels
$\tfrac25(2x_3x_6+x_4x_{12})$ in the resultant bound.
Since $\sum_m x_m^2+2\sum_{i<j}x_ix_j=L^2$, each summand
in \eqref{eq:UL} is at most $2^{q_LL^2+11L/2+8}$.

It remains to count the tuples. Put $t=2^{-3/2}$.
Each tuple contributes $t^L$ to $\prod_{m\ge3}(1-t^{s_m})^{-1}$.
For $s\ge2$ let $A_s=\#\{m\ge3:2\le s_m\le s\}$. By the proof of
Lemma~\ref{lem:oneorder}, $m\le4s_m^2$ for $s_m\ge2$.
Excluding $1,2,3,4,6$ gives $A_s\le4s^2-5$. Hence
\[
 \sum_{s_m\ge2}t^{s_m-2}
 =(1-t)\sum_{s\ge2} A_s t^{s-2}
 \le \frac{11-2t-t^2}{(1-t)^2}<25 .
\]
For $0\le u\le1$, concavity of $\log$ gives
$1-u/8\ge(7/8)^u$. Taking $u=t^{s_m-2}$ and using $t^2=1/8$,
we bound the number of tuples by
\[
 t^{-L}\prod_{m\ge3}(1-t^{s_m})^{-1}
 \le 2^{3L/2}(1-t)^{-3}(8/7)^{25}<2^{3L/2+7},
\]
since $(1-t)^{-3}<4$ and $(8/7)^5<2$.
Thus $U_L\le 2^{q_LL^2+11L/2+8}\,2^{3L/2+7}=2^{q_LL^2+7L+15}$.
\end{proof}

\section{The two sign spaces}\label{sec:sign}

Let $V_1=\ker(\gamma-1)$ and $V_2=\ker(\gamma+1)$ be the
sign spaces of Subsection~\ref{subsec:measures}. Put
\[
 r=\max(a,b),\qquad t=\min(a,b),
\]
where $a=\dim V_1$ and $b=\dim V_2$ as in
Subsection~\ref{subsec:centralizer}. Set
\[
 r_0=\lfloor r/2\rfloor,\quad t_0=\lfloor t/2\rfloor,\quad
 s=r_0+t_0,\quad \beta=t-2t_0 .
\]
Thus $n=s+L=r_0+t_0+L$. For a fixed assignment of the two signs,
put
\[
 \mathcal M_G(r,t,L)=\sum_{[\gamma]}M(\gamma),
\]
where the sum runs over the noncentral classes of
Lemma~\ref{lem:elliptic-class} with the prescribed eigenspace
dimensions.

\subsection{Resultants involving a sign space}
Recall from Subsection~\ref{subsec:centralizer} that the exponents
of $\Phi_1$ and $\Phi_2$ in the characteristic polynomial of $\gamma$ are
\[
 a=\dim V_1=\dim\ker(\gamma-1),\qquad
 b=\dim V_2=\dim\ker(\gamma+1).
\]

\begin{lemma}\label{resultants}
For a fixed characteristic polynomial
$\Phi_1^a\Phi_2^b\prod_{m\ge3}\Phi_m^{r_m}$ of $\gamma$, put
\[
 P=(r_0+\tfrac32)t+\tfrac14 t_0^2+(2s+2)L+\tfrac18 L^2,\qquad
 J_2=\begin{cases}
  2^{N-r}+\ceil{2^{(r+1)/2}}&G=B,\\
  1&G=C,D.
 \end{cases}
\]
The factors $C_p$ of \eqref{eq:local-mass-ratio} satisfy
\[
 \prod_p C_p\le
 \frac{J_2\,2^P}{2^{[G\ne C]\min(r,N-r+1)}}
 \prod_{3\le m<d}R_{md}^{r_m r_d},
 \qquad R_{md}=|\Res(\Phi_m,\Phi_d)|.
\]
\end{lemma}
\begin{proof}
If $r=0$, then $a=b=0$ and $N=2L$ is even, so $G=C$ or $D$.
For each $\Lambda\in\mathcal L$, Lemma~\ref{entry} gives
\[
 \int_{\{\eta:\,\Lambda\in\mathcal L_\eta\}}
       \prod_i|\det\mathfrak b_i|_p^{-u_i}\,\prod_i d\eta_i
 \le \prod_{i:\,V_i\text{ bad at }p}b_{i,p}.
\]
Substituting this bound into \eqref{eq:local-mass-ratio} and
applying Lemma~\ref{glue} gives
\[
 C_p\le\#\mathcal L
 =\prod_{3\le m<d}|\Res(\Phi_m,\Phi_d)|_p^{-r_mr_d}.
\]
We obtain
\[
 \prod_p C_p\le\prod_{3\le m<d}R_{md}^{r_mr_d}.
\]
This proves the bound since $J_2=1$, $\min(r,N-r+1)=0$ and $P\ge0$.

Suppose $r>0$. Choose $\varepsilon\in\{1,-1\}$ so that
$S=\ker(\gamma-\varepsilon)$ has dimension $r$.
Over $\Q_p$ we have
\[
 T=S^\perp=\ker(\gamma+\varepsilon)\oplus\bigoplus_{m\ge3}V_m,
 \qquad \dim_{\Q_p}\ker(\gamma+\varepsilon)=t .
\]
Put
\[
 e_p^\pm=\sum_{m\ge3}r_m v_p(\Phi_m(\pm\varepsilon)),
 \qquad e_p=v_p\bigl(\det(\gamma-\varepsilon\mid T)\bigr)
           =t[p=2]+e_p^+ ,
\]
where $v_p(p)=1$. Since $\gamma$ acts on $\ker(\gamma+\varepsilon)$
by $-\varepsilon$, we have
\[
 \det\bigl(\gamma-\varepsilon\mid\ker(\gamma+\varepsilon)\bigr)
 =(-2\varepsilon)^t.
\]
The $p$-adic valuation of this determinant is therefore $t[p=2]$.
Since $\Res(X+\varepsilon,\Phi_m)=\Phi_m(-\varepsilon)$,
the factor $B_T$ in Lemma~\ref{projection} is
\[
 B_T=
 \left(\prod_{\substack{V_m\subseteq T\\V_m\text{ bad at }p}} b_{m,p}\right)
 p^{t e_p^-}\prod_{3\le m<d}|R_{md}|_p^{-r_mr_d}.
\]
Substitute Lemma~\ref{projection} into \eqref{eq:local-mass-ratio}
and cancel the factors $b_{m,p}$ for $V_m\subseteq T$.
Consider $S=V_i$, where $i=1$ or $2$. For $p=2$ and $G=B,D$,
Lemma~\ref{projection} gives the factor $2^{-r}J_2$, whereas
Lemma~\ref{entry} gives $b_{i,2}=2^{-r+\min(r,N-r+1)}$.
Thus the remaining factor in the bound for $C_2$ is
\[
 \frac{2^{-r}J_2}{b_{i,2}}=J_2\,2^{-\min(r,N-r+1)}.
\]
In all other cases the remaining factor is $1$. Hence
\[
 C_p\le V_G(p,r,e_p)\,p^{t e_p^-}
 \prod_{3\le m<d}|R_{md}|_p^{-r_mr_d}
 \begin{cases}
  J_2\,2^{-[G\ne C]\min(r,N-r+1)}&p=2,\\
  1&p>2 .
 \end{cases}
\]
Since $\prod_p|R_{md}|_p^{-1}=R_{md}$, it remains to show that
\[
 \prod_p\bigl(V_G(p,r,e_p)\,p^{t e_p^-}\bigr)\le 2^P .
\]

Put $c=r_0+\tfrac12=\lfloor r/2\rfloor+\tfrac12$, so
$r-u\le c\le r$. For $0\le\ell\le e$,
induction on $e$ in \eqref{eq:gaussian-recurrence} gives
\[
 \genfrac{[}{]}{0pt}{}{e}{\ell}_p
 \le\binom e\ell p^{\ell(e-\ell)} .
\]
For each integer $e\ge0$, put
\[
 F(e):=\max_{\substack{0\le\ell\le\min(e,r)\\\ell\in\Z}}
          \ell(e-\ell+c).
\]
Since $r-u\le c$, the definition of $V_G$ preceding
Lemma~\ref{projection} gives
\[
 V_G(p,r,e)
 \le\sum_{\ell=0}^{\min(e,r)}\binom e\ell p^{\ell(e-\ell+c)}\le p^{F(e)}\sum_{\ell=0}^e\binom e\ell=2^e p^{F(e)}.
\]

\smallskip\noindent
\emph{The prime $2$.}
Since $\Phi_1(X)=X-1$ and $\Phi_2(X)=X+1$, for $m\ge3$ we have
\[
 |\Phi_m(1)|=R_{1m},\qquad |\Phi_m(-1)|=R_{2m}.
\]
By the resultant formula preceding \eqref{eq:UL} and
$\varphi(1)=\varphi(2)=1$,
\[
 v_2(\Phi_m(1))=v_2(\Phi_m(-1))=
 \begin{cases}
  1&m=2^j,\quad j\ge2,\\
  0&\text{otherwise}.
 \end{cases}
\]
Thus for either choice of $\varepsilon=\pm1$,
\[
 e_2^+=e_2^-=\sum_{j\ge2}r_{2^j}=:y.
\]
We have $F(e+1)\le F(e)+r$ since each term in the maximum
increases by $\ell\le r$. If $e<r$, the additional value at $\ell=e+1$ is
$(e+1)c\le F(e)+r$ since $F(e)\ge ec$.
Thus $F(t+y)\le F(t)+ry$. Since $t\le r$ and $t-c\le t_0$,
\[
 F(t)=ct+\max_{0\le\ell\le t}(t-\ell)(\ell-c)
 \le ct+\max_{z\ge0}z(t_0-z)
 \le ct+t_0^2/4 .
\]
Thus $e_2=t+y$ and $r+t\le2s+1$ give
\[
 \log_2 V_G(2,r,e_2)+ty
 \le t+y+F(t)+ry+ty
 \le (r_0+\tfrac32)t+t_0^2/4+(2s+2)y .
\]

\smallskip\noindent
\emph{Odd primes.}
For $p>2$, the same resultant formula gives
\[
 v_p\bigl(\Phi_m(1)\Phi_m(-1)\bigr)=
 \begin{cases}
  1&m=p^j\text{ or }2p^j,\quad j\ge1,\\
  0&\text{otherwise}
 \end{cases}
 \qquad(m\ge3).
\]
The orders in the first row are disjoint for different $p$ and
satisfy $\log_2 p\le\tfrac85(p-1)/2\le\tfrac85 s_m$.
Since $\sum_{j\ge2}s_{2^j}r_{2^j}\ge y$, we obtain
\[
 \sum_{p>2}e_p\le L-y,\qquad
 \sum_{p>2}(e_p+e_p^-)\log_2 p\le\tfrac85(L-y).
\]
For $\ell\le\min(e,r)$ use $c\ge\ell/2$ to obtain
\[
 \ell(e-\ell+c)-\tfrac54ce
 \le\tfrac38e\ell-\tfrac12\ell^2\le\tfrac9{128}e^2 .
\]
As $t\le s$, $c\le s+1/2$ and $e_p\le L-y$, we conclude that
\[
 \begin{aligned}
 \sum_{p>2}\log_2\bigl(V_G(p,r,e_p)\,p^{t e_p^-}\bigr)
 &\le (L-y)+\left(\tfrac54(s+\tfrac12)
              +\tfrac9{128}(L-y)\right)\tfrac85(L-y)\\
 &\le (2s+2)(L-y)+\tfrac18 L^2 .
 \end{aligned}
\]
Adding the bound at $2$ proves the lemma.
\end{proof}

\subsection{The noncentral mass}
For $v\ge1$ put $\rho(v)=g(v)/g(2v)$ and set $\rho(0)=1$.
Thus $Z(v-1)g(v)=Z(v)\rho(v)$ for $v\ge1$. For fixed $G$, put
\[
 c_r=
 \begin{cases}
  4^{r_0}\rho(r_0)&G=B,D\text{ and }r\text{ even},\\
  1&\text{otherwise}.
 \end{cases}
\]
To separate the two sign spaces from the summands $V_m$ with $m\ge3$,
define
\[
 \begin{aligned}
  \mathcal A(r)&=2^{-r_0^2}c_r Z(r_0),\\
  \mathcal B(t)&=2^{12[t>0]+7t_0-3t_0^2/4}Z(t_0),\\
  \mathcal C(L)&=2^{4L-7L^2/8}U_L,
 \end{aligned}
\]
where $U_L$ is defined in \eqref{eq:UL}.

\begin{lemma}\label{cost}
For fixed dimensions $a,b$ of the two sign spaces, we have
\begin{equation}\label{costbound}
 \frac{4^{n[G=D]}\mathcal M_G(r,t,L)}{(n+1)d_G(n)}
 \le 2^{n^2+12}\mathcal A(r)\mathcal B(t)\mathcal C(L).
\end{equation}
If $t_0=L=0$, a noncentral class can occur only for
$G=B$ and $(r,t)=(2n,1)$. In this case
\begin{equation}\label{eq:one-sign}
 \frac{\mathcal M_B(2n,1,0)}{d_B(n)}
 \le(n+1)2^{24}4^n \rho(n) Z(n).
\end{equation}
\end{lemma}
\begin{proof}
By \eqref{eqn: bounding-M-gamma}, Lemma~\ref{resultants} and \eqref{eq:UL},
\[
 \mathcal M_G(r,t,L)\le
 \frac{2^{1+P}J_2\,A_G(r,N)A_G(t,N)}
      {2^{[G\ne C]\min(r,N-r+1)}}\,U_L .
\]
Recall that $t=2t_0+\beta$, where $\beta\in\{0,1\}$. Write
\[
 2^P=2^{P-(r_0+2)\beta}4^\beta 2^{r_0\beta}.
\]
Substitution of \eqref{eq:signvol} gives the following
upper bounds, using $4^n=4^{r_0+t_0+L}$ in type $D$ and
$J_2=2^{t+2L}+\ceil{2^{(r+1)/2}}\le 4^{1+t_0+L}2^{r_0}$ in type $B$.
\[
\renewcommand{\arraystretch}{1.3}
\begin{array}{c|c|c}
 &\displaystyle\frac{4^\beta A_G(t,N)}{2^{3t_0+L/2}Z(t_0)}
 &\displaystyle\frac{4^{n[G=D]}J_2\,2^{r_0\beta} A_G(r,N)}
 {2^{[G\ne C]\min(r,N-r+1)+r_0+2t_0+5L/2}Z(r_0)}\\[5pt]\hline
 C &12 &12\\
 D &2^9 \rho(t_0)&2^9\,4^{r_0}\rho(r_0)\\
 B,\ r\text{ odd} &2^9 \rho(t_0)&2^{11}\\
 B,\ r\text{ even} &2^{12-t_0}&2^{11}\,4^{r_0}\rho(r_0)
\end{array}
\]
The first quotient is at most $1$ for $t=0$ and at most $2^{12}$
otherwise, since $\rho(v+1)/\rho(v)=\pi/(2v+1)$ for $v\ge1$ gives
$\rho(v)\le \rho(2)=2\pi^2/3<8$.
The second quotient is at most $2^{11}c_r$.
Using $n=r_0+t_0+L$ and $d_G(n)\ge2^n/(n+1)$ from
Subsection~\ref{subsec:coefficient-systems}, we obtain
\[
 \frac{4^{n[G=D]}\mathcal M_G(r,t,L)}
      {(n+1)d_G(n)Z(r_0)Z(t_0)}
 \le 2^{12+12[t>0]+4t_0+2L+P-(r_0+2)\beta}c_r U_L .
\]
Substituting $t=2t_0+\beta$ in $P$ and using
$2r_0t_0+2sL=n^2-r_0^2-t_0^2-L^2$ gives
\[
 4t_0+2L+P-(r_0+2)\beta
 =n^2-r_0^2+7t_0-\tfrac34t_0^2+4L-\tfrac78L^2-\tfrac12\beta .
\]
Omitting $-\beta/2$ gives \eqref{costbound}.
If $t_0=L=0$, noncentrality forces $t=1$. Since $b=\dim V_2$
is even, we have $a=1$, $G=B$ and $b=r=2n$.
Now \eqref{eq:one-sign} follows from \eqref{costbound} and
\[
 \mathcal A(2n)=2^{-n^2}4^n\rho(n)Z(n),\qquad
 \mathcal B(1)=2^{12},\qquad \mathcal C(0)=1.\qedhere
\]
\end{proof}

\section{Proof of the lower bound}\label{sec:combine}

We first prove the elliptic estimates in Proposition~\ref{geom}.
Fix $h\ge38$ and $1\le n\le h$, with $n$ even in type $D$.
Put $K=\max\{38,n\}$. Recall from \eqref{eq:F} that
\[
 \lambda_h=Z(h)^{1/h^2},\qquad
 F_n=\lambda_h^{hn},\qquad \epsilon=\frac1{1024h}.
\]
We use
\[
 \frac{23}{16}<\frac1{\log 2}<\frac{13}{9},
\]
as follows by taking the first three terms of
$\log 2=2\sum_{j\ge0}3^{-2j-1}/(2j+1)$ and bounding the tail
by a geometric series of ratio $1/9$.

Put $M=2h+1$ and define
\[
 \begin{aligned}
 W_1(n,h)&=2n(h-n),\\
 W_2(n,h)&=\tfrac12\log_2\binom hn+n^2\log_2\frac{9M}{16n}
 +\tfrac n2\log_2\frac{e^2M(n+1)}{2\pi n^2}
 -\frac{n^4}{3M^2\log 2}.
 \end{aligned}
\]
Set
\[
 W(n,h)=
 \begin{cases}
  \min\{W_1(n,h),W_2(n,h)\}&1\le n\le31,\\
  W_1(n,h)&n\ge32.
 \end{cases}
\]
By Proposition~\ref{dimension},
\[
 \log_2\mathcal D_n(h)\le W(n,h)\le 2n(h-n).
\]

\begin{lemma}\label{lem:least-rank}
For $h\ge K$ we have
\begin{equation}\label{eq:reduce}
 \frac{\mathcal D_n(h)}{F_n}
 \le \frac Kh\,\frac{2^{W(n,K)-2n(h-K)/3}}{\lambda_K^{Kn}} .
\end{equation}
\end{lemma}
\begin{proof}
We have $W_1(n,h+1)-W_1(n,h)=2n$.
For $W_2(n,h)$, use
$\binom{h+1}n/\binom{h}{n}\le n+1\le2^n$.
The derivative of the remaining terms with respect to $h$ is
\[
 \frac1{\log2}\left(\frac{2n^2+n}M+\frac{4n^4}{3M^3}\right)
        < 3n/2\quad (n\le31,\ M\ge77).
\]
Thus $W(n,h)-W(n,K)\le2n(h-K)$. By Lemma~\ref{scale}
and \eqref{eq:scale-difference},
\[
 \log_2\lambda_K>\frac{13}{9},\qquad
 \log_2\frac{\lambda_h}{\lambda_K}\ge\frac89\log_2\frac hK .
\]
Since $\log(h/K)\ge(h-K)/h$ and $hn\ge38$, we obtain
\[
\begin{aligned}
 \log_2\frac{K F_n}{h\lambda_K^{Kn}}
 &\ge \frac{13}{9}n(h-K)+\left(\frac89hn-1\right)\log_2\frac hK\\
 &\ge \left(\frac{13}{9}+\left(\frac89-\frac1{38}\right)
              \frac{23}{16}\right)n(h-K)
 \ge\frac83 n(h-K).
\end{aligned}
\]
Subtracting $2n(h-K)$ gives \eqref{eq:reduce}.
\end{proof}

For the noncentral classes, recall the dimensions $a,b$ of the
two sign spaces from Section~\ref{sec:sign}. Thus
$r_0\ge t_0$ are the integer parts of $\max(a,b)/2$ and
$\min(a,b)/2$, respectively, and $n=s+L$ with $s=r_0+t_0$.
To apply \eqref{costbound}, put
\begin{equation}\label{eq:ABDT}
 \begin{aligned}
 A&=\frac89(r_0^2+t_0^2)\log_2(K/s)+2r_0t_0,\\
 B&=A+\frac89sL+\left(\frac59+\frac16[n\le31]\right)L^2-7t_0-11L,\\
 D&=\frac{13}{9}n(K-n)-W(n,K),\\
 T&=62+\log_2\!\bigl(K(n+1)^3\bigr)-20[n=2\text{ or }K-s\le1],
 \end{aligned}
\end{equation}
where $A=0$ for $s=0$.

\begin{lemma}\label{lem:noncentral-criterion}
For each class $[\gamma]$ in \eqref{eq:elliptic-sum}, let $B,D,T$
be as in \eqref{eq:ABDT} with $a=\dim\ker(\gamma-1)$ and
$b=\dim\ker(\gamma+1)$. Then
\begin{equation}\label{criterion}
 \frac{1}{d_G(n)F_n}\sum_{|X|=n}
 \sum_{\substack{[\gamma]\ \mathrm{noncentral}\\ B+D\ge T}}
 |E_{G,[\gamma]}(X)|\le\frac{\epsilon}{2}.
\end{equation}
\end{lemma}
\begin{proof}
Lemma~\ref{lem:elliptic-class} and Proposition~\ref{dimension}
bound the subsum in \eqref{criterion} for fixed $a,b$ by
\[
 \frac{\mathcal M_G(r,t,L)}{d_G(n)F_n}\sum_{|X|=n}D_G(X)
 =\frac{4^{n[G=D]}\mathcal M_G(r,t,L)}{d_G(n)}
  \frac{\mathcal D_n(h)}{F_n}.
\]
By Lemma~\ref{scale}, $Z(v)\le\lambda_K^{v^2}(v/K)^{8v^2/9}$
for $1\le v\le K$, and $Z(0)=1$. Applying this bound to the two
sign spaces in \eqref{costbound} and using \eqref{eq:reduce} gives
the upper bound
\begin{equation}\label{eq:assignment}
 \frac Kh(n+1)\,2^{12+12[t>0]}c_r
 \frac{U_L}{2^{7L+q_LL^2}}\,2^{-B-D}.
\end{equation}
To check the exponent, use $n=s+L$ and $\log_2\lambda_K\ge13/9$.
Then
\[
 (Kn-r_0^2-t_0^2)\log_2\lambda_K
   -n^2+r_0^2+\tfrac34t_0^2+\tfrac78L^2\ge\frac{13}{9}n(K-n)+\frac89(r_0t_0+sL)
           -\frac{t_0^2}{4}+(\log_2\lambda_K-\tfrac18)L^2.
\]
For $t_0>0$, apply $-\log(1-x)\ge x+x^2/2$ to $x=t_0/s,r_0/s$.
Since $r_0\ge s/2$,
\[
 r_0^2\log(s/r_0)+t_0^2\log(s/t_0)
 \ge r_0t_0+\frac{r_0^2t_0^2}{s^2}
 \ge r_0t_0+\frac{t_0^2}{4}.
\]
As $8/(9\log 2)>10/9$, it follows that
\[
 \frac89\bigl(r_0^2\log_2(K/r_0)+t_0^2\log_2(K/t_0)+r_0t_0\bigr)
 -\frac{t_0^2}{4}\ge A,
\]
with equality for $t_0=0$ if zero terms are omitted.
Finally, by \eqref{eq:scale-difference} and the definition of $q_L$
after \eqref{eq:UL},
\[
 \log_2\lambda_K\ge\frac{29}{20}+\frac89\log_2(K/38),\qquad
 q_L\le\frac34+\frac12\log_2(K/38).
\]
Here $(76/27)^2<8$, and $(62/27)^5<2^6$ gives $q_L=3/5$ for
$L\le31$. Thus
\[
 \log_2\lambda_K-q_L-\frac18
 \ge\frac59+\frac16[n\le31].
\]

We now bound the factors preceding $2^{-B-D}$ in \eqref{eq:assignment}.
For $v\ge1$, the inequality
$\sum_{a=v+1}^{2v}\log a\ge\int_v^{2v}\log x\,dx$ gives
\[
 4^v \rho(v)=\frac{2(8\pi)^v}{\prod_{a=v+1}^{2v}a}
 \le 2(18/v)^v\le 2e^{18/e}<2^{12}.
\]
Together with Lemma~\ref{cyclo} this gives
\[
 2^{12+12[t>0]}c_r\frac{U_L}{2^{7L+q_LL^2}}
 \le 2^{24+12+15}=2^{51}.
\]
For $n=2$ or $K-s\le1$ we can replace $2^{51}$ by $2^{31}$.
Indeed, for $L\le1$ we have
\[
 \frac{U_L}{2^{7L+q_LL^2}}\le 4^L,\qquad
 c_r\le 2^{7-2L}.
\]
The first inequality uses $U_0=1$ and $U_1<2^9$.
For the second, $K-s\le1$ gives $r_0\ge19$ and $c_r\le2$.
If $n=2$, use $r_0\le2-L$, $4\rho(1)=8\pi<2^5$ and
$4^2\rho(2)=32\pi^2/3<2^7$.
The only remaining case is $n=L=2$. Then $c_r=1$ and $t=0$
since $b$ is even, giving $2^{12+15}<2^{31}$.

For $B+D\ge T$, \eqref{eq:assignment} is at most
\[
 \frac Kh(n+1)\frac{2^{51-62}}{K(n+1)^3}
 =\frac{\epsilon}{2(n+1)^2}.
\]
There are at most $(n+1)^2$ pairs since $b/2,L\in\{0,\ldots,n\}$
determine $a=2n+[G=B]-b-2L$.
\end{proof}

To determine when $B+D\ge T$, we use the following estimates for
nonnegative integers $r_0\ge t_0$ and $L$ with $s=r_0+t_0$
and $n=s+L$. From $W(n,K)\le2n(K-n)$ and $K\ge38$ we have
\[
 D\ge-\frac59n(K-n),\qquad T\le62+4\log_2(K+1)<K+46.
\]
For $K-s\le1$, the same estimate gives $T<K+26$.
Since $r_0^2+t_0^2=s^2-2r_0t_0$, we have
\begin{equation}\label{eq:splitA}
 A=\frac89s^2\log_2(K/s)
       +\left(2-\frac{16}{9}\log_2(K/s)\right)r_0t_0
\end{equation}
for $s>0$.

\begin{lemma}\label{lem:small-sign-range}
If $n\ge2$ and $s\le7K/12$, then $B+D\ge T$.
\end{lemma}
\begin{proof}
Since $\log_2(12/7)>3/4$, \eqref{eq:ABDT} gives
\[
 A\ge\frac23(r_0^2+t_0^2)+2r_0t_0\ge\frac23s^2.
\]
Substituting $L=n-s$ and $t_0\le s/2$, we obtain
\[
 B+11n\ge\frac59n^2+\frac13s^2+
 \left(\frac{15}{2}-\frac{2n}{9}\right)s
 +\frac16[n\le31](n-s)^2.
\]
For $n\ge32$, use $K\le n+6$ and $15/2\ge 2\cdot32/9$.
Completing the square in $s$ gives
\[
 B+D\ge\frac59n(n-6)-11n-\frac{(n-32)^2}{27}
 \ge\frac{31}{9}n>n+52\ge T.
\]

For $2\le n\le31$ we have $K=38$ and $15/2\ge 2n/9$. Hence
\begin{equation}\label{quadratic}
 B+11n\ge\frac59n^2+\frac13s^2+\frac16(n-s)^2
 =\frac23n^2+\frac12\left(s-\frac n3\right)^2 .
\end{equation}
The second bound of Proposition~\ref{dimension} gives
\[
 W(n,38)\le n^2\log_2\frac{693}{16n}
 +\frac n2\log_2\frac{77e^2(n+1)}{2\pi n^2}
 +\frac12\log_2\binom{38}n-\frac{n^4}{12500}.
\]
For $n=2,3,4$, this bound and \eqref{quadratic} give
\[
 \begin{array}{c|ccc}
 n&W(n,38)&B+D&T\\ \hline
 2&<30&>54&<53\\
 3&<50&>74&<74\\
 4&<74&>88&<75
 \end{array}
\]

For $5\le n\le31$, use $\log(1+1/n)\le1/n$ and
$x\log(y/x)\le y/e$ for $x,y>0$ to obtain
\[
 \frac n2\log_2\frac{77e^2(n+1)}{2\pi n^2}
 \le n+\frac{1+77e/(8\pi)}{2\log2}<n+7.
\]
Using $\binom{38}n\le2^{38}$, $T<84$ and \eqref{quadratic}, we get
\[
 B+D-T\ge P(n):=\frac{386n-7n^2}{9}
 -n^2\log_2\frac{693}{16n}+\frac{n^4}{12500}-110.
\]
We show that $P(x)>0$ on $[5,31]$. We have
\[
 P''(x)=-\frac{14}{9}-2\log_2\frac{693}{16x}
       +\frac3{\log 2}+\frac{12x^2}{12500}.
\]
Thus $P''$ is increasing and $P''(20)>1/2$ since
$\log_2(693/320)<5/4$. Put $u=693/32$, so $\log_2(693/(16u))=1$.
Using $23/16<1/\log 2<13/9$ gives
\[
 P(u)>2,\qquad
 0<P'(u)=\frac{386-32u}{9}+\frac{u}{\log 2}+\frac{4u^3}{12500}
 <\frac12 .
\]
For $20\le x\le31$, convexity gives
\[
 P(x)\ge P(u)+P'(u)(x-u)>2-\frac{u-20}{2}>0.
\]
Also $P'(20)\le P'(u)-(u-20)/2<0$. Since $P'$ is convex,
on $[5,20]$ it can change sign only from positive to negative.
Thus $P(x)\ge\min\{P(5),P(20)\}>0$, where $P(5)>0$ follows
from $\log_2(693/80)<10/3$.
\end{proof}

\begin{lemma}\label{lem:large-sign-range}
Suppose $s>7K/12$.
\begin{enumerate}
\item[\textup{(i)}] If $t_0+L>0$ or $K-n\ge4$, then $B+D\ge T$.
\item[\textup{(ii)}] If $t_0=L=0$ and $K-n\le3$, then
$B+D\ge\tfrac23n(K-n)$.
\end{enumerate}
\end{lemma}
\begin{proof}
Put $d=K-s$. Then $s\ge23$, $r_0\ge12$ and $0\le L\le d$.
In \eqref{eq:splitA} use $\log(K/s)\ge 2d/(K+s)$
and $1/\log 2>23/16$.
Since $n(K-n)=sd-(s-d)L-L^2$, we obtain
\[
 \begin{aligned}
 B+D&\ge R(s)+
 \left(\left(2-\frac{16}{9}\log_2(K/s)\right)r_0-7\right)t_0
 +\left(\frac{13s-5d}{9}-11\right)L,\\
 R(s)&=\frac19\left(\frac{23s}{K+s}-5\right)s(K-s).
 \end{aligned}
\]
Both coefficients are positive since
$\log_2(K/s)<\log_2(12/7)<7/9$ and $d<s$.

\emph{Case $d\ge4$.}
On $[7K/12,K-4]$ the function $R$ is concave, since
\[
 9R''(s)=\frac{92K^3}{(K+s)^3}-36<0.
\]
At the endpoints $R(7K/12)>K^2/12$ and $R(K-4)>\tfrac52(K-4)$.
Both bounds exceed $K+46$ for $K\ge38$.

\smallskip\noindent
\emph{Case $d\le3$.}
Here $s\ge35$, $s/(K+s)\ge35/73$ and $\log_2(K/s)<1/6$. Thus
\[
 B+D\ge\frac23sd+\left(\frac53r_0-7\right)t_0
       +\left(\frac{13s-5d}{9}-11\right)L .
\]
If $t_0=L=0$, then $s=n$ and this proves \textup{(ii)}.
Suppose $t_0+L>0$. For $t_0\ge1$, concavity on $[1,s/2]$ gives
\[
 \left(\frac53r_0-7\right)t_0
 \ge\frac53(s-1)-7>\frac{13s-5d}{9}-11.
\]
For $1\le d\le3$, either $t_0\ge1$ or $L\ge1$, so
\[
 B+D\ge\frac{(6d+13)(K-d)-5d}{9}-11>
 \begin{cases}
 K+26&d=1,\\
 K+46&d=2,3.
 \end{cases}
\]
If $d=0$, then $L=0$ and $s=n=K$. By \eqref{eq:ABDT},
$B+D=(2r_0-7)t_0\ge2(K-1)-7>K+26$.
\end{proof}

The following estimate applies both to the noncentral mass in
\eqref{eq:one-sign} and to the central terms.

\begin{lemma}\label{lem:central-scale}
For $1\le n<h$ we have
\begin{equation}\label{eq:central-scale}
 \frac{Z(n)\mathcal D_n(h)}{F_n}\max\{1,4^n\rho(n)\}
 \le\frac{2^{-14}}h .
\end{equation}
For $n=h$ we have $Z(h)\mathcal D_h(h)/F_h\le1$.
\end{lemma}
\begin{proof}
For $n=h$ use $F_h=Z(h)$ and $\mathcal D_h(h)\le1$.
For $n<h$ take $r_0=s=n$ and $t_0=L=0$ in \eqref{eq:ABDT}.
Then $B=\tfrac89n^2\log_2(K/n)$. Lemmas~\ref{lem:least-rank}
and~\ref{scale} give
\[
 \frac{hZ(n)\mathcal D_n(h)}{F_n}
 \le K\,2^{-2n(h-K)/3-B-D}.
\]
For $2\le n\le34$, we have $K-n\ge4$, so
Lemmas~\ref{lem:small-sign-range} and~\ref{lem:large-sign-range}\textup{(i)}
give $B+D\ge T>40$. For $n=1$, $W(1,38)<12$ gives $D>40$.
Since $4^n\rho(n)<2^{12}$ by the proof of
Lemma~\ref{lem:noncentral-criterion}, the bound is
$38\cdot2^{12-40}<2^{-14}$ after multiplication by $h$.

For $n\ge35$, we have $4^n\rho(n)\le2(18/n)^n<1$.
Since $K-n\le3$, Lemma~\ref{lem:large-sign-range}\textup{(ii)}
gives $B+D\ge\tfrac23n(K-n)$. Hence
\[
 K\,2^{-2n(h-n)/3}\le\frac{38}{35}n\,2^{-2n/3}
 \le38\cdot2^{-70/3}<2^{-14}.\qedhere
\]
\end{proof}

\begin{proposition}\label{prop:noncentral-bound}
Recall from Subsection~\ref{subsec:elliptic} that $U_G(X)$ is the sum
of $|E_{G,[\gamma]}(X)|$ over the noncentral conjugacy classes
$[\gamma]$ in \eqref{eq:elliptic-sum}. Then
\[
 \frac{\sum_{|X|=n}U_G(X)}{d_G(n)F_n}\le
 \begin{cases}
  \epsilon & n<h\text{ or }G=D,\\
  \epsilon/2+1/16 & n=h,\ G=B,C.
 \end{cases}
\]
\end{proposition}
\begin{proof}
\emph{(i) $n=1$.}
By \eqref{eq:weyl},
\[
 \sum_X D_B(X)=\sum_{a=1}^h(2a-1)=h^2,\qquad
 \sum_X D_C(X)=\sum_{a=1}^h a=h(h+1)/2 .
\]
For $L=1$, we have $r\le1$ and $t=0$, so
$\mathcal A(r)=\mathcal B(0)=1$. By \eqref{costbound} and
Lemma~\ref{cyclo},
\[
 \frac{\mathcal M_G(r,0,1)}{d_G(1)}
 \le 2^{14}\mathcal C(1)=2^{14+4-7/8}U_1<2^{27}.
\]
For $L=0$, \eqref{eq:one-sign} and $4\rho(1)Z(1)=2/\pi<1$
give $2^{25}$. By Lemma~\ref{lem:F1-lower},
\[
 \frac{\sum_{|X|=1}U_G(X)}{d_G(1)F_1}
 \le (2^{27}+2^{25})h^2\,2^{-29h/20}
 <2^{28}h^2\,2^{-29h/20}<\epsilon .
\]
Indeed $38+3\log_2 h<29h/20$ at $h=38$ and the difference
between the right and left sides increases thereafter.

\smallskip\noindent
\emph{(ii) $n\ge2$.}
By Lemmas~\ref{lem:small-sign-range} and~\ref{lem:large-sign-range}\textup{(i)},
every pair $(a,b)$ satisfies $B+D\ge T$ except possibly
when $t_0=L=0$ and $K-n\le3$. Lemma~\ref{lem:noncentral-criterion}
bounds the subsum in \eqref{criterion} by $\epsilon/2$.

In the exceptional case $n\ge35$, and Lemma~\ref{cost} leaves only
$G=B$ with $(a,b)=(1,2n)$. By \eqref{eq:one-sign} and
$4^n\rho(n)\le2(18/n)^n$ from the proof of
Lemma~\ref{lem:noncentral-criterion},
\[
 \frac{\mathcal M_B(2n,1,0)\mathcal D_n(h)}{d_B(n)F_n}
 \le (n+1)2^{25}(18/n)^n\,\frac{Z(n)\mathcal D_n(h)}{F_n}.
\]
The factor $(n+1)2^{25}(18/n)^n$ is less than $1$ since
$(36/35)^{35}<e$ and $18/n\le1/2$ for $n\ge36$.
For $n<h$, Lemma~\ref{lem:central-scale} bounds the contribution
by $2^{-14}/h<\epsilon/2$.
For $n=h\ge38$ its contribution is at most $(n+1)2^{25-n}<1/16$.
\end{proof}

\begin{lemma}\label{lem:central-bound}
If $n=h$ and $G=B,C$, then
\[
 \frac{|E_G^{c}(\mathcal X_G)|}{d_G(h)}
 =2Z(h)\prod_{j=1}^h\zeta(2j).
\]
If $n<h$ or $G=D$, then
\[
 \frac{\sum_{|X|=n}|E_G^{c}(X)|}{d_G(n)F_n}\le\epsilon.
\]
\end{lemma}
\begin{proof}
With $M(\gamma)$ as in Lemma~\ref{lem:elliptic-class}, put
\[
 M_G^{c}(n):=\frac{1}{d_G(n)}
             \sum_{\gamma\in Z(G)(\Q)}M(\gamma).
\]
Then
\begin{equation}\label{eq:central}
 M_G^{c}(n)=
 \begin{cases}
 2 Z(n)\prod_{j=1}^n\zeta(2j),&G=B,C,\\[2pt]
 4 Z(n-1)g(n)\zeta(n)\prod_{j=1}^{n-1}\zeta(2j),&G=D .
 \end{cases}
\end{equation}
By Ta\"ibi \cite[Theorem~3.2.12, p.~292, and (3.2.8), p.~293]{T}, the zeta factors
in the absolute mass are $|\zeta(1-2j)|$ for $1\le j\le n$,
with $|\zeta(1-2n)|$ replaced by $|\zeta(1-n)|$ in type $D$.
The functional equation of the Riemann zeta function gives
$|\zeta(1-2j)|=2g(2j)\zeta(2j)$.
The absolute value of the archimedean factor is $d_G(n)/2^n$.
The Tamagawa number times the number of
central elements is $2,2,4$ in types $B,C,D$.
For $n=h$ and $G=B,C$, the coefficient is trivial and the
central terms have the same sign, giving the first formula in the statement.

In the remaining cases, apply Lemma~\ref{lem:elliptic-class},
Proposition~\ref{dimension} and Lemma~\ref{lem:euler} to
\eqref{eq:central}. We obtain
\[
 \frac{\sum_{|X|=n}|E_G^{c}(X)|}{d_G(n)F_n}\le
 \frac{Z(n)\mathcal D_n(h)}{F_n}
 \begin{cases}
 6,&G=B,C,\\
 16\cdot4^n\rho(n),&G=D.
 \end{cases}
\]
For $n<h$, \eqref{eq:central-scale} gives at most
$16\cdot2^{-14}/h=\epsilon$.
Finally, for $G=D$ and $n=h\ge38$ the bound is at most
$32(18/n)^n<\epsilon$.
\end{proof}

\begin{proof}[Proof of Proposition~\ref{geom}]
For $n<h$ or $G=D$, use $|E_G(X)|\le |E_G^{c}(X)|+U_G(X)$
and add the bounds in Proposition~\ref{prop:noncentral-bound}
and Lemma~\ref{lem:central-bound}.
For $n=h$ and $G=B,C$, use the same two results with
$X=\mathcal X_G$, $F_h=Z(h)$ and $\epsilon/2+1/16<1/8$.
\end{proof}
\begin{proof}[Proof of Theorem~\ref{main}]
Take $X=\mathcal X_G$ for $G=B,C$, with $k=2h,2h+1$,
respectively. The simple parameters with positive weights $X$
correspond bijectively to the representations counted by $N_k$
\cite[\S4.1.2, item~2, p.~309]{T}. By Lemma~\ref{packets},
each such parameter contributes $d_G(h)$ in absolute value
and each nonsimple parameter contributes at most $2d_G(h)$.
Therefore
\[
\begin{aligned}
 N_k&\ge\frac{|E_G^{c}(X)|-U_G(X)-|T_G(X)-E_G(X)|}{d_G(h)}
                 -2R_G^*(h)\\
 &\ge Z(h)\left(2\prod_{j=1}^h\zeta(2j)-\frac18-\epsilon-\frac1{4h}\right)
 >3Z(h).
\end{aligned}
\]
The second inequality follows from Proposition~\ref{geom},
Lemma~\ref{lem:proper} and Proposition~\ref{spectral}. The last
uses $2\zeta(2)=\pi^2/3>13/4$ and $h\ge38$.
Finally $Z(h)=\lambda_h^{h^2}$, so Lemma~\ref{scale} gives the
asserted lower bound.
\end{proof}

\bibliographystyle{amsplain}
\bibliography{biblio}
\end{document}